# Enclosures and Local Lower and Upper Bound Sets in Multiobjective Optimization

Gabriele Eichfelder[*]  Daniel Hoff[**]

August 26, 2026

**Abstract**

One goal of multiobjective optimization is to approximate the nondominated set in the image space. One widely used approximation concept is that of enclosures. These are unions of closed boxes that cover the nondominated set. The bounds of these boxes form the lower and upper bound sets of the enclosure. The quality of an enclosure is measured by its width. For the bounding sets, a frequently used concept is that of local lower and upper bound sets. The upper and lower search regions are derived from finite and stable point sets that lie within the interior of an initial box. The upper and lower search zones induced by the finite local lower and upper bound sets represent the upper and lower search regions. If the nondominated set lies within the interior of the initial box and is not dominated in some sense by the points of the point sets, then the local lower and upper bound sets provide an approximation of the nondominated set. In this chapter, we provide an introduction to enclosures and local lower and upper bound sets based on the current literature in these fields.

**Keywords:** Nonlinear Multiobjective Optimization, Enclosure, Width, Local Upper Bound Set, Local Lower Bound Set, Global Optimization

**MSC 2020:** 90C26, 90C29, 90C30, 90C59

## 1 Introduction

Multiobjective optimization deals with minimizing multiple conflicting objectives at the same time. In most cases, there does not exist a single image point that minimizes all objective functions simultaneously. For this reason, we have to consider solution concepts such as nondominated points in the image space as well as efficient points in the preimage space. Introductions to multiobjective optimization can be found, for example, in [5, 7, 22, 35].

Algorithms in multiobjective optimization aim to find a representation or an approximation of the nondominated set in the image space. A typical concept for such an approximation is given by an enclosure. An enclosure can be represented as a union

[*] Technische Universität Ilmenau, Institute of Mathematics, P.O. Box 10 05 65, 98684 Ilmenau, Germany, gabriele.eichfelder@tu-ilmenau.de, ORCID: 0000-0002-1938-6316

[**] Technische Universität Ilmenau, Institute of Mathematics, P.O. Box 10 05 65, 98684 Ilmenau, Germany, daniel.hoff@tu-ilmenau.de, ORCID: 0009-0001-2725-2692

of closed boxes that approximate the nondominated set. The lower and upper bounds of these boxes form the lower and upper bound sets for the enclosure. The concept of an enclosure was first introduced in [16] in a general Branch-and-Bound framework for nonconvex continuous multiobjective optimization problems. The width of an enclosure serves as a quality measure for the approximation. Lower and upper bound sets were first presented in [6]. Further extensions of the enclosure concept as well as lower and upper bound sets have been developed in [6, 8, 12, 15, 38]. Approximation algorithms, such as those in [4, 13, 14, 15, 17, 26, 30, 37], are used to cover the respective nondominated set of convex or nonconvex continuous multiobjective and mixed-integer multiobjective optimization problems.

Typical bounding sets for approximation algorithms are given by local lower and upper bound sets. Approximation algorithms generate point sets that identify regions in which no additional nondominated points can lie. The so-called search region describes, based on these point sets, the area within the interior of an initial box in which new nondominated points can be located. As this set is difficult to describe, one aims to represent this set by simpler sets, called search zones, defined by some inducing points. Local lower and upper bound sets consist of inducing points whose search zones represent the corresponding search region without redundant search zones. The concept of a local upper bound set first appeared in the algorithm presented in [33]. The algorithms in [1, 12, 21, 24] provide methods for iteratively computing local upper bound sets or for determining the search region. Local lower or upper bound sets have been used as bounding sets in approximation algorithms for multiobjective continuous optimization problems such as [12, 16, 29] and for multiobjective (mixed-)integer optimization problems such as [2, 3, 14, 18, 26]. Moreover, they are used in hypervolume-based methods such as [31, 39].

Generalizations of local upper bound sets have been considered in [11] for closed, pointed, solid ordering cones to allow other types of preferences and in [9, 13, 38] for warm-start strategies of enclosure algorithms.

In this chapter, we study the concepts of enclosures, lower and upper bound sets, and local lower and upper bound sets. We mainly consider enclosures in the sense of [8]. For enclosures, we discuss structural properties based on [8]. We present the width of an enclosure as in [16] and show calculation and estimation rules from [8] that can be used in convergence analyses of approximation algorithms. We also deal with local lower and upper bound sets, mainly in the sense of [12] and [24]. We provide several characterizations based on [11, 24]. We provide an existence result for local upper bound sets based on the more general result from [11] for closed, pointed, solid ordering cones. We briefly discuss the uniqueness and finiteness of these sets based on [9, 11, 16, 24]. We show relations between local upper bound sets and their inducing point sets based on [24, 29]. We provide approximation results similar to [10, 12, 13, 14]. We present algorithms to iteratively compute finite local lower and upper bound sets based on the results from [9, 12, 13, 24]. We consider an enclosure algorithm for convex continuous multiobjective optimization problems that is a specially adapted version of AdEnA from [13] and provide some basic numerical results similar to [12, 13].

Hence, this chapter provides an introduction to enclosures and local lower and upper bound sets for the development of enclosure algorithms in multiobjective optimization.

The remainder of this chapter is organized as follows. First, in Section 2 we introduce the notation used throughout the chapter (see Section 2.1) and recall some basic concepts from multiobjective optimization (see Section 2.2). Second, in Section 3, we are concerned with enclosures. In Section 3.1 we compare different enclosure concepts from the litera-ture. Then, we provide some structural properties of enclosures in Section 3.2. Next, in Section 3.3 we introduce the width of an enclosure as a quality measure in approximation algorithms. Afterwards, in Section 3.4 we present some calculation and estimation rules for it. Furthermore, in Section 4 we are concerned with local lower and upper bound sets. In Section 4.1 we compare different concepts for local upper bound sets. Next, in Section 4.2 we provide several characterizations for local upper bound sets. Then, we discuss existence, uniqueness and finiteness of local upper bound sets in Section 4.3. In Section 4.4 we show connections between local upper bound sets and their inducing point sets. Afterwards, we give some approximation results using local lower and upper bound sets in Section 4.5. In Section 4.6 we present algorithms to iteratively compute finite local lower and upper bound sets. Furthermore, in Section 5 we discuss two extensions of the concept of local upper bound sets, based on arbitrary initial sets in Section 5.1 and based on closed, pointed, solid ordering cones in Section 5.2. Finally, in Section 6 we present a simple enclosure algorithm and provide some basic numerical results.

# 2 Basic definitions and preliminaries

In this section, we present the required notation and recall some of the basic concepts in multiobjective optimization such as solution concepts, stability, and the domination property. The required notation and basic concepts are formulated analogously to [8, 9, 11].

## 2.1 Basic notation

We will use the following notation. Let $n, m, p \in \mathbb{N}$ and $q \in \mathbb{N}_0$. For a given set $D \subseteq \mathbb{R}^m$ we denote by $D^{\complement}$, $\operatorname{int}(D)$, $\operatorname{cl}(D)$, $\operatorname{bd}(D)$, and $\operatorname{conv}(D)$ the complement with respect to (w.r.t.) $\mathbb{R}^m$, the interior, the closure, the boundary and the convex hull of the set $D$. Recall that a nonempty set $K \subseteq \mathbb{R}^m$ is called a cone if for all $z \in K$ and all $\lambda \geq 0$ it follows that $\lambda z \in K$. We say that a cone $K \subseteq \mathbb{R}^m$ is pointed if $K \cap (-K) = \{0\}$ and that it is solid if $\operatorname{int}(K) \neq \emptyset$. Recall that a convex cone is called an ordering cone and that a pointed ordering cone $K \subseteq \mathbb{R}^m$ defines a partial ordering in $\mathbb{R}^m$ which is given by $z^1 \leq_K z^2$ if and only if $z^2 - z^1 \in K$ for $z^1, z^2 \in \mathbb{R}^m$. If, in addition, $K$ is solid, we write $z^1 <_K z^2$ if and only if $z^2 - z^1 \in \operatorname{int}(K)$ for $z^1, z^2 \in \mathbb{R}^m$. In particular, we consider the standard ordering cone given by the nonnegative orthant $\mathbb{R}^m_+ := \{z \in \mathbb{R}^m \mid z \geq 0\}$. Recall that the standard ordering cone $\mathbb{R}^m_+$ is a closed, pointed, solid, convex cone with a convex nonempty interior $\operatorname{int}(\mathbb{R}^m_+)$. In this case, for two points $z, z' \in \mathbb{R}^m$, we write $z \leq z'$ and $z < z'$ and interpret them componentwise. Moreover, we denote by $e \in \operatorname{int}(\mathbb{R}^m_+)$ the all-ones vector. Furthermore, we define by $\mathbb{B}(z, \lambda) := \{a \in \mathbb{R}^m \mid \|a - z\|_2 < \lambda\}$ the open ball centered at $z \in \mathbb{R}^m$ with radius $\lambda > 0$ w.r.t. the Euclidean norm and by $\bar{\mathbb{B}}(z, \lambda) := \{a \in \mathbb{R}^m \mid \|a - z\|_2 \leq \lambda\}$ the closed ball centered at $z \in \mathbb{R}^m$ with radius $\lambda \geq 0$ w.r.t. the Euclidean norm.

## 2.2 Basic concepts in multiobjective optimization

Multiobjective optimization deals with the simultaneous minimization of multiple conflicting objective functions with respect to some underlying set of constraints. We consider a multiobjective optimization problem of the form

$$\begin{array}{cc} \min\limits_{x} & f(x) \\ s.t. & x \in \Omega \end{array} \tag{2.1}$$

where $f\colon \mathbb{R}^n \to \mathbb{R}^m$ is a continuous vector-valued objective function and $\Omega \subseteq \mathbb{R}^n$ is a nonempty, closed feasible set.

In singleobjective optimization ($m = 1$), a point $\bar{x} \in \Omega$ is a (global) minimal solution if $f(\bar{x}) \leq f(x)$ for all $x \in \Omega$. If a global minimal solution exists, the corresponding minimal value is unique, although the minimal solution itself does not need to be unique. In multiobjective optimization, there does not need to be a point $\bar{x} \in \Omega$ which minimizes all objective functions simultaneously. For this reason, other types of solution concepts such as efficient and weakly efficient points in the preimage space and nondominated and weakly nondominated points in the image space have been introduced to reflect this behavior. We recall some basic optimality concepts in multiobjective optimization from [5, 7, 22, 27, 35].

First, we consider the following optimality notions for a given set $S \subseteq \mathbb{R}^m$. Afterwards, we apply these concepts to define the optimality concepts for the multiobjective optimization problem (2.1) by using the set $S := f(\Omega)$. A point $\bar{z} \in \mathbb{R}^m$ is called a minimal element of $S$ if it holds $\bar{z} \in S$ and

$$(\{\bar{z}\} - (\mathbb{R}^m_+ \setminus \{0\})) \cap S = \emptyset \tag{2.2}$$

and a weakly minimal element of $S$ if it holds $\bar{z} \in S$ and

$$(\{\bar{z}\} - \text{int}(\mathbb{R}^m_+)) \cap S = \emptyset. \tag{2.3}$$

We call the set of (weakly) minimal elements of $S$ the (weakly) minimal set of $S$ and denote it by $\min(S)$ or $\text{wmin}(S)$, respectively. Furthermore, we introduce the set $S + \mathbb{R}^m_+$ as the upper image of $S$. In some algorithmic computations, it might be more beneficial to consider the minimal and weakly minimal sets of the upper image $S + \mathbb{R}^m_+$ than the minimal and weakly minimal sets of $S$. The connection between these sets is given as follows $\min(S) = \min(S + \mathbb{R}^m_+)$ and $\text{wmin}(S) = \text{wmin}(S + \mathbb{R}^m_+) \cap S$, see [22, Lemma 4.7, Lemma 4.13]. Using (2.2), (2.3) and [7, Theorem 1.13], we obtain the following set inclusion $\min(S) \subseteq \text{wmin}(S) \subseteq \text{wmin}(S + \mathbb{R}^m_+) \subseteq \text{bd}(S + \mathbb{R}^m_+)$ and see that the boundary of the upper image of $S$ contains the minimal set and the weakly minimal set of $S$.

In addition to the classical optimality concepts of minimal and weakly minimal elements, the following approximative solution concepts are also required. Let $\varepsilon > 0$. According to [27] a point $\bar{z} \in \mathbb{R}^m$ is called an $\varepsilon$-minimal element of $S$ if it holds $\bar{z} \in S$ and

$$(\{\bar{z} - \varepsilon e\} - (\mathbb{R}^m_+ \setminus \{0\})) \cap S = \emptyset \tag{2.4}$$

and an $\varepsilon$-weakly minimal element of $S$ if it holds $\bar{z} \in S$ and

$$(\{\bar{z} - \varepsilon e\} - \text{int}(\mathbb{R}^m_+)) \cap S = \emptyset.$$

We call the set of $\varepsilon$-(weakly) minimal elements of $S$ the $\varepsilon$-(weakly) minimal set of $S$ and denote it by $\varepsilon - \min(S)$ (or $\varepsilon - \text{wmin}(S)$, respectively). We use the term ”optimal sets” to refer to all sets that result from these various optimality concepts.

For some theoretical results, we also have to consider the maximal elements of $S$. We say that a point $\bar{z} \in \mathbb{R}^m$ is called a maximal element of $S$ if it holds $\bar{z} \in S$ and

$$(\{\bar{z}\} + (\mathbb{R}^m_+ \setminus \{0\})) \cap S = \emptyset.$$

We call the set of maximal elements of $S$ the maximal set of $S$ and denote it by $\max(S)$.

Natural extensions of global minimizers to multiobjective optimization are efficient points in the decision space and nondominated points in the image space. We aim to find or approximate these optimal solutions in numerical methods in multiobjective optimization. Many scalarization and approximation results naturally yield weakly efficient points, whereas additional assumptions may be needed to guarantee efficiency; see, for example, [10, 32]. We say that a point $\bar{x} \in \Omega$ is called (weakly) efficient for (2.1) if $f(\bar{x})$ is a (weakly) minimal element of $f(\Omega)$. The point $f(\bar{x})$ is then called (weakly) nondominated for (2.1). We call the set of all (weakly) efficient points for (2.1) the (weakly) efficient set for (2.1) and denote it by $\operatorname{eff}(f, \Omega)$ (or $\operatorname{weff}(f, \Omega)$, respectively). We call the set of (weakly) nondominated points for (2.1) the (weakly) nondominated set and denote it by $\operatorname{nd}(f, \Omega)$ (or $\operatorname{wnd}(f, \Omega)$, respectively).

In particular, for multiobjective optimization problems in which the objective function or the feasible set is nonconvex, global solution algorithms might only compute an approximation of the nondominated set or weakly nondominated set and only find approximate solutions, see, for example, [16]. Depending on which type of optimal points shall be approximated, one has to consider $\varepsilon$-efficient or $\varepsilon$-weakly efficient points in the preimage space and $\varepsilon$-nondominated or $\varepsilon$-weakly nondominated points in the image space. For $\varepsilon > 0$ a point $\bar{x} \in \Omega$ is called $\varepsilon$-(weakly) efficient for (2.1) if $f(\bar{x})$ is an $\varepsilon$-(weakly) minimal element of $f(\Omega)$. Then the point $f(\bar{x})$ is called $\varepsilon$-(weakly) nondominated for (2.1). We call the set of all $\varepsilon$-(weakly) efficient points for (2.1) the $\varepsilon$-(weakly) efficient set for (2.1) and denote it by $\varepsilon - \operatorname{eff}(f, \Omega)$ (or $\varepsilon - \operatorname{weff}(f, \Omega)$ respectively). We call the set of $\varepsilon$-(weakly) nondominated points for (2.1) the $\varepsilon$-(weakly) nondominated set and denote it by $\varepsilon - \operatorname{nd}(f, \Omega)$ (or $\varepsilon - \operatorname{wnd}(f, \Omega)$, respectively).

Furthermore, we recall additional concepts from multiobjective optimization, such as stability and the domination property of a set $S \subseteq \mathbb{R}^m$, necessary for defining and analyzing enclosures and local lower and upper bound sets. These results can also be applied to multiobjective optimization problems of the form (2.1) using $S := f(\Omega)$ as long as the assumptions required for the set $S = f(\Omega)$ remain satisfied.

First, we will clarify what it means for us that one point dominates another. We say that a point $z' \in \mathbb{R}^m$ dominates a point $z \in \mathbb{R}^m$ w.r.t. $\mathbb{R}^m_+$ if $z' \leq z$ and $z' \neq z$. We say that a point $z' \in \mathbb{R}^m$ strictly dominates a point $z \in \mathbb{R}^m$ w.r.t. $\mathbb{R}^m_+$ if $z' < z$.

Furthermore, in some theoretical results and for comparison with the literature, we need the $\mathbb{R}^m_+$-boundedness and $\mathbb{R}^m_+$-closedness of a set. Recall that, according to [35, Definition 3.2.4, Remark 3.2.4], a set $D \subseteq \mathbb{R}^m$ is called $\mathbb{R}^m_+$-bounded if there exists some $a \in \mathbb{R}^m$ such that $D \subseteq \{a\} + \mathbb{R}^m_+$. Moreover, according to [35, Definition 3.2.4], a set $D \subseteq \mathbb{R}^m$ is said to be $\mathbb{R}^m_+$-closed if $D + \mathbb{R}^m_+$ is a closed set. We emphasize that each compact set $D \subseteq \mathbb{R}^m$ is $\mathbb{R}^m_+$-bounded and $\mathbb{R}^m_+$-closed. For simplicity, we will mostly use compact sets, even if some results can be generalized by using $\mathbb{R}^m_+$-boundedness and $\mathbb{R}^m_+$-closedness.

Next, to switch in proofs between a set and its minimal set, we recall the concept of the domination property. According to [35, Definition 3.2.6, Remark 3.2.7], we say that a set $D \subseteq \mathbb{R}^m$ has the domination property w.r.t. $\mathbb{R}^m_+$ (or that $\min(D)$ is externally stable w.r.t. $\mathbb{R}^m_+$) if $D \subseteq \min(D) + \mathbb{R}^m_+$. According to [35, Theorem 3.2.10], a sufficient condition for a set $D \subseteq \mathbb{R}^m$ to satisfy the domination property is that the set $D$ is $\mathbb{R}^m_+$-bounded and $\mathbb{R}^m_+$-closed. Recall that this is satisfied if the set $D$ is compact.

Moreover, we frequently work with sets that contain no mutually dominated points. For this reason, we recall the concept of a stable set. According to [35, Definition 3.2.7] a set $D \subseteq \mathbb{R}^m$ is called *stable* (or internally stable) if no element in this set dominates another. This means that for all $z^1, z^2 \in D$ it holds $z^1 \notin \{z^2\} + (\mathbb{R}^m_+ \setminus \{0\})$. Note that for any set $D \subseteq \mathbb{R}^m$ by (2.2) the minimal set $\min(D)$ is stable.

Analogous notions can be formulated with respect to the ordering cone $-\mathbb{R}^m_+$. According to [35, Definition 3.2.6, Remark 3.2.7], we say that a set $D \subseteq \mathbb{R}^m$ has the domination property w.r.t. $-\mathbb{R}^m_+$ (or that $\max(D)$ is externally stable w.r.t. $-\mathbb{R}^m_+$) if $D \subseteq \max(D) - \mathbb{R}^m_+$. In particular, according to [35, Theorem 3.2.10] each compact set $D \subseteq \mathbb{R}^m$ has the domination property w.r.t. $-\mathbb{R}^m_+$.

# 3 Enclosures and their width

In this section, we introduce the concepts of enclosures and lower and upper bound sets to approximate the nondominated set in multiobjective optimization. We also state that enclosures can be represented as a union of closed boxes. Moreover, we present the width of an enclosure as a quality measure for approximation algorithms and provide some basic calculation and estimation rules for the width that can be used for convergence estimations in approximation algorithms.

## 3.1 Concepts of enclosures and lower and upper bound sets

The concept of enclosures emerged from the idea of extending the lower and upper bounds of the minimal value of a single-objective optimization problem to a multiobjective optimization problem, as described in [16]. More precisely, the goal of solving a nonconvex, singleobjective optimization problem with an objective function, $f$, and a feasible set, $\Omega$, is to approximate the minimum value, $v$, with a lower bound, $lb'$, and an upper bound, $ub'$. This means that it holds $lb' \leq v \leq ub'$. This can be equivalently written as

$$v \in (\{lb'\} + \mathbb{R}_+) \cap (\{ub'\} - \mathbb{R}_+). \tag{3.1}$$

In an approximation algorithm the lower and upper bounds are refined until the difference satisfies the termination criterion $ub' - lb' < \varepsilon$ for an optimality tolerance $\varepsilon > 0$. If the upper bound $ub'$ is generated by a feasible point $\bar{x} \in \Omega$, i.e., $ub' = f(\bar{x})$, then we have $v \leq f(\bar{x}) = ub'$. At the end, we will find a point $\bar{x} \in \Omega$ such that

$$f(\bar{x}) = ub' < lb' + \varepsilon \leq v + \varepsilon.$$

This means that the point $\bar{x} \in \Omega$ is $\varepsilon$-optimal for the singleobjective optimization problem. In particular, there is no $x \in \Omega$ such that $f(x) < f(\bar{x}) - \varepsilon$.

The sandwiching condition (3.1) for singleobjective optimization can be generalized to multiobjective optimization by considering the set inclusion

$$\mathrm{nd}(f, \Omega) \subseteq (L + \mathbb{R}^m_+) \cap (U - \mathbb{R}^m_+)$$

for two nonempty and compact sets $L, U \subseteq \mathbb{R}^m$. This means that for each nondominated point $z \in \mathrm{nd}(f, \Omega)$ we want to find a $l \in L$ with $l \leq z$ and an $u \in U$ with $z \leq u$. The set $E(L, U) = (L + \mathbb{R}^m_+) \cap (U - \mathbb{R}^m_+)$ is known as an enclosure with its lower bound set $L$ and its upper bound set $U$. Moreover, in an approximation algorithm at the end, the bounding sets $L, U$ should be close enough to the nondominated set so that each point $\bar{z} \in E(L, U) \cap f(\Omega)$ is $\varepsilon$-nondominated for the multiobjective optimization problem for some optimality tolerance $\varepsilon > 0$.

The described bounding property for the nondominated set of a multiobjective optimization problem leads to the following concept of an enclosure in the sense of [16].

**Definition 3.1** Let $\mathrm{nd}(f, \Omega)$ be the nondominated set of the multiobjective optimization problem (2.1) and let $L, U \subseteq \mathbb{R}^m$ be two nonempty and compact sets such that $\mathrm{nd}(f, \Omega) \subseteq (L + \mathbb{R}^m_+) \cap (U - \mathbb{R}^m_+)$. Then the set

$$E(L, U) := (L + \mathbb{R}^m_+) \cap (U - \mathbb{R}^m_+)$$

is called an *enclosure* for the set $\mathrm{nd}(f, \Omega)$.

For an easier computation of the enclosure, we provide a representation of it as a union of possibly infinitely many closed boxes. We first recall the concepts of a closed box and an open box. Let $l, u \in \mathbb{R}^m$ be two points, then we define the *closed box*

$$[l, u] := (\{l\} + \mathbb{R}^m_+) \cap (\{u\} - \mathbb{R}^m_+)$$

and the *open box*

$$(l, u) := (\{l\} + \mathrm{int}(\mathbb{R}^m_+)) \cap (\{u\} - \mathrm{int}(\mathbb{R}^m_+)).$$

In both cases, we say that $l$ is the lower bound and $u$ is the upper bound of such an open or closed box. Note that for all $l, u \in \mathbb{R}^m, l < u$, each closed box coincides with the closure of its interior, i.e., we have

$$[l, u] = \mathrm{cl}((l, u)) = \mathrm{cl}(\mathrm{int}([l, u])).$$

Each enclosure can now be represented as a union of possibly infinitely many closed boxes. This means that for two sets $L, U \subseteq \mathbb{R}^m$ it holds

$$E(L, U) = \bigcup_{(l,u) \in L \times U, l \leq u} [l, u]. \tag{3.2}$$

Thus, it can be interpreted as a generalization of an approximation by a union of boxes or intervals in singleobjective optimization. By (3.2), we see that $E(L, U) \neq \emptyset$ if and only if there exists a pair $(l, u) \in L \times U$ with $l \leq u$.

To illustrate the concept of an enclosure, we consider the following example. We will return to this example repeatedly as we explain other concepts.

**Example 3.2** We consider the following convex multiobjective optimization problem

$$\min_{x \in \mathbb{R}^2} x \ \textit{s.t.} \ x_1^2 + x_2^2 \leq 1 \tag{3.3}$$

with the linear objective function $f \colon \mathbb{R}^2 \to \mathbb{R}^2, f(x) := x$, the convex constraint function $g \colon \mathbb{R}^2 \to \mathbb{R}, g(x) := x_1^2 + x_2^2 - 1$ and the nonempty, convex and compact feasible set $\Omega := \{x \in \mathbb{R}^2 \mid x_1^2 + x_2^2 \leq 1\}$. The efficient set and the nondominated set of (3.3) are given by

$$\mathrm{nd}(f, \Omega) := \mathrm{eff}(f, \Omega) := \left\{ x \in \mathbb{R}^2 \,\middle|\, x_1^2 + x_2^2 = 1, x \leq 0 \right\}.$$

We define the bounds

$$\begin{array}{llll}
l^1 := \left(-1.5, \frac{11-\sqrt{2}}{14}\right)^\top, & l^2 := \left(-1, -\frac{\sqrt{2}}{2}\right)^\top, & l^3 := \left(-\frac{\sqrt{2}}{2}, -1\right)^\top, & l^4 := \left(\frac{11-\sqrt{2}}{14}, -1.5\right)^\top, \\
u^1 := (-1, 1.5)^\top, & u^2 := \left(-\frac{\sqrt{2}}{2}, 0\right)^\top, & u^3 := \left(0, -\frac{\sqrt{2}}{2}\right)^\top, & u^4 := (1.5, -1)^\top.
\end{array}$$

We consider the bounding sets

$$L := \{l^1, l^2, l^3, l^4\} \text{ and } U := \{u^1, u^2, u^3, u^4\}.$$

The enclosure $E(L, U)$ is given by

$$E(L, U) \;\; := \;\; [l^1, u^1] \cup [l^2, u^1] \cup [l^2, u^2] \cup [l^2, u^3] \cup [l^3, u^2] \cup [l^3, u^3] \cup [l^3, u^4] \cup [l^4, u^4].$$

This setting is illustrated in Figure 1 with the nondominated set $\mathrm{nd}(f, \Omega)$ of the multiobjective optimization problem (3.3) in orange, the lower bound set $L$ in light green, the upper bound set $U$ in dark blue and the enclosure $E(L, U)$ as the grey area including the thick black lines.

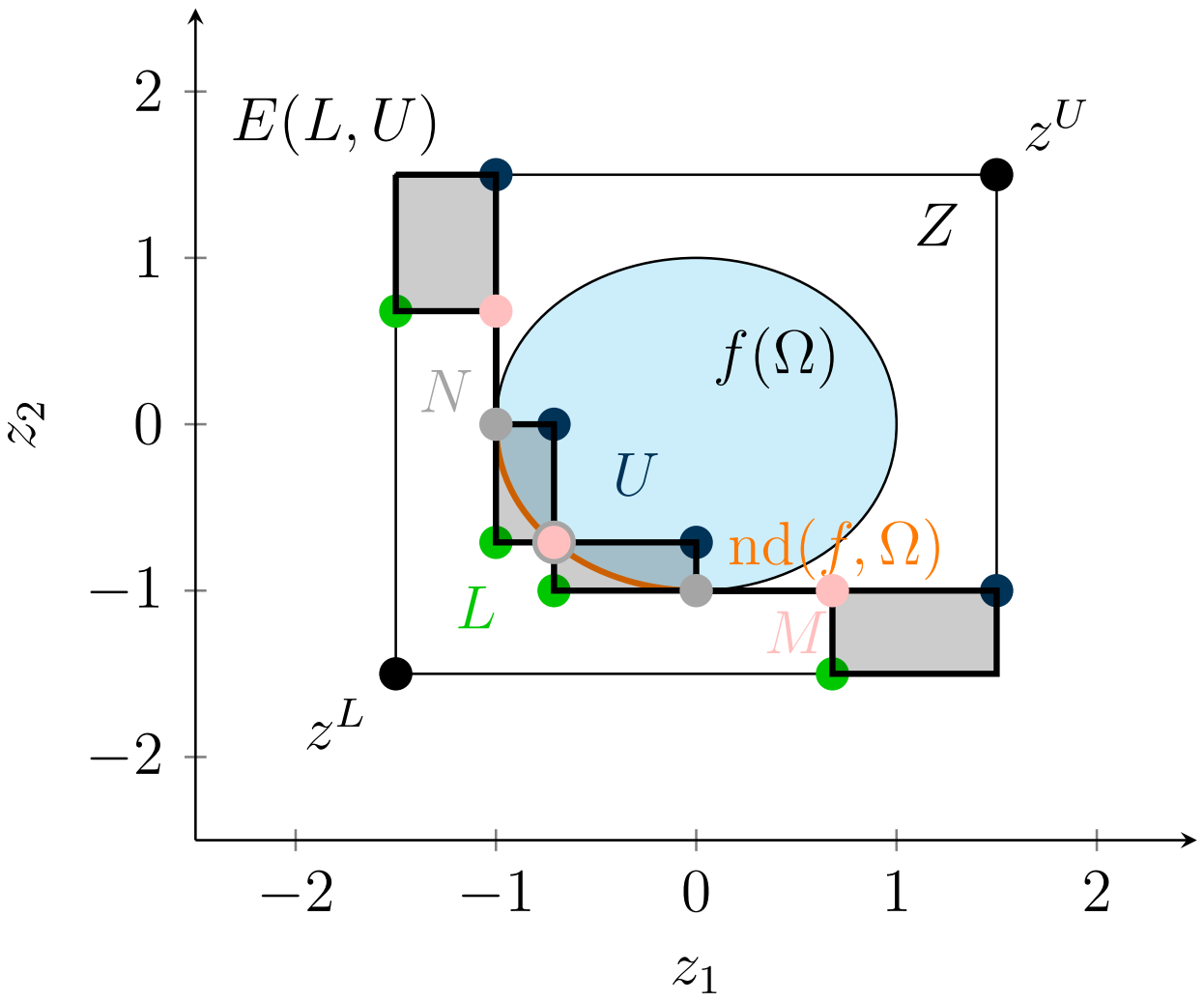

Figure 1: Enclosure $E(L, U)$ of $\mathrm{nd}(f, \Omega)$, given $L$ and $U$, in the sense of Definition 3.1, according to Example 3.2, see also Example 4.6.

Another example of an enclosure in the sense of Definition 3.1 for a nonconvex multiobjective optimization problem is drawn in Figure 2. Note that an enclosure can consist of small, lengthy boxes or can even be disconnected. Therefore, it can correctly approximate the geometry of the nonconvex nondominated set of a multiobjective optimization problem. We emphasize that the set $E(L, U)$ in Figure 2 is also an enclosure in the sense of Definition 3.3, Definition 3.4 and Definition 3.5 and that the bounding sets $L$ and $U$ are lower and upper bound sets in the sense of Definition 3.3, Definition 3.4 and Definition 3.5.

The concept of an enclosure has been slightly modified in [12, 14] to draw more attention to the bounding sets $L$ and $U$ involved. As the respective algorithms in [12, 14] compute finite local lower and upper bound sets for the bounding sets, the bounding sets are supposed to be finite instead of compact as in [16].

**Definition 3.3** ([12, Definition 2.3]) Let $L, U \subseteq \mathbb{R}^m$ be two nonempty and finite sets with

$$\mathrm{nd}(f, \Omega) \subseteq L + \mathbb{R}^m_+ \text{ and } \mathrm{nd}(f, \Omega) \subseteq U - \mathbb{R}^m_+.$$

Then $L$ is called a *lower bound set*, $U$ is called an *upper bound set*, and the set $\mathcal{A}$, which is given as

$$\mathcal{A} = \mathcal{A}(L, U) := (L + \mathbb{R}^m_+) \cap (U - \mathbb{R}^m_+),$$

is called an *approximation* or *enclosure* of the nondominated set $\mathrm{nd}(f, \Omega)$ given $L$ and $U$.

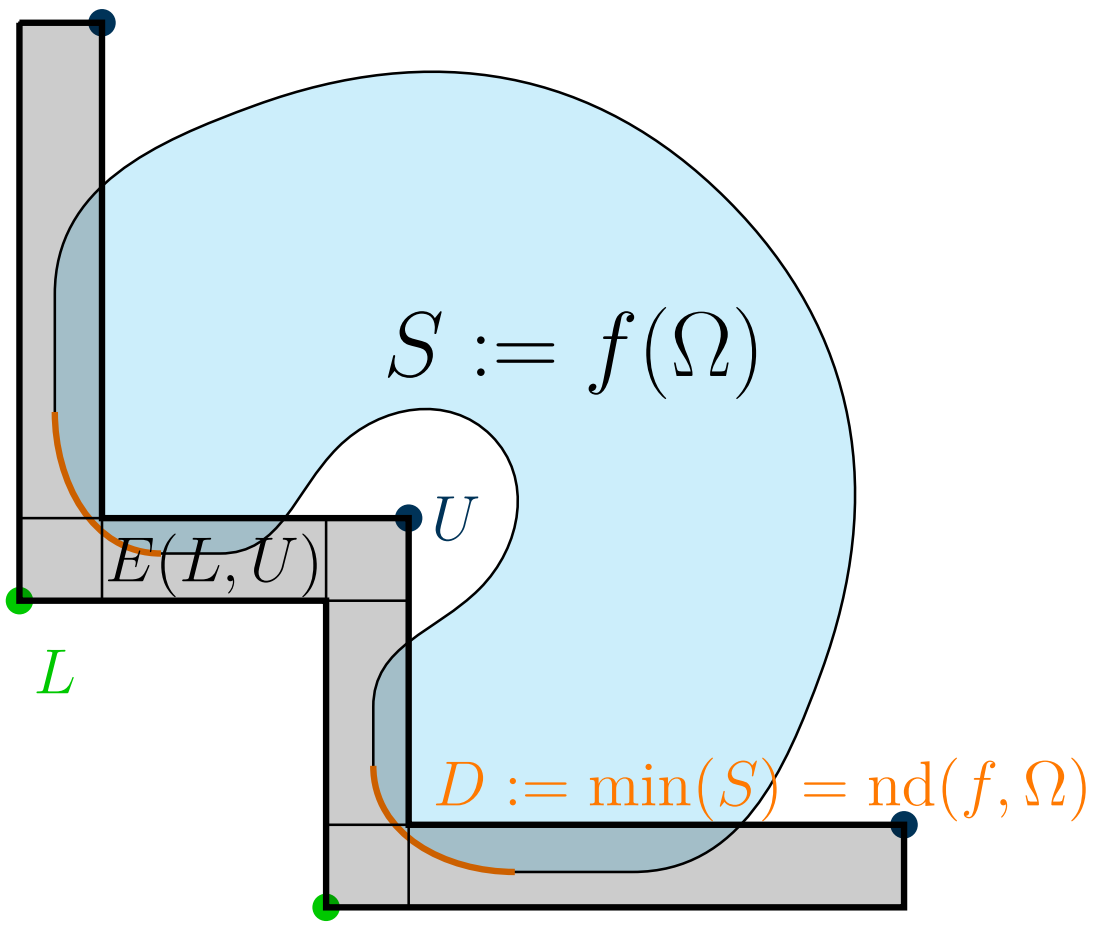

Figure 2: Example of an enclosure $E(L, U)$ of $D := \mathrm{nd}(f, \Omega)$, given $L$ and $U$, (in grey) in the sense of Definition 3.1, Definition 3.3, Definition 3.4, and Definition 3.5. The boundary of the enclosure is marked by thick black lines. The set $L$ (in light green) is a lower bound set of $D$ in the sense of Definition 3.3, Definition 3.4, and Definition 3.5. The set $U$ (in dark blue) is an upper bound set of $D$ in the sense of Definition 3.3, Definition 3.4, and Definition 3.5. The image set $S = f(\Omega)$ of some multiobjective optimization problem (2.1) is shown in light blue. The set $D = \min(S) = \mathrm{nd}(f, \Omega)$, which is the minimal set of $S$ and the nondominated set of (2.1), is marked in orange. This figure is based on [8, Figure 1].

The issue with Definition 3.1 and Definition 3.3 is that an enclosure is always coupled by inclusion of the nondominated set. To decouple these sets, the concept of a box coverage has been introduced in [15, 38]. With the concept of box coverages, empty boxes in the representation of a box coverage can be easily identified by a suitable quality measure (see [15]) and removed from the box coverage.

**Definition 3.4** ([15, Definition 1]) Let $L, U \subseteq \mathbb{R}^m$ be two nonempty and finite sets. Then the set

$$\mathcal{C} = \mathcal{C}(L, U) := (L + \mathbb{R}^m_+) \cap (U - \mathbb{R}^m_+) = \bigcup_{l \in L} \bigcup_{u \in U} [l, u]$$

is called *(box) coverage* given $L$ and $U$. If it holds that $\mathrm{nd}(f, \Omega) \subseteq \mathcal{C}$, then we call $\mathcal{C} \subseteq \mathbb{R}^m$ an *enclosure* of $\mathrm{nd}(f, \Omega)$ with *lower bound set* $L \subseteq \mathbb{R}^m$ and *upper bound set* $U \subseteq \mathbb{R}^m$.

To standardize the various existing concepts of enclosures, approximations, box coverages, and lower and upper bound sets, the following concept of enclosures and lower and upper bound sets was introduced in [8]. Note that not only can the nondominated set be approximated by enclosures, but so can other types of optimal sets, such as the weakly nondominated set.

**Definition 3.5** ([8, Definition 3.1]) Let $L, U, D \subseteq \mathbb{R}^m$ be three sets.

(a) The set $L$ is called a *lower bound set* of $D$ if $D \subseteq L + \mathbb{R}^m_+$.

(b) The set $U$ is called an *upper bound set* of $D$ if $D \subseteq U - \mathbb{R}^m_+$.

(c) The set

$$E(L, U) := (L + \mathbb{R}^m_+) \cap (U - \mathbb{R}^m_+)$$

is called an *enclosure* (or *approximation* or *(box) coverage*) given $L$ and $U$. If $L$ is a lower bound set of $D$ and $U$ is an upper bound set of $D$, then we say that $E(L, U)$ is the enclosure of $D$ given $L$ and $U$.

We emphasize that for sets $L, U, D \subseteq \mathbb{R}^m$ the set $E(L, U)$ is the enclosure of $D$ given $L$ and $U$ if and only if it holds $D \subseteq E(L, U)$.

An alternative concept of lower and upper bound sets, as well as the search area, has been introduced in [6, Definition 1] to develop an algorithm for multiobjective integer optimization problems with more than two objectives. It has also been considered, for example, for the algorithms for multiobjective combinatorial optimization problems presented in [19, 33]. We consider the nondominated set $\operatorname{nd}(f, \Omega)$ of some multiobjective optimization problem (2.1). The concept of a lower bound set $\mathcal{L} \subseteq \mathbb{R}^m$ remains mainly the same. The upper bound set $\mathcal{N} \subseteq \mathbb{R}^m$ derives from the idea that any stable set of image points $\mathcal{N} = \{f(x^1), \ldots, f(x^\ell)\}$ of feasible points $\{x^1, \ldots, x^\ell\} \subseteq \Omega$ should define an upper bound in some sense of $\operatorname{nd}(f, \Omega)$. Moreover, the set $\operatorname{nd}(f, \Omega)$ itself should be an upper bound set.

**Definition 3.6** ([19, Definition 1]) Let $D \subseteq \mathbb{R}^m$ be a set.

(a) A *lower bound set* $\mathcal{L} \subseteq \mathbb{R}^m$ for $\min(D)$ is an $\mathbb{R}^m_+$-bounded and $\mathbb{R}^m_+$-closed set such that $\min(D) \subseteq \mathcal{L} + \mathbb{R}^m_+$ and $\mathcal{L} = \min(\mathcal{L})$.

(b) An *upper bound set* $\mathcal{N} \subseteq \mathbb{R}^m$ for $\min(D)$ is an $\mathbb{R}^m_+$-bounded and $\mathbb{R}^m_+$-closed set such that $\min(D) \subseteq \operatorname{cl}((\mathcal{N} + \mathbb{R}^m_+)^\complement)$ and $\mathcal{N} = \min(\mathcal{N})$.

Since in Definition 3.6 the set $\mathcal{N}$ is $\mathbb{R}^m_+$-closed, we take the set $\operatorname{cl}((\mathcal{N} + \mathbb{R}^m_+)^\complement)$ which is the closure of the complement of the upper image of $\mathcal{N}$. Furthermore, the lower bound set $\mathcal{L}$ and the upper bound set $\mathcal{N}$ are assumed to be $\mathbb{R}^m_+$-bounded and $\mathbb{R}^m_+$-closed sets. These conditions can be seen as a generalization of the compactness assumptions of the bounding sets and imply that these bounding sets satisfy the domination property w.r.t. $\mathbb{R}^m_+$. Moreover, the conditions $\mathcal{L} = \min(\mathcal{L})$ and $\mathcal{N} = \min(\mathcal{N})$ mean that the sets $\mathcal{L}$ and $\mathcal{N}$ are stable sets. Hence, these two conditions ensure that the size of the bounding sets is relatively small without worsening the important approximation conditions.

If $\mathcal{L}$ is a lower bound set of $\min(D)$ and $\mathcal{N}$ is an upper bound set of $\min(D)$ in the sense of Definition 3.6, then the set

$$\mathcal{S}(\mathcal{L}, \mathcal{N}) := (\mathcal{L} + \mathbb{R}^m_+) \setminus (\mathcal{N} + \mathbb{R}^m_+)$$

is called the *search area* (or search region) of $\min(D)$ given $\mathcal{L}$ and $\mathcal{N}$.

The search area describes the region that remains to be searched for further minimal elements. However, due to the complement operation, the search area is difficult to determine. Consequently, the aim is to compute a set $\mathcal{U} = \mathcal{U}(\mathcal{N}) \subseteq \mathbb{R}^m$, which depends on the set $\mathcal{N}$, such that the search area can be represented as

$$\mathcal{S}(\mathcal{L}, \mathcal{N}) = (\mathcal{L} + \mathbb{R}^m_+) \cap (\mathcal{U}(\mathcal{N}) - \mathbb{R}^m_+).$$

Note that this representation has the algebraic form of an enclosure with the lower bound set $\mathcal{L}$ and the upper bound set $\mathcal{U}(\mathcal{N})$. Such a set $\mathcal{U}(\mathcal{N})$ is given by the so-called local upper bound set (see Section 4.1).

Note that there are also other types of enclosure concepts as, for example, the concept of a ($\theta$-)pseudo enclosure from [18, Definition 3.2]. The main difference to an enclosure $E(L, U)$ in the sense of Definition 3.1 is that for a ($\theta$-)pseudo enclosure $E(L, U^\theta)$ the bounding set $L$ is a lower bound set of a nondominated set $\mathrm{nd}(f, \Omega)$, while the bounding set $U^\theta$ is only an upper bound set of the nondominated set $\mathrm{nd}(f, \Omega_\theta)$ of a relaxed multi-objective optimization problem with a relaxed feasible region $\Omega_\theta$ for a parameter $\theta$. We emphasize that this concept is also included in the general concept of an enclosure in the sense of Definition 3.5.

In the remainder, we use the general concept of an enclosure and lower and upper bound sets in the sense of Definition 3.5.

## 3.2 Properties of enclosures

We provide the major properties of enclosures for developing enclosure-based approximation algorithms, such as reducing the size of bounding sets, creating enclosures with nonempty interiors, and creating enclosures that coincide with the closure of their interiors. The results in this section are mainly based on [8].

First, to decrease the number of elements in the lower and upper bound sets of an enclosure without changing the enclosure and to obtain stable bounding sets, one can consider the minimal and maximal sets of the bounding sets. Some approximation algorithms such as [19] require that the bounding sets $L$ and $U$ satisfy the conditions $L = \min(L)$ or $U = \max(U)$. The following result is a simplified version of [8, Proposition 3.2].

**Proposition 3.7** Let $L, U \subseteq \mathbb{R}^m$ be two compact sets. Then it holds that $E(L, U) = E(\min(L), \max(U))$.

*Proof.* We show both set inclusions. First, let $z \in E(\min(L), \max(U))$. Because we have $\min(L) \subseteq L$ and $\max(U) \subseteq U$, it follows that $\min(L) + \mathbb{R}^m_+ \subseteq L + \mathbb{R}^m_+$ and $\max(U) - \mathbb{R}^m_+ \subseteq U - \mathbb{R}^m_+$. This implies $z \in E(\min(L), \max(U)) = (\min(L) + \mathbb{R}^m_+) \cap (\max(U) - \mathbb{R}^m_+) \subseteq (L + \mathbb{R}^m_+) \cap (U - \mathbb{R}^m_+) = E(L, U)$.

Furthermore, let $z \in E(L, U)$. As $L$ is compact, it has the domination property w.r.t. $\mathbb{R}^m_+$ and as $U \subseteq \mathbb{R}^m$ is compact, it has the domination property w.r.t. $-\mathbb{R}^m_+$. Thus, we get $L \subseteq \min(L) + \mathbb{R}^m_+$ and $U \subseteq \max(U) - \mathbb{R}^m_+$. It follows that $L + \mathbb{R}^m_+ \subseteq \min(L) + \mathbb{R}^m_+$ and $U - \mathbb{R}^m_+ \subseteq \max(U) - \mathbb{R}^m_+$. This implies $z \in E(L, U) = (L + \mathbb{R}^m_+) \cap (U - \mathbb{R}^m_+) \subseteq (\min(L) + \mathbb{R}^m_+) \cap (\max(U) - \mathbb{R}^m_+) = E(\min(L), \max(U))$. $\square$

Second, we present a representation of the interior of an enclosure and investigate when it is nonempty and when an enclosure coincides with the closure of its interior. These properties are important for initializing enclosure algorithms such as, for example, [12, 13, 16, 26, 30]. These algorithms compute (generalized) local upper bound sets that require initial sets such as boxes or enclosures at the beginning of the respective algorithm. These initial sets are often assumed to possess a nonempty interior or to coincide with the closure of its interior. These properties are also required when applying warm-start strategies where the initial set itself is an enclosure as in [13] and when approximating optimal sets as by Theorem 4.19, Theorem 4.20, and Theorem 4.22.

Similarly to the representation (3.2) of an enclosure as a union of closed boxes, there is also a representation of the interior of an enclosure by open boxes, where only those pairs of bounds are considered for which the associated boxes have nonempty interior.

According to [8, Proposition 3.3], for two bounding sets $L, U \subseteq \mathbb{R}^m$, the interior of the enclosure $E(L, U)$ is given by

$$\operatorname{int}(E(L, U)) = \bigcup_{(l,u) \in L \times U, l < u} (l, u) = (L + \operatorname{int}(\mathbb{R}^m_+)) \cap (U - \operatorname{int}(\mathbb{R}^m_+)). \tag{3.4}$$

An enclosure with a nonempty interior can be achieved by shifting at least one bounding set.

**Proposition 3.8** ([8, Proposition 3.4]) Let $L, U \subseteq \mathbb{R}^m$ be two sets such that $E(L, U)$ is nonempty, set $L' := L - \{\sigma^L e\}$ and $U' := U + \{\sigma^U e\}$ for $\sigma^L \geq 0$ and $\sigma^U \geq 0$. If $\sigma^L + \sigma^U > 0$, then $\operatorname{int}(E(L - \{\sigma^L e\}, U + \{\sigma^U e\})) \neq \emptyset$.

*Proof.* Because the enclosure $E(L, U)$ is nonempty, there exists some point $z \in E(L, U)$. By the representation of the enclosure (3.2), we find an $l \in L$ and a $u \in U$ with $l \leq z \leq u$. Because the offsets satisfy $\sigma^L, \sigma^U \geq 0$ and $\sigma^L + \sigma^U > 0$, we obtain $\sigma^L > 0$ or $\sigma^U > 0$. On the one hand, if $\sigma^L > 0$, then we have

$$l - \sigma^L e < l \leq z \leq u \leq u + \sigma^U e.$$

We consider the point $\tilde{z} := 0.5(l - \sigma^L e + u)$. We conclude from (3.4) that $\tilde{z} \in (l - \sigma^L e, u + \sigma^U e) \subseteq \operatorname{int}(E(L - \{\sigma^L e\}, U + \{\sigma^U e\}))$. On the other hand, if $\sigma^U > 0$, then we have

$$l - \sigma^L e \leq l \leq z \leq u < u + \sigma^U e.$$

We consider the point $\tilde{z} := 0.5(l + u + \sigma^U e)$. We conclude from (3.4) that $\tilde{z} \in (l - \sigma^L e, u + \sigma^U e) \subseteq \operatorname{int}(E(L - \{\sigma^L e\}, U + \{\sigma^U e\}))$. $\square$

Next, to ensure that an enclosure coincides with the closure of its interior, it is enough to have that all boxes in the representation (3.2) have nonempty interior.

**Proposition 3.9** ([8, Proposition 3.5]) Let $L', U' \subseteq \mathbb{R}^m$ be two nonempty, finite sets such that $\operatorname{int}([l, u]) \neq \emptyset$ for all $l \in L'$ and for all $u \in U'$ with $l \leq u$. Then it holds that $E(L', U') = \operatorname{cl}(\operatorname{int}(E(L', U')))$.

*Proof.* The condition that for each $l \in L'$ and $u \in U'$ with $l \leq u$ we have $\operatorname{int}([l, u]) \neq \emptyset$ means that $l < u$ for all $l \in L'$ and $u \in U'$ with $l \leq u$. This implies $[l, u] = \operatorname{cl}(\operatorname{int}([l, u]))$ for all $l \in L'$ and $u \in U'$ with $l \leq u$. Since the sets $L'$ and $U'$ are finite, we can interchange the closure operation and the formation of the union to obtain

$$E(L', U') = \bigcup_{(l,u) \in L' \times U', l \leq u} [l, u] = \bigcup_{(l,u) \in L' \times U', l \leq u} \operatorname{cl}(\operatorname{int}([l, u])) = \operatorname{cl}\left( \bigcup_{(l,u) \in L' \times U', l \leq u} \operatorname{int}([l, u]) \right).$$

By [40, Theorem 1.4.5], we can swap the interior operation and the formation of the union within the closure operation to obtain

$$\operatorname{cl}\left( \bigcup_{(l,u) \in L' \times U', l \leq u} \operatorname{int}([l, u]) \right) = \operatorname{cl}\left( \operatorname{int}\left( \bigcup_{(l,u) \in L' \times U', l \leq u} [l, u] \right) \right) = \operatorname{cl}(\operatorname{int}(E(L', U'))).$$

$\square$

The condition $\operatorname{int}([l, u]) \neq \emptyset$ for all $l \in L'$ and for all $u \in U'$ with $l \leq u$ from Proposition 3.9 is only a sufficient condition for the property $E(L', U') = \operatorname{cl}(\operatorname{int}(E(L', U')))$. This means that the condition $E(L', U') = \operatorname{cl}(\operatorname{int}(E(L', U')))$ can be satisfied even if there are bounds $l \in L'$ and $u \in U'$ with $l \leq u$ such that $\operatorname{int}([l, u]) = \emptyset$. This can be seen by the following example.

**Example 3.10** ([8, Example 3.6]) We consider the sets $L' := \{(1, 2)^\top, (2, 1)^\top\}$ and $U' := \{(2, 4)^\top, (3, 3)^\top\}$ that are visualized in Figure 3. Then it holds $E(L', U') = \operatorname{cl}(\operatorname{int}(E(L', U')))$. However, we have $\operatorname{int}([(2, 1)^\top, (2, 4)^\top]) = \emptyset$. Hence, the assumption of Proposition 3.9 is not necessary for $E(L', U') = \operatorname{cl}(\operatorname{int}(E(L', U')))$.

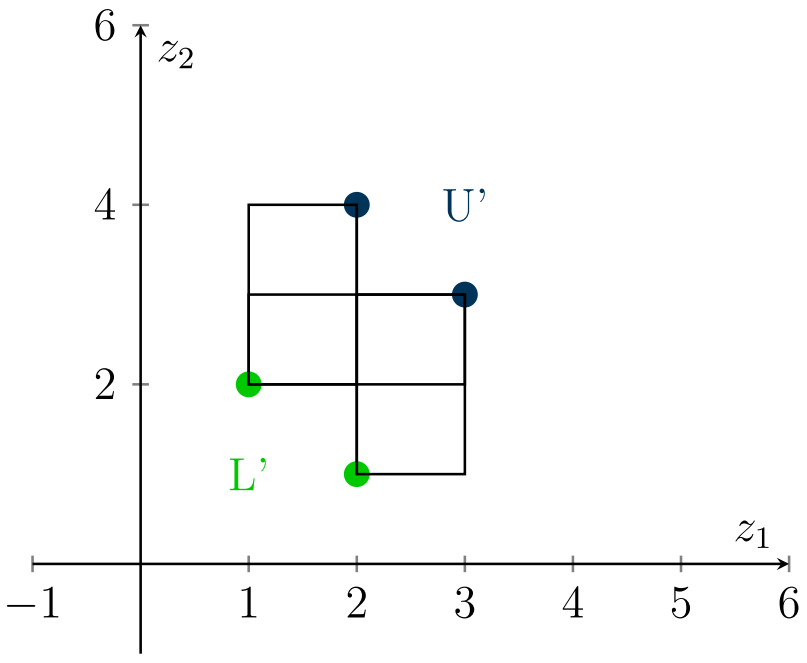

Figure 3: Bounding sets $L'$ and $U'$ and enclosure $E(L', U')$ from Example 3.10 (see [8, Figure 2])

The following theorem provides an upper bound on the sum of the shifts of the bounding sets of a given enclosure such that the resulting enclosures coincide with the closure of its interior. Note that, when the feasible set of (3.5) is empty, then we will use the convention $\inf \emptyset = +\infty$. This means that the shifts can be chosen arbitrarily large.

**Theorem 3.11** ([8, Theorem 3.8]) Let $L, U \subseteq \mathbb{R}^m$ be two nonempty, finite sets, set $L' := L - \{\sigma^L e\}$ and $U' := U + \{\sigma^U e\}$ for $\sigma^L \geq 0$ and $\sigma^U \geq 0$, and define

$$\rho := \inf_{(l,u,i)} \{l_i - u_i \in \mathbb{R} \mid (l, u) \in L \times U, i \in \{1, \ldots, m\} \colon u_i - l_i < 0\}. \tag{3.5}$$

If $0 < \sigma^L + \sigma^U < \rho$, then $E(L', U') = \operatorname{cl}(\operatorname{int}(E(L', U')))$.

*Proof.* For $E(L', U') = \emptyset$, the claim is clearly satisfied. Thus, we consider $E(L', U') \neq \emptyset$. By Proposition 3.9, it suffices to show that for all $l' \in L'$ and $u' \in U'$ with $l' \leq u'$ it holds $\operatorname{int}([l', u']) \neq \emptyset$ or equivalently $l' < u'$. We verify this property by contradiction and assume that there exist $l' \in L'$ and $u' \in U'$ with $l' \leq u'$ and an index $i \in \{1, \ldots, m\}$ such that $l'_i = u'_i$. By the definition of the bounding sets $L'$ and $U'$, there are bounds $l \in L$ and $u \in U$ with $l' = l - \sigma^L e$ and $u' = u + \sigma^U e$. It follows that

$$0 = l'_i - u'_i = l_i - u_i - (\sigma^L + \sigma^U).$$

On the one hand, let $l_i - u_i \leq 0$. Then, as $0 < \sigma^L + \sigma^U$, the inequality

$$0 = l_i - u_i - (\sigma^L + \sigma^U) \leq 0 - (\sigma^L + \sigma^U) < 0$$

yields a contradiction. On the other hand, let $l_i - u_i > 0$. Then, as $\sigma^L + \sigma^U < \rho$, the inequality

$$0 = l_i - u_i - (\sigma^L + \sigma^U) \geq \rho - (\sigma^L + \sigma^U) > 0$$

yields a contradiction. $\square$

## 3.3 Width of an enclosure

In the following, we present the width of an enclosure as a quality measure and provide some of its properties. We mainly consider the results in [8, 16].

The concept of the width of an enclosure has been introduced in [16] to generalize a quality measure of an approximation in singleobjective optimization algorithms to multiobjective optimization. In each iteration of an optimization algorithm, a lower bound $lb'$ and an upper bound $ub'$ of the minimal value $v$ of the singleobjective optimization problem are calculated. In the end, these bounds should satisfy the termination criterion $ub' - lb' < \varepsilon$ for some optimality tolerance $\varepsilon > 0$. The difference $ub' - lb'$ can be interpreted as the length of the interval $[lb', ub']$. Because for each $x \in \Omega$ with $f(x) \in [lb', ub'] \cap f(\Omega)$ we have

$$lb' \leq v \leq f(x) \leq ub' < lb' + \varepsilon \leq v + \varepsilon,$$

the termination criterion $ub' - lb' < \varepsilon$ means that all points with $f(x)$ in the interval $[lb', ub'] \cap f(\Omega)$ are $\varepsilon$-minimal. This means that the values $f(x)$ are contained in the set $[v, v + \varepsilon) \cap f(\Omega)$. As enclosures are generalizations of unions of closed intervals, a natural extension of the length of the box $ub' - lb'$ for multiobjective optimization is to consider the width $w(E(L, U))$ of an enclosure $E(L, U)$ (see (3.6)). Then, for multiobjective optimization, the termination criterion $ub' - lb' < \varepsilon$ transfers to the width of an enclosure being smaller than a given optimality tolerance $\varepsilon > 0$. Thus, all points in the set $E(L, U) \cap f(\Omega)$ shall be $\varepsilon$-minimal points of $f(\Omega)$ if $w(E(L, U)) < \varepsilon$ holds (see Proposition 3.17). In this sense, the width of an enclosure serves as a quality measure of the enclosure.

More precisely, we consider an enclosure $E(L, U)$ with its lower bound set $L \subseteq \mathbb{R}^m$ and its upper bound set $U \subseteq \mathbb{R}^m$. According to [16], we define as a quality measure for such an enclosure its *width* $w(E(L, U))$, which is given by the supremum of the optimization problem

$$\sup_{(z,t) \in \mathbb{R}^{m+1}} t \quad s.t. \quad z, z + te \in E(L, U),\ t \geq 0. \tag{3.6}$$

Note that the objective of (3.6) coincides for $t \geq 0$ with $\|(z + te) - z\|_2 / \sqrt{m} = t$. This means that in (3.6) we are searching for the maximal normalized distance between two points $z \in \mathbb{R}^m$ and $z + te \in \mathbb{R}^m$ for a nonnegative scalar $t$ such that both points are contained in the enclosure. We emphasize that $w(E(L, U)) \in \mathbb{R} \cup \{-\infty, +\infty\}$ and, as the enclosure can be empty, we use the convention $\sup \emptyset := -\infty$. Note that the enclosure $E(L, U)$ is nonempty if and only if $w(E(L, U)) \geq 0$.

Because an enclosure can be represented by (3.2) as a union of boxes, an alternative definition of the width of an enclosure is given by the supremum of the optimization problem

$$\sup_{(l,u) \in \mathbb{R}^{2m}} s(l, u) \quad s.t. \ (l, u) \in L \times U,\ l \leq u. \tag{3.7}$$

Here, for $l \in L$ and $u \in U$ with $l \leq u$ the number

$$s(l, u) := \min_{i=1,\ldots,m} (u_i - l_i),$$

called the *shortest edge length* of the box $[l, u]$, is the length of one of the shortest edges of the box $[l, u]$. This means that in problem (3.7) we determine the longest shortest edge length over all boxes $[l, u]$ for $(l, u) \in L \times U$ with $l \leq u$.

The following example illustrates the concept of width of an enclosure and how it can be calculated.

**Example 3.12** We consider the enclosure $E(L,U)$ from Example 3.2. To determine the width of the enclosure, we search in Figure 1 for the longest line segment in the direction of the all-ones vector, which is contained within the enclosure (see Proposition 3.16). We see that, for example, the line segment $\left\{(-1.5, (11-\sqrt{2})/14)^\top) + te \;\middle|\; t \in [0, 0.5]\right\}$ satisfies this property. Thus, the point $(\bar{z}, \bar{t}) := ((-1.5, (11-\sqrt{2})/14)^\top), 0.5)$ is a maximal solution of (3.6) and we get $w(E(L,U)) = 0.5$. Alternatively, we compute the longest shortest edge length of the closed boxes from the representation of the enclosure and obtain

$$
\begin{array}{cccc}
s(l^1,u^1) = 0.5, & s(l^2,u^1) = 0, & s(l^2,u^2) = 1 - \frac{\sqrt{2}}{2}, & s(l^2,u^3) = 0, \\
s(l^3,u^2) = 0, & s(l^3,u^3) = 1 - \frac{\sqrt{2}}{2}, & s(l^3,u^4) = 0, & s(l^4,u^4) = 0.5.
\end{array}
$$

Consistent with Lemma 3.13, the width of the enclosure is given by

$$w(E(L,U)) = 0.5 = \max_{(l,u) \in L \times U, l \leq u} s(l,u).$$

We emphasize that the problems (3.6) and (3.7) possess the same supremum. The following result and its proof are based on [16, Lemma 3.2].

**Lemma 3.13** Let $L, U \subseteq \mathbb{R}^m$ be two sets. Then the supremum of (3.6) and the supremum of (3.7) coincide.

*Proof.* We show the assertion by transforming the optimization problem (3.6) into the optimization problem (3.7). Recall that we have $E(L,U) \neq \emptyset$ if and only if there exists a pair $(l,u) \in L \times U$ with $l \leq u$. Thus, if the feasible sets of (3.6) and (3.7) are both empty, then each supremum is set to $-\infty$. Hence, it is sufficient to show the assertion in the case that both feasible sets are nonempty.

Since the objective function of (3.6) is independent of the variable $z$, (3.6) can be rewritten as

$$\sup_{t \in \mathbb{R}} \; t \quad s.t. \quad t \geq 0, \; \exists z \in \mathbb{R}^m \colon z, z + te \in E(L,U). \tag{3.8}$$

In the following, we transform the corresponding feasible set in multiple steps so that the suprema remain the same. We start by simplifying the existence constraint to obtain

$$t \geq 0, \; \exists z \in \mathbb{R}^m \colon z \in L + \mathbb{R}^m_+, z + te \in U - \mathbb{R}^m_+. \tag{3.9}$$

The equivalence of (3.8) and (3.9) is given by the following reasons. On the one hand, let $t \geq 0$ and let $z \in \mathbb{R}^m$ exist with $z, z + te \in E(L,U)$. This directly implies $z \in L + \mathbb{R}^m_+$ and $z + te \in U - \mathbb{R}^m_+$. On the other hand, let $t \geq 0$ and let $z \in \mathbb{R}^m$ satisfy $z \in L + \mathbb{R}^m_+$ and $z + te \in U - \mathbb{R}^m_+$. Then, as $t \geq 0$, we have $z + te \in L + \mathbb{R}^m_+$ and $z \in \{z + te\} - \mathbb{R}^m_+ \subseteq U - \mathbb{R}^m_+$.

Next, we make the lower and upper bounds explicit by requiring their existence and consider the constraints

$$t \in \mathbb{R}, \; \exists (l,u) \in L \times U \colon 0 \leq te \leq u - l. \tag{3.10}$$

We verify that (3.9) can be transformed to (3.10). On the one hand, let $t \geq 0$ and let $z \in \mathbb{R}^m$ exist with $z \in L + \mathbb{R}^m_+$ and $z + te \in U - \mathbb{R}^m_+$. Then, we find $l \in L$ and $u \in U$ as well as $k, \bar{k} \in \mathbb{R}^m_+$ such that $z = l + k$ and $z + te = u - \bar{k}$. Because $t \geq 0$, this implies

$$0 \leq te = (z + te) - z = u - \bar{k} - (l + k) = u - l - (k + \bar{k}) \leq u - l.$$

Hence, the condition (3.10) holds. On the other hand, let $t \in \mathbb{R}$ and let $(l, u) \in L \times U$ exist with $0 \leq te \leq u - l$. Then we have $t \geq 0$ and the point $z := l$ satisfies $z \in L + \mathbb{R}^m_+$. We also get $z + te = l + te \leq l + (u - l) = u$. This yields $z + te \in U - \mathbb{R}^m_+$. Thus, condition (3.9) holds.

We explicitly compute the upper bound $s(l, u)$ for $t$ and obtain that (3.10) is equivalent to

$$t \in \mathbb{R}, \exists (l, u) \in L \times U, l \leq u \colon 0 \leq t \leq s(l, u).$$

Because the objective function is independent of the bounds $l$ and $u$, the existence of these bounds can be replaced by using the bounds $l$ and $u$ as auxiliary variables. Thus, we obtain the optimization problem

$$\sup_{(l,u,t) \in \mathbb{R}^{2m+1}} t \quad s.t. \ (l, u) \in L \times U, l \leq u \colon 0 \leq t \leq s(l, u). \tag{3.11}$$

By taking for each $l, u \in L \times U$ with $l \leq u$ the upper bound $s(l, u)$ of $t$, we obtain that the optimization problem (3.11) can be reformulated as the optimization problem (3.7). $\square$

As a consequence of Lemma 3.13, independently of the option (3.6) or (3.7) that was used to calculate the width of an enclosure $E(L, U)$, we denote it by $w(E(L, U))$. In order to compare the width for different enclosures, we emphasize the dependence of the width problems (3.6) and (3.7) on the respective bounding sets $L$ and $U$ by adding the specification “w.r.t. $L$ and $U$”.

**Remark 3.14** ([8, Remark 3.11]) If there exists $(l, u) \in L \times U$ with $l \leq u$, the constraint $l \leq u$ can be omitted in (3.7). This allows an easier computation of the width of an enclosure. This has been used, for example, in the algorithms presented in [15, 38]. Recall that by (3.2) there exists $(l, u) \in L \times U$ with $l \leq u$ if and only if $E(L, U) \neq \emptyset$.

We can achieve the existence of a maximal solution of (3.6) and (3.7) when an enclosure $E(L, U)$ is nonempty and both bounding sets $L$ and $U$ are nonempty and compact. This result immediately follows for the optimization problem (3.7) by the Weierstrass theorem. Alternatively, note that for two nonempty, compact sets $L, U \subseteq \mathbb{R}^m$, the enclosure $E(L, U)$ is a compact set. Hence, one can also apply [8, Proposition 3.22] for the set $E(L, U)$ to directly obtain the existence of a maximal solution $(z^*, t^*) \in \mathbb{R}^{m+1}$ of the optimization problem (3.6) with $w(E(L, U)) = t^*$.

**Proposition 3.15** ([16, Lemma 3.3]) Let $L, U \subseteq \mathbb{R}^m$ be nonempty and compact sets and let $E(L, U)$ be nonempty. Then the problems (3.6) and (3.7) are solvable. In particular, the width $w(E(L, U))$ is a real number, and there exists some box $[l^*, u^*]$ with $(l^*, u^*) \in L \times U$, $l^* \leq u^*$ and $w(E(L, U)) = s(l^*, u^*)$.

Note that whenever a maximal solution $(\bar{z}, \bar{t}) \in \mathbb{R}^{m+1}$ of the width problem (3.6) exists, then the line segment $\left\{ \bar{z} + te \mid t \in [0, \bar{t}] \right\}$ is completely contained in the enclosure:

**Proposition 3.16** ([8, Proposition 3.13]) Let $L, U \subseteq \mathbb{R}^m$ be two sets and let $(\bar{z}, \bar{t}) \in \mathbb{R}^{m+1}$ be a maximal solution of (3.6). Then it holds that $\bar{z} + te \in E(L, U)$ for all $t \in [0, \bar{t}]$.

In the definition of an enclosure, Definition 3.5, the bounding sets $L$ and $U$ are not supposed to be compact, i.e., closed and bounded. Consequently, as mentioned in [8] and visualized in [8, Figure 4], even the width of a closed enclosure can be minus infinity when it is empty, plus infinity, finite and attained, or finite and not attained.

The width of an enclosure is often applied as a stopping criterion, for example, in [12, 13, 14, 16, 17, 18, 26] in the respective algorithm. The reason for this is that it allows us to verify whether an image point $f(\bar{x})$ in the resulting enclosure $E(L, U)$ of the algorithm at termination is an $\varepsilon$-(weakly) nondominated point of (2.1) and thus the preimage point $\bar{x} \in \Omega$ is an $\varepsilon$-(weakly) efficient point of (2.1). In the subsequent result, we show that enclosures and their width are suitable to determine $\varepsilon$-(weakly) minimal elements of $S$. Note that [16, Lemma 3.1] only deals with $\varepsilon$-nondominated points of a multiobjective optimization problem of type (2.1) while [8, Proposition 3.15] even considers the approximation of the more general solution concept of $\varepsilon$-(weakly) minimal points of a given set $T \subseteq \mathbb{R}^m$ w.r.t. another set $S \subseteq \mathbb{R}^m$. The latter appears, for example, in [18] to approximate the nondominated set of a multiobjective optimization problem for which the feasible set is relaxed by a small violation of the constraints. In this case, the set $S$ is simply the image set of the feasible set under the objective function, while the set $T$ represents the image set of the relaxed feasible set under the objective function. The setting of the following proposition is visualized in Figure 4.

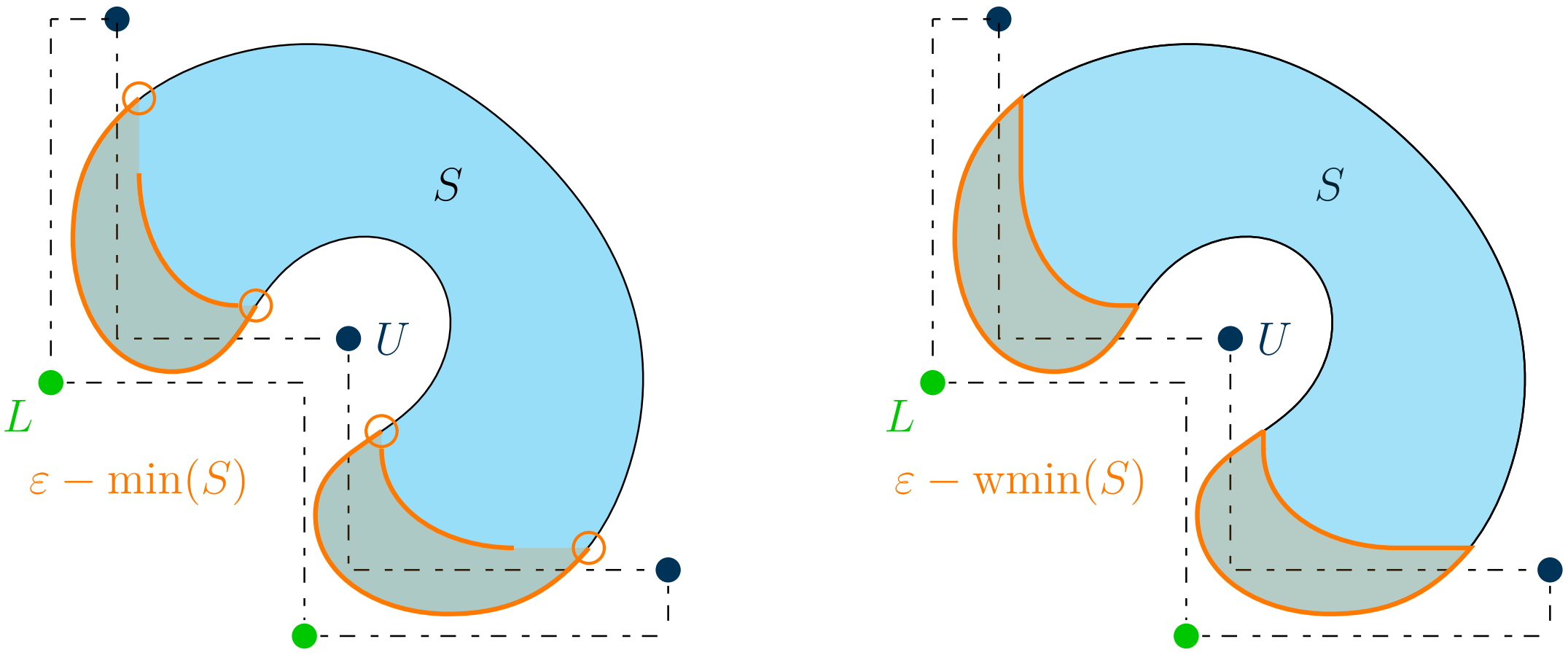

Figure 4: The $\varepsilon$-minimal set of $S$ (left) and the $\varepsilon$-weakly minimal set of $S$ (right), each of them shown in orange, according to the setting of Proposition 3.17 with the lower bound set $L$ in light green and the upper bound set $U$ in dark blue. The thick orange lines belong to the optimal sets, while the unfilled orange points do not belong to the optimal sets. The set $S$ is illustrated in light blue. This figure is based on the more general version from [8, Figure 6].

**Proposition 3.17** Let the set $S \subseteq \mathbb{R}^m$ be compact, let the set $L \subseteq \mathbb{R}^m$ satisfy $\min(S) \subseteq L + \mathbb{R}^m_+$, let $U \subseteq \mathbb{R}^m$ be a set, and let $\varepsilon > 0$.

(a) Let $w(E(L, U)) < \varepsilon$. Then it holds $E(L, U) \cap S \subseteq \varepsilon - \min(S)$.

(b) Let $w(E(L, U)) \leq \varepsilon$. Then it holds $E(L, U) \cap S \subseteq \varepsilon - \mathrm{wmin}(S)$.

*Proof.* When the set $S$ is empty, then there is nothing to show. We assume that the set $S$ is nonempty.

First, we show assertion (a). Let $\bar{z} \in E(L, U) \cap S$. We prove (2.4) by contradiction. As $\bar{z} \in S$, we assume that there exists

$$z \in (\{\bar{z} - \varepsilon e\} - (\mathbb{R}^m_+ \setminus \{0\})) \cap S.$$

On the one hand, since $S$ is nonempty and compact, it has the domination property w.r.t. $\mathbb{R}^m_+$. Thus, since $\min(S) \subseteq L + \mathbb{R}^m_+$, it holds

$$z \in S \subseteq \min(S) + \mathbb{R}^m_+ \subseteq L + \mathbb{R}^m_+.$$

On the other hand, we have

$$z \in \{\bar{z} - \varepsilon e\} - (\mathbb{R}^m_+ \setminus \{0\}) \subseteq U - \mathbb{R}^m_+ - \operatorname{int}(\mathbb{R}^m_+) - (\mathbb{R}^m_+ \setminus \{0\}) \subseteq U - \mathbb{R}^m_+.$$

Furthermore, as $z \in L + \mathbb{R}^m_+$ and $\varepsilon > 0$, it holds $z + \varepsilon e \in L + \mathbb{R}^m_+$ and $z + \varepsilon e \in \{\bar{z}\} - (\mathbb{R}^m_+ \setminus \{0\}) \subseteq U - \mathbb{R}^m_+$. Hence, we obtain $z, z + \varepsilon e \in E(L, U)$ and $\varepsilon > 0$. This means that $(z, \varepsilon) \in \mathbb{R}^{m+1}$ is a feasible point of (3.6). Thus, we get $\varepsilon \leq w(E(L, U))$. This contradicts $w(E(L, U)) < \varepsilon$.

Second, we verify claim (b). Let $\bar{z} \in E(L, U) \cap S$. We prove (2.3) by contradiction. As $\bar{z} \in S$, we assume that there exists

$$z \in (\{\bar{z} - \varepsilon e\} - \operatorname{int}(\mathbb{R}^m_+)) \cap S.$$

On the one hand, since $S$ is nonempty and compact, it has the domination property w.r.t. $\mathbb{R}^m_+$. Thus, since $\min(S) \subseteq L + \mathbb{R}^m_+$, it holds

$$z \in S \subseteq \min(S) + \mathbb{R}^m_+ \subseteq L + \mathbb{R}^m_+.$$

On the other hand, it is

$$z \in \{\bar{z} - \varepsilon e\} - \operatorname{int}(\mathbb{R}^m_+) \subseteq U - \mathbb{R}^m_+ - \operatorname{int}(\mathbb{R}^m_+) - \operatorname{int}(\mathbb{R}^m_+) \subseteq U - \operatorname{int}(\mathbb{R}^m_+).$$

Furthermore, it holds

$$z + \varepsilon e \in \{\bar{z}\} - \operatorname{int}(\mathbb{R}^m_+) \subseteq U - \operatorname{int}(\mathbb{R}^m_+).$$

Thus, we find some $\tilde{\varepsilon} > 0$ such that $z + (\varepsilon + \tilde{\varepsilon})e = (z + \varepsilon e) + \tilde{\varepsilon} e \in U - \mathbb{R}^m_+$. As $z \in L + \mathbb{R}^m_+$ and $\varepsilon + \tilde{\varepsilon} \geq 0$, it holds $z + (\varepsilon + \tilde{\varepsilon})e \in L + \mathbb{R}^m_+$. Hence, we obtain $z, z + (\varepsilon + \tilde{\varepsilon})e \in E(L, U)$. This means that $(z, \varepsilon + \tilde{\varepsilon}) \in \mathbb{R}^{m+1}$ is a feasible point of (3.6). Because $\tilde{\varepsilon} > 0$, we get $\varepsilon < \varepsilon + \tilde{\varepsilon} \leq w(E(L, U))$. This is a contradiction to $w(E(L, U)) \leq \varepsilon$. $\square$

Furthermore, the width of an enclosure can be used to check whether an enclosure is empty (see [8, Proposition 3.16]). This is of particular interest for discarding tests of global approximation algorithms for nonconvex multiobjective optimization problems (see [8, Proposition 3.10]) such as, for example, in [16, 17, 29].

## 3.4 Calculation and estimation rules for the width of an enclosure

In approximation algorithms, the width of an enclosure is often used as a termination criterion. Sometimes, the width of the resulting enclosure is difficult to compute. As a consequence, for convergence examinations, one can try to estimate the width of the original enclosure by the width of simpler enclosures. In this section, we summarize some important calculation and estimation rules for the width of an enclosure that have been studied in [8].

First, as a basic result, we provide a monotonicity property of the width of an enclosure. This can be applied in convergence examinations when an enclosure has a width that is difficult to compute. Then one can construct a larger enclosure, containing the original one, whose width is easier to calculate. By this, we bound the width of the original enclosure by the width of the new one from above.

**Proposition 3.18** ([8, Proposition 3.17]) Let $L, U \subseteq \mathbb{R}^m$ be two sets and let $L', U' \subseteq \mathbb{R}^m$ be two further sets such that $E(L, U) \subseteq E(L', U')$. Then $w(E(L, U)) \leq w(E(L', U'))$.

We emphasize that in the previous proposition the bounding sets $L, U, L'$ and $U'$ are not assumed to be nonempty and compact, so that the widths $w(E(L, U))$ and $w(E(L', U'))$ can be infinite. Furthermore, a consequence of Proposition 3.18 is that if the bounding sets $L, U$ and $L', U'$ induce the same enclosure, then the widths of these enclosures also coincide:

**Corollary 3.19** ([8, Corollary 3.18]) Let $L, U \subseteq \mathbb{R}^m$ be two sets and let $L', U' \subseteq \mathbb{R}^m$ be two further sets such that $E(L, U) = E(L', U')$. Then $w(E(L, U)) = w(E(L', U'))$.

Often the enclosure is decomposed into smaller ones. The width of the original enclosure is then given by the supremum of the widths of its parts. This property has been used, mostly implicitly, in [12, 13, 14, 26, 30]. In these works, it is used to refine only image boxes for which the shortest edge length is not small enough. An example of such a decomposition is provided in the following example which is based on [8, Example 3.21].

**Proposition 3.20** ([8, Theorem 3.20]) Let $I, J$ be two index sets, let $L^i \subseteq \mathbb{R}^m$ be a set for all $i \in I$, and let $U^j \subseteq \mathbb{R}^m$ be a set for all $j \in J$.

(a) Then it holds

$$w\left(E(\bigcup_{i \in I} L^i, \bigcup_{j \in J} U^j)\right) = \sup_{(i,j) \in I \times J} w(E(L^i, U^j)).$$

(b) Let $\bigcup_{i \in I} L^i$ and $\bigcup_{j \in J} U^j$ be both compact sets. Then it holds

$$w\left(E(\bigcup_{i \in I} L^i, \bigcup_{j \in J} U^j)\right) = w\left(E(\min(\bigcup_{i \in I} L^i), \max(\bigcup_{j \in J} U^j))\right).$$

*Proof.* First, we prove statement (a). We start by showing the inequality $\geq$ of claim (a). Let $\bar{i} \in I$ and $\bar{j} \in J$. We have $L^{\bar{i}} + \mathbb{R}^m_+ \subseteq (\bigcup_{i \in I} L^i) + \mathbb{R}^m_+$ and $U^{\bar{j}} - \mathbb{R}^m_+ \subseteq \left(\bigcup_{j \in J} U^j\right) - \mathbb{R}^m_+$. We obtain

$$E(L^{\bar{i}}, U^{\bar{j}}) \subseteq E\left(\bigcup_{i \in I} L^i, \bigcup_{j \in J} U^j\right).$$

By Proposition 3.18 we derive that $w(E(L^{\bar{i}}, U^{\bar{j}})) \leq w(E(\bigcup_{i \in I} L^i, \bigcup_{j \in J} U^j))$. This implies the inequality $\geq$ of claim (a).

Next, we show the inequality $\leq$ of claim (a). If $E(\bigcup_{i \in I} L^i, \bigcup_{j \in J} U^j) = \emptyset$, then the assertion is obviously true. Otherwise, we have $w(E(\bigcup_{i \in I} L^i, \bigcup_{j \in J} U^j)) \geq 0$. Then there exists a sequence $((z^k, t^k))_{k \in \mathbb{N}} \subseteq \mathbb{R}^{m+1}$ of feasible points of (3.6), w.r.t. $\bigcup_{i \in I} L^i$ and $\bigcup_{j \in J} U^j$, such that $t^k \to w\left(E(\bigcup_{i \in I} L^i, \bigcup_{j \in J} U^j)\right)$ for $k \to \infty$. Let $k \in \mathbb{N}$ be arbitrarily chosen but fixed. By the feasibility of the point $(z^k, t^k)$ we find $l^k \in \bigcup_{i \in I} L^i$ and $u^k \in \bigcup_{j \in J} U^j$ such that

$$l^k \leq z^k \leq z^k + t^k e \leq u^k.$$

Hence, there exist $i^k \in I$ and $j^k \in J$ such that $l^k \in L^{i^k}$ and $u^k \in U^{j^k}$. Then the point $(z^k, t^k) \in \mathbb{R}^{m+1}$ is feasible for (3.6), w.r.t. $L^{i^k}$ and $U^{j^k}$. Thus, we obtain

$$t^k \leq \sup_{(i,j) \in I \times J} w(E(L^i, U^j)).$$

Because $k \in \mathbb{N}$ was arbitrarily chosen, we can take the limit $k \to \infty$ and obtain

$$w(E(\bigcup_{i \in I} L^i, \bigcup_{j \in J} U^j)) \leq \sup_{(i,j) \in I \times J} w(E(L^i, U^j)).$$

Second, we verify assertion (b). As $\bigcup_{i \in I} L^i$ and $\bigcup_{j \in J} U^j$ are both compact, Proposition 3.7 yields

$$E\left(\bigcup_{i \in I} L^i, \bigcup_{j \in J} U^j\right) = E\left(\min(\bigcup_{i \in I} L^i), \max(\bigcup_{j \in J} U^j)\right).$$

Hence, we conclude the assertion by Corollary 3.19. $\square$

In the case where there is only one upper bound set $U \subseteq \mathbb{R}^m$, the statement (a) of Proposition 3.20 becomes

$$w\left(E(\bigcup_{i \in I} L^i, U)\right) = \sup_{i \in I} w(E(L^i, U)).$$

This is important for the enclosure algorithms from [16, 17] as the respective algorithms implicitly create an enclosure by collecting the bounding sets of multiple enclosures. The corresponding lower bound set is constructed from ideal point estimators, and for the upper bound set a local upper bound set is considered.

We support the assertions of Proposition 3.20 by an example that is based on [8, Example 3.21].

**Example 3.21** We define the index sets $I := \{1, 2, 3\}$ and $J := \{1, 2\}$ and consider the bounding sets

$$L^1 := \left\{(1, 3)^\top\right\}, L^2 := \left\{(2, 1)^\top\right\}, L^3 := \left\{(3, 2)^\top\right\}, U^1 := \left\{(5, 5)^\top\right\} \text{ and } U^2 := \left\{(5, 2)^\top\right\}.$$

The enclosure $E(\bigcup_{i \in I} L^i, \bigcup_{j \in J} U^j)$ is induced by all combinations of enclosures $E(L^i, U^j)$ with the lower bound sets $L^i, i \in I$ and the upper bound sets $U^j, j \in J$. The enclosures $E(L^i, U^j)$ for $i \in I$ and $j \in J$ with their respective bounding sets are drawn in Figure 5. A simple computation yields the widths of the induced enclosures, which are given by

$$\begin{array}{lll} w(E(L^1, U^1)) = 2, & w(E(L^2, U^1)) = 3, & w(E(L^3, U^1)) = 2, \\ w(E(L^1, U^2)) = -\infty, & w(E(L^2, U^2)) = 1, & w(E(L^3, U^2)) = 0. \end{array}$$

Because $(2, 1)^\top \leq (3, 2)^\top$ and $(5, 5)^\top \geq (5, 2)^\top$, we have $\min(\bigcup_{i \in I} L^i) = L^1 \cup L^2$ and $\max(\bigcup_{j \in J} U^j) = U^1$. This means that the sets $L^3$ and $U^2$ can be removed from the bounding sets of the enclosure $E(\bigcup_{i \in I} L^i, \bigcup_{j \in J} U^j)$ without changing the enclosure. Because the sets $\bigcup_{i \in I} L^i$ and $\bigcup_{j \in J} U^j$ are nonempty and finite, the assumptions of Proposition 3.20 are satisfied and we derive the desired representations of the width:

$$w\left(E(\bigcup_{i \in I} L^i, \bigcup_{j \in J} U^j)\right) = 3 = \max_{(i,j) \in I \times J} w(E(L^i, U^j))$$

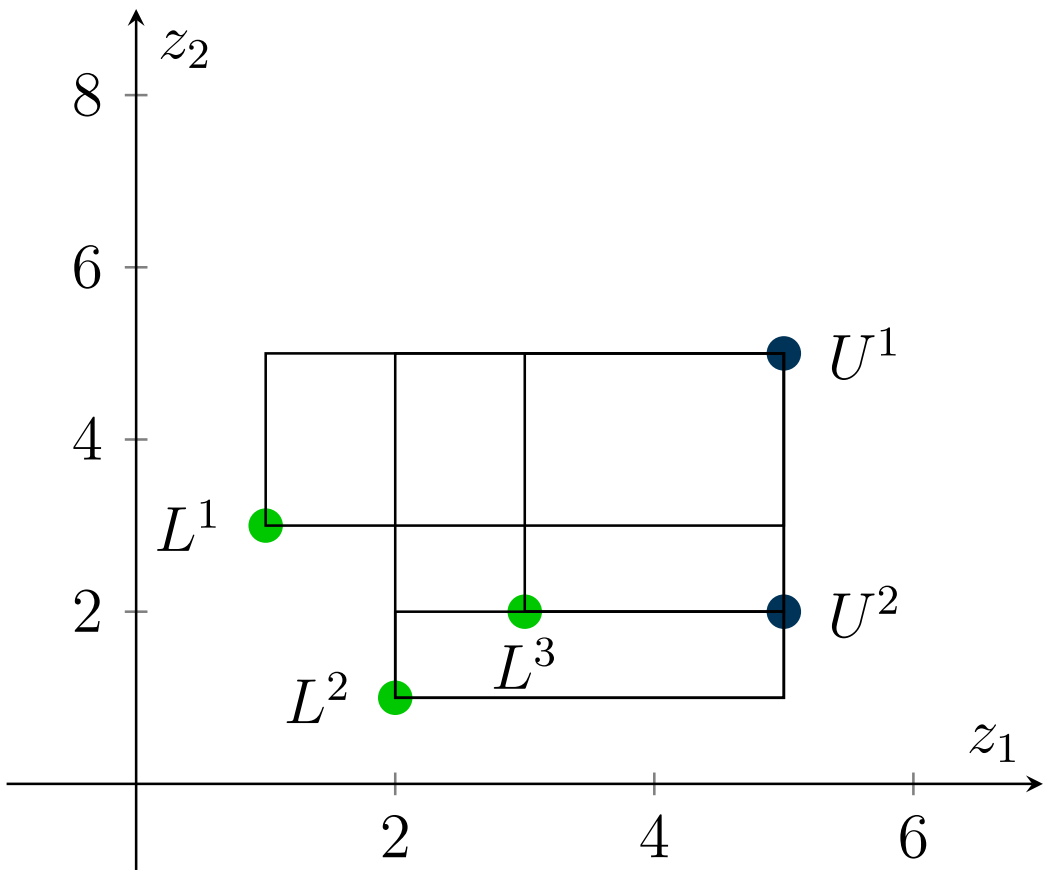

Figure 5: Lower bound sets $L^1, L^2, L^3$ and upper bound sets $U^1, U^2$ and their enclosures from Example 3.21 (see [8, Figure 7]).

and

$$w\left(E(\bigcup_{i\in I} L^i, \bigcup_{j\in J} U^j)\right) = 3 = w\left(E(\min(\bigcup_{i\in I} L^i), \max(\bigcup_{j\in J} U^j))\right).$$

Furthermore, due to Proposition 3.8 and Theorem 3.11, shifting the bounding sets of a given enclosure can create a new one that has nonempty interior and is represented by the closure of its interior. Moreover, when an optimal set is contained in an enclosure, then applying strictly positive shifts $\sigma^L, \sigma^U > 0$ guarantees that the optimal set is contained within the interior of the newly created enclosure. This is particularly of interest to guarantee that the requirements for the approximation results are satisfied; see, for example, Theorem 4.19 and Theorem 4.20. The width of such a shifted enclosure can be calculated from the width of the initial enclosure and the size of the shifts as follows.

**Proposition 3.22** ([8, Proposition 3.19]) Let $L, U \subseteq \mathbb{R}^m$ be two sets such that $E(L, U)$ is nonempty, and let $\sigma^L, \sigma^U \geq 0$. Then it holds $w(E(L - \{\sigma^L e\}, U + \{\sigma^U e\})) = w(E(L, U)) + \sigma^L + \sigma^U$.

In [8] further calculation and estimation rules have been investigated for the width of an enclosure. These include a composition rule and a triangular-like relation. The composition rule (see [8, Theorem 3.24]) provides conditions under which the width of a composed approximation is a multiple of the widths of the individual enclosures. This is of interest in approximation algorithms when the nondominated set is split into several parts and an approximation of each part is calculated. Then the computed approximations are combined to form an approximation of the whole nondominated set. This idea has been applied, for example, in [16, 17, 25, 36]. This resulting approximation can be the union of calculated enclosures or an enclosure defined by the union of the bounding sets of calculated enclosures. In the first case, the approximation does not have to be an enclosure.

The triangular-like relation (see [8, Proposition 3.27, Proposition 3.28]) states that the width of an enclosure is bounded by the sum of the widths of two other enclosures. These are created by the bounding sets of the original enclosure and a suitable intermediate set. This result is useful in convergence examinations of approximation algorithms if the width of an enclosure is difficult to compute and the widths of the constructed enclosures are easier to compute. In addition, if the widths of the more easily computable enclosures become smaller, then the width of the original enclosure also decreases.

# 4 Local lower and upper bound sets

In this section, for bounding sets of enclosures, we present the concepts of local lower and upper bound sets in multiobjective optimization. We show their existence, comment on their finiteness and uniqueness, provide some characterizations of these sets, give some approximation results for the minimal set by these sets, and present algorithms to compute them.

## 4.1 Concepts of local lower and upper bound sets

In [24] the local upper bound set was introduced to characterize in the approximation algorithms the region where the algorithms have to look for new nondominated points to improve the desired approximation. More precisely, one starts by considering an *initial box*, i.e., a nonempty closed box $Z \subseteq \mathbb{R}^m$, which is given by

$$Z := [z^L, z^U] = (\{z^L\} + \mathbb{R}^m_+) \cap (\{z^U) - \mathbb{R}^m_+) \text{ with } z^L, z^U \in \mathbb{R}^m, z^L < z^U. \tag{4.1}$$

This means that the initial box is determined by its lower bound $z^L \in \mathbb{R}^m$ and its upper bound $z^U \in \mathbb{R}^m$ with $z^L < z^U$. By definition, the initial box satisfies $\text{int}(Z) \neq \emptyset$ as well as $Z = \text{cl}(\text{int}(Z))$. We consider a multiobjective optimization problem of type (2.1) and assume that the image set is contained in the interior of the initial box, i.e., $f(\Omega) \subseteq \text{int}(Z)$. Then also the nondominated set lies in the interior of the initial box, i.e., we have $\text{nd}(f, \Omega) \subseteq \text{int}(Z)$. Let us suppose that an approximation algorithm has found some feasible points $N \subseteq f(\Omega)$. We know that no other nondominated point is in the set $\text{int}(Z) \cap (N + \mathbb{R}^m_+)$. This means that we search for new nondominated points in the set $s(N) := \text{int}(Z) \cap (N + \mathbb{R}^m_+)^\complement$. The set $s(N)$ is known as the lower search region. Due to the complement operation, the lower search region is difficult to work with. The aim is to represent the lower search region by simpler sets, known as lower search zones $c(u)$ for $u \in \mathbb{R}^m$. The representation of the lower search region should not contain any redundant lower search zones. This is ensured when no two different lower search zones are contained within one another. These ideas lead to the following concept of local upper bound sets from [24]. We will primarily use this concept of local upper bound sets in the remainder of this chapter. As mentioned in [24], local upper bounds are sometimes also called corner points or upper bounds. The following definition based on [24, Definition 2.3] is taken from [12, Definition 3.2].

**Definition 4.1** Let $Z \subseteq \mathbb{R}^m$ be a box as in (4.1) and let $N \subseteq \text{int}(Z)$ be a finite and stable set. Then the *lower search region* for $N$ is

$$s(N) := \{z \in \text{int}(Z) \mid \forall z' \in N \colon z' \nleq z\} = \text{int}(Z) \cap (N + \mathbb{R}^m_+)^\complement$$

and the *lower search zone* for some $u \in \mathbb{R}^m$ is

$$c(u) := \{z \in \text{int}(Z) \mid z < u\} = \text{int}(Z) \cap (\{u\} - \text{int}(\mathbb{R}^m_+)).$$

A set $U(N) \subseteq Z$ is called a *local upper bound set* given $N$ if

(1) $s(N) = \bigcup\limits_{u \in U(N)} c(u)$,

(2) $\forall u^1, u^2 \in U(N), u^1 \neq u^2 \colon c(u^1) \nsubseteq c(u^2)$.

Each point $u \in U(N)$ is called a *local upper bound*.

Note that it always holds that no point in the point set $N$ is contained in the lower search region, i.e., $s(N) \cap N = \emptyset$. Because $N \subseteq \operatorname{int}(Z)$ is finite and stable, the lower search region is nonempty. Hence, by condition (1), any local upper bound set is nonempty. Moreover, conditions (1) and (2) imply that $c(u) \neq \emptyset$ for all $u \in U(N)$; see also Proposition 4.8. The existence, finiteness, and uniqueness of a local upper bound set will be discussed in Section 4.3. Due to [24, Remark 2.2], the stability condition of the finite point set $N$ can be omitted because the sets $N$ and $\min(N)$ induce the same lower search regions $s(N) = s(\min(N))$. Thus, the associated local upper bound sets coincide, i.e., it holds $U(N) = U(\min(N))$.

The following remark about the reduction of the lower search zone is based on [11, Remark 3.7].

**Remark 4.2** Let $Z \subseteq \mathbb{R}^m$ be a box as in (4.1). For any $u \in Z$, we obtain $u \in \{z^U\} - \mathbb{R}^m_+$. Thus, it holds that $\{u\} - \operatorname{int}(\mathbb{R}^m_+) \subseteq \{z^U\} - \operatorname{int}(\mathbb{R}^m_+)$. Hence, the definition of the lower search zone $c(u)$ for some $u \in Z$ reduces to $c(u) = (\{z^L\} + \operatorname{int}(\mathbb{R}^m_+)) \cap (\{u\} - \operatorname{int}(\mathbb{R}^m_+))$.

By swapping the used order relations, one can define the upper search region, the upper search zones, and the local lower bound set in a similar way. Note that we use lower-case letters for the lower search regions and lower search zones and upper-case letters for the upper search region and upper search zones. Moreover, a point set $N$ always corresponds to a local upper bound set $U(N)$ and a point set $M$ always corresponds to a local lower bound set $L(M)$. In the following, we will mostly consider the more frequently used local upper bound sets and consider local lower bound sets only when there are important differences.

**Definition 4.3** ([12, Definition 3.4]) Let $Z \subseteq \mathbb{R}^m$ be a box as in (4.1) and let $M \subseteq \operatorname{int}(Z)$ be a finite and stable set. Then the *upper search region* for $M$ is

$$S(M) := \{z \in \operatorname{int}(Z) \mid \forall z' \in M \colon z' \ngeqq z\} = \operatorname{int}(Z) \cap (M - \mathbb{R}^m_+)^{\complement}$$

and the *upper search zone* for some $l \in \mathbb{R}^m$ is

$$C(l) := \{z \in \operatorname{int}(Z) \mid z > l\} = \operatorname{int}(Z) \cap (\{l\} + \operatorname{int}(\mathbb{R}^m_+)).$$

A set $L(M) \subseteq Z$ is called a *local lower bound set* given $M$ if

(1) $S(M) = \bigcup\limits_{l \in L(M)} C(l)$,

(2) $\forall l^1, l^2 \in L(M), l^1 \neq l^2 \colon C(l^1) \nsubseteq C(l^2)$.

Each point $l \in L(M)$ is called a *local lower bound*.

Due to [24], for $m = 1$, in Definition 4.1, each finite and stable set $N$ is either the empty set, i.e., $N = \emptyset$, or consists of exactly one point, i.e., $N = \{\bar{z}\}$. The local upper bound set that represents the lower search region is then given by $U(N) = \{z^U\}$ in the first case or by $U(N) = \{\bar{z}\}$ in the second case.

The following three examples illustrate the concept of a local upper bound set in two dimensions. The first provides a concrete calculation. The second discusses the general construction method of the local upper bound set in the bi-objective case and is based on [24, Example 1]. The latter illustrates the use of local upper bound sets for enclosures. An example of a local upper bound set for three objectives can be found in [24, Example 2, Example 3] with the corresponding visualizations in [24, Figure 2, Figure 3].

**Example 4.4** We consider the box $Z = [z^L, z^U]$ where $z^L := (0,0)^\top$ and $z^U := (6,6)^\top$. Let the set $N := \{z^1, z^2\}$ be given by the two points $z^1 := (2,4)^\top$ and $z^2 := (4,2)^\top$. Note that the set $N$ is a finite and stable set and that it holds $N \subseteq \text{int}(Z)$. Moreover, the set $U(N) := \{u^1, u^2, u^3\}$, where $u^1 := (2,6)^\top$, $u^2 := (4,4)^\top$, and $u^3 := (6,2)^\top$, is a local upper bound set given $N$. The lower search zones are given by $c(u^1) = ((0,0)^\top, (2,6)^\top)$, $c(u^2) = ((0,0)^\top, (4,4)^\top)$, and $c(u^3) = ((0,0)^\top, (6,2)^\top)$. This setting is illustrated in Figure 6.

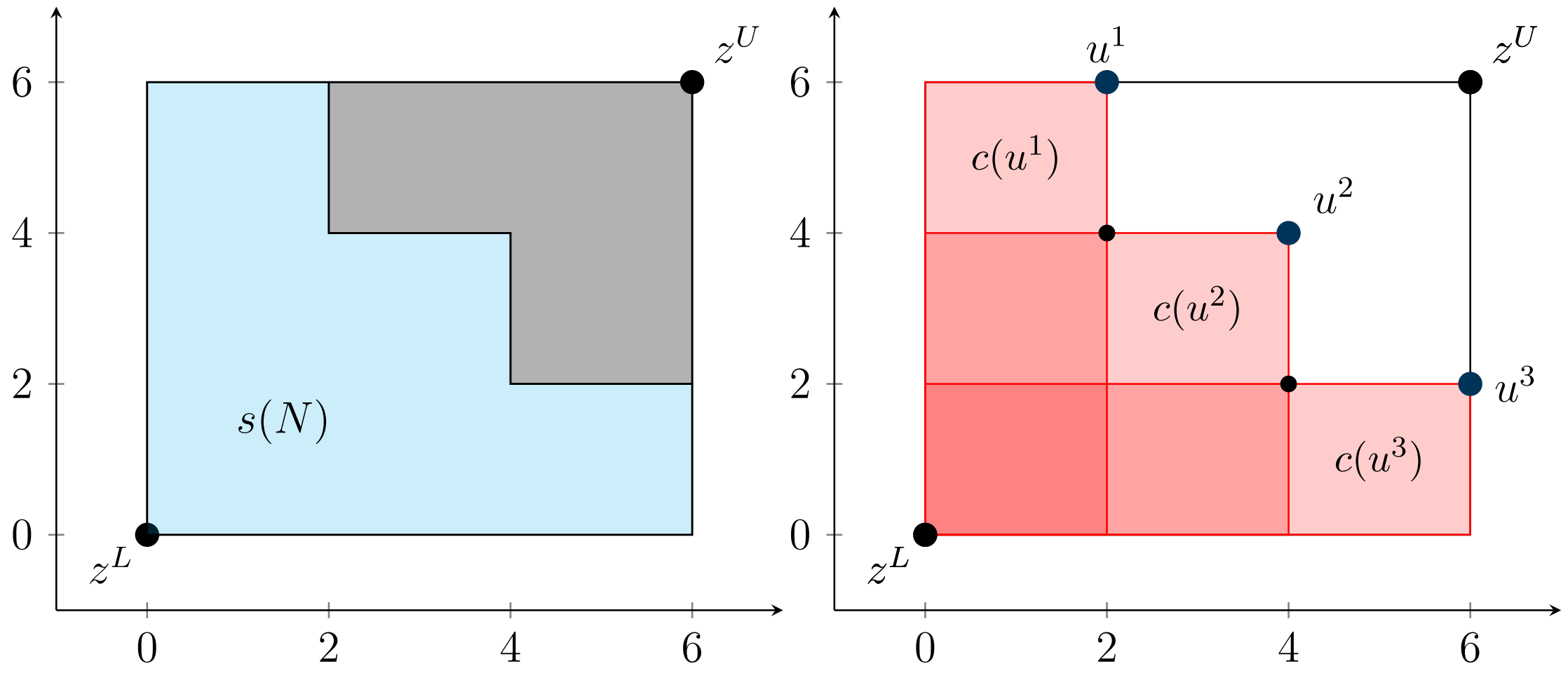

Figure 6: Illustration of Example 4.4: The box $Z$ with its lower bound $z^L$ and its upper bound $z^U$ as well as the lower search region in light blue and the set $(N + \mathbb{R}^m_+) \cap Z$ for $N := \{z^1, z^2\}$ in grey (left), and the local upper bound set $U(N) := \{u^1, u^2, u^3\}$ together with the lower search zones $c(u)$ of each local upper bound $u \in U(N)$ in shades of red (right). This figure is similar to [11, Figure 4].

**Example 4.5** Let $Z \subseteq \mathbb{R}^2$ be an initial box as in (4.1) and let $N \subseteq \text{int}(Z)$ be a finite and stable set. We set $\ell := |N|$. In the case of $N = \emptyset$ it is $\ell := |N| = 0$ and $U(N) = \{z^U\}$ is the only local upper bound set. Otherwise, we consider the finite and stable set

$$N := \{(z_1^1, z_2^1)^\top, (z_1^2, z_2^2)^\top, \ldots, (z_1^\ell, z_2^\ell)^\top\} \subseteq \text{int}(Z)$$

of two-dimensional points $z^k \in \mathbb{R}^2$ for $k \in \{1, \ldots, \ell\}$. For $\ell = 1$, we have $z^L < z^1 < z^U$. For $\ell \geq 2$, in the bi-objective case, any stable set $N \subseteq \text{int}(Z)$ can be ordered such that the values of the first components are strictly increasing and the values of the second components are strictly decreasing. Thus, we can assume that

$$z_1^L < z_1^1 < \cdots < z_1^k < z_1^{k+1} < \cdots < z_1^\ell < z_1^U$$

and

$$z_2^U > z_2^1 > \cdots > z_2^k > z_2^{k+1} > \cdots > z_2^\ell > z_2^L$$

for all $k \in \{1, \ldots, \ell - 1\}$. The lower search region consists of the lower search zones that are induced by pairs of consecutive points of $N$ when considering the bounds of the initial box as endpoints. This means that the local upper bound set $U(N)$ is given by

$$U(N) := \{(z_1^1, z_2^U)^\top, (z_1^2, z_2^1)^\top, \ldots, (z_1^{k+1}, z_2^k)^\top, \ldots, (z_1^\ell, z_2^{\ell-1})^\top, (z_1^U, z_2^\ell)^\top\}$$

for all $k \in \{1, \ldots, \ell - 1\}$. Hence, in the bi-objective case, the set $U(N)$ always consists of $|N| + 1$ points.

**Example 4.6** We consider the bounding sets $L$ and $U$ from Example 3.2. We define the initial box $Z = [z^L, z^U] \subseteq \mathbb{R}^2$ with its lower bound $z^L := (-1.5, -1.5)^\top$ and its upper bound $z^U := (1.5, 1.5)^\top$. Note that $z^L < z^U$, $\operatorname{int}(Z) \neq \emptyset$, $Z = \operatorname{cl}(\operatorname{int}(Z))$ and $\operatorname{nd}(f, \Omega) \subseteq f(\Omega) \subseteq \operatorname{int}(Z)$. We consider the finite and stable point sets

$$\begin{aligned}
N &:= \left\{ (-1, 0)^\top, \left(-\tfrac{\sqrt{2}}{2}, -\tfrac{\sqrt{2}}{2}\right)^\top, (0, -1)^\top \right\} \text{ and} \\
M &:= \left\{ \left(-1, \tfrac{11-\sqrt{2}}{14}\right)^\top, \left(-\tfrac{\sqrt{2}}{2}, -\tfrac{\sqrt{2}}{2}\right)^\top, \left(\tfrac{11-\sqrt{2}}{14}, -1\right)^\top \right\}.
\end{aligned}$$

With Example 4.5, we can easily see that the set $U = U(N)$ is a local upper bound set given $N$ and that the set $L = L(M)$ is a local lower bound set given $M$. In Figure 1 the set $N$ consists of the grey points, the local upper bound set $U$ is drawn in dark blue, the set $M$ consists of the pink points and the local lower bound set $L$ is drawn in light green.

The definition of what is now known as a local upper bound set was first mentioned in [33, Definition 4]. It comes from the idea of representing for a nonempty, compact set $S \subseteq \mathbb{R}^m$ and for a lower bound set $\mathcal{L}$ of $\min(S)$ and an upper bound set $\mathcal{N}$ of $\min(S)$ in the sense of Definition 3.6 the search area in the form

$$\mathcal{S}(\mathcal{L}, \mathcal{N}) = (\mathcal{L} + \mathbb{R}_+^m) \setminus (\mathcal{N} + \mathbb{R}_+^m) = (\mathcal{L} + \mathbb{R}_+^m) \cap (\mathcal{U}(\mathcal{N}) - \mathbb{R}_+^m) \tag{4.2}$$

using a suitable set $\mathcal{U}(\mathcal{N})$. In the bi-objective case, this set $\mathcal{U}(\mathcal{N})$ is simply given by the local nadir points, which we have also considered in Example 4.5. For the extension to more than two objectives, in [33, Definition 4] it is required that the set $\mathcal{U}(\mathcal{N})$ consists of all points that are not strictly dominated by any point of the set $\mathcal{N}$ and that are maximal with this property. Note that this definition is closely related to [24, Proposition 2.6], which yields a characterization of local upper bound sets in the sense of Definition 4.1, where in [33] the initial set is $Z = \mathbb{R}^m$.

The concept of a local upper bound, as defined in Definition 4.1, has been formulated in [19, Definition 2] for the setting of a lower and upper bound set, as defined in Definition 3.6. In [19], it is assumed that the local upper bound set is unique and discrete. It is known that local upper bound sets in the sense of Definition 4.1 are finite and unique (see Section 4.3).

## 4.2 Characterizations for local upper bound sets

In the following, we provide various characterizations for a local upper bound set. In preparation of the subsequent characterization results, we give a characterization of the stability of a set. The proof of the subsequent lemma is based on an auxiliary result in the proof of [11, Lemma 3.10], which provides a characterization for local upper bound sets w.r.t. closed, pointed, solid ordering cones.

**Lemma 4.7** Let $U \subseteq \mathbb{R}^m$ be a set. Then the following conditions are equivalent:

(i) $\forall u^1, u^2 \in U \colon u^1 \notin \{u^2\} + (\mathbb{R}^m_+ \setminus \{0\})$.

(ii) $\forall u^1, u^2 \in U,\ u^1 \neq u^2 :\ \{u^2\} - \operatorname{int}(\mathbb{R}^m_+) \not\subseteq \{u^1\} - \operatorname{int}(\mathbb{R}^m_+)$.

*Proof.* First, we show by contraposition that condition (ii) implies condition (i). Let $u^1, u^2 \in U$ with $u^1 \in \{u^2\} + (\mathbb{R}^m_+ \setminus \{0\})$. This implies $u^1 \neq u^2$ and $u^2 \in \{u^1\} - (\mathbb{R}^m_+ \setminus \{0\})$. Hence, we get

$$\{u^2\} - \operatorname{int}(\mathbb{R}^m_+) \subseteq \{u^1\} - (\mathbb{R}^m_+ \setminus \{0\}) - \operatorname{int}(\mathbb{R}^m_+) \subseteq \{u^1\} - \operatorname{int}(\mathbb{R}^m_+).$$

Next, we prove by contraposition that condition (i) implies condition (ii). Let $u^1, u^2 \in U$ with $u^1 \neq u^2$ and $\{u^2\} - \operatorname{int}(\mathbb{R}^m_+) \subseteq \{u^1\} - \operatorname{int}(\mathbb{R}^m_+)$. For an arbitrary direction $d \in \operatorname{int}(\mathbb{R}^m_+)$ and $\lambda > 0$, we have

$$u^2 - \lambda d \in \{u^2\} - \operatorname{int}(\mathbb{R}^m_+) \subseteq \{u^1\} - \operatorname{int}(\mathbb{R}^m_+) \subseteq \{u^1\} - \mathbb{R}^m_+.$$

Because the set $\mathbb{R}^m_+$ is closed, taking the limit as $\lambda \to 0$, we obtain $u^2 \in \{u^1\} - \mathbb{R}^m_+$. Thus, as $u^1 \neq u^2$, we get $u^1 \in \{u^2\} + (\mathbb{R}^m_+ \setminus \{0\})$. $\square$

As a first characterization for local upper bound sets, we show that condition (2) of Definition 4.1 can be replaced by the conditions that the local upper bound set is a stable set (condition (2a)) and that all lower search zones are nonempty (condition (2b)). These conditions ensure that no local upper bounds can be removed or added to the set without violating property (1). Furthermore, due to its simplicity, this characterization is very useful to prove further properties of local upper bound sets. The proof is based on [11, Lemma 3.10], in which this characterization has been shown for local upper bound sets w.r.t. closed, pointed, solid ordering cones.

**Proposition 4.8** Let $Z \subseteq \mathbb{R}^m$ be a box as in (4.1), let $N \subseteq \operatorname{int}(Z)$ be a finite and stable set, and let $U(N) \subseteq Z$ be a set. Then $U(N)$ is a local upper bound set given $N$ if and only if it holds

(1) $s(N) = \bigcup\limits_{u \in U(N)} c(u)$,

(2a) $\forall u^1, u^2 \in U(N) \colon u^1 \notin \{u^2\} + (\mathbb{R}^m_+ \setminus \{0\})$,

(2b) $\forall u \in U(N) \colon c(u) \neq \emptyset$.

*Proof.* First, we verify that conditions (1) and (2) of Definition 4.1 imply conditions (1), (2a), and (2b) of Proposition 4.8. Note that condition (1) of Proposition 4.8 coincides with condition (1) of Definition 4.1.

Next, we show by contradiction that condition (2) of Definition 4.1 implies condition (2a) of Proposition 4.8. Let $u^1, u^2 \in U(N)$ with $u^1 \in \{u^2\} + (\mathbb{R}^m_+ \setminus \{0\})$. Then, we have $u^1 \neq u^2$. By Lemma 4.7, we get $\{u^2\} - \operatorname{int}(\mathbb{R}^m_+) \subseteq \{u^1\} - \operatorname{int}(\mathbb{R}^m_+)$. The intersection with $\operatorname{int}(Z)$ directly implies

$$c(u^2) = (\{u^2\} - \operatorname{int}(\mathbb{R}^m_+)) \cap \operatorname{int}(Z) \subseteq (\{u^1\} - \operatorname{int}(\mathbb{R}^m_+)) \cap \operatorname{int}(Z) = c(u^1).$$

This yields a contradiction to condition (2) of Definition 4.1.

Moreover, we check by contradiction that the conditions (1) and (2) of Definition 4.1 imply condition (2b) of Proposition 4.8. Let $u^1 \in U(N)$ with $c(u^1) = \emptyset$. As the lower search region $s(N)$ is nonempty, by condition (1) of Definition 4.1 we find some $u^2 \in U(N)$ with $c(u^2) \neq \emptyset$. This means that $u^1 \neq u^2$ and $c(u^1) = \emptyset \subseteq c(u^2)$. This yields a contradiction to condition (2) of Definition 4.1.

Second, we verify that conditions (1), (2a), and (2b) of Proposition 4.8 imply conditions (1) and (2) of Definition 4.1.

Note again that condition (1) of Definition 4.1 coincides with condition (1) of Proposition 4.8.

Next, we show by contradiction that conditions (2a) and (2b) of Proposition 4.8 imply condition (2) of Definition 4.1. We assume that there exist $u^1, u^2 \in U(N)$, $u^1 \neq u^2$ with $c(u^1) \subseteq c(u^2)$. Because condition (2b) of Proposition 4.8 holds, we have $c(u^1) \neq \emptyset$. As $u^1 \in Z$, by Remark 4.2, this means that there exists a $z^1 \in c(u^1) = (\{u^1\} - \operatorname{int}(\mathbb{R}^m_+)) \cap (\{z^L\} + \operatorname{int}(\mathbb{R}^m_+))$. This implies $z^1 \in \{z^L\} + \operatorname{int}(\mathbb{R}^m_+)$. Moreover, we have $d^1 := u^1 - z^1 \in \operatorname{int}(\mathbb{R}^m_+)$. Thus, we get

$$u^1 = z^1 + d^1 \in \{z^L\} + \operatorname{int}(\mathbb{R}^m_+) + \operatorname{int}(\mathbb{R}^m_+) \subseteq \{z^L\} + \operatorname{int}(\mathbb{R}^m_+).$$

Let $d \in \operatorname{int}(\mathbb{R}^m_+)$ be arbitrary. As $u^1 \in \{z^L\} + \operatorname{int}(\mathbb{R}^m_+)$ and as $\{z^L\} + \operatorname{int}(\mathbb{R}^m_+)$ is an open set, there exists $\bar{\lambda} > 0$ such that

$$u^1 - \lambda d \in \{z^L\} + \operatorname{int}(\mathbb{R}^m_+)$$

for all $0 < \lambda \leq \bar{\lambda}$. Moreover, we get

$$u^1 - \lambda d \in \{u^1\} - \operatorname{int}(\mathbb{R}^m_+)$$

for all $0 < \lambda \leq \bar{\lambda}$. As $u^1 \in Z$, by Remark 4.2, this implies

$$u^1 - \lambda d \in c(u^1) \subseteq c(u^2) \subseteq \{u^2\} - \mathbb{R}^m_+$$

for all $0 < \lambda \leq \bar{\lambda}$. As $\mathbb{R}^m_+$ is closed, taking the limit as $\lambda \to 0$, we obtain $u^1 \in \{u^2\} - \mathbb{R}^m_+$. Since $u^1 \neq u^2$ holds, we conclude $u^2 \in \{u^1\} + (\mathbb{R}^m_+ \setminus \{0\})$. This is in contradiction to condition (2a) of Proposition 4.8. $\square$

The following lemma shows that a closed set that satisfies the conditions (1) and (2a) of Proposition 4.8 will automatically satisfy the condition (2b) of Proposition 4.8. In particular, this means that if the set $U(N)$ is finite, then condition (2b) can be removed. As a consequence, we derive the characterization that condition (2) of Definition 4.1 is equivalent to condition (2a) of Proposition 4.8 as stated in [24, Proposition 2.4]. We omit the proof of the following lemma, as it is similar to [11, Lemma 3.11], which shows the result w.r.t. a closed, pointed, solid ordering cone instead of the nonnegative orthant. Note that in [24, Proposition 3.1] several algorithms have been presented to iteratively compute a finite local upper bound set from the initial box $Z$ and the point set $N$. The finiteness is demonstrated in [13, Lemma 4.6] for an extended algorithm that computes a generalized concept of local upper bound sets iteratively with respect to an initial enclosure. In [9] it is shown that all local upper bound sets are, in fact, always nonempty and finite sets. However, for the following results, we will keep the finiteness assumption of the local upper bound sets to point out the importance of this property. To apply the following characterization results for local upper bound sets in an approximation algorithm, it is only necessary that finite local upper bound sets are iteratively computed during the execution of the algorithm.

**Lemma 4.9** Let $Z \subseteq \mathbb{R}^m$ be a box as in (4.1), let $N \subseteq \operatorname{int}(Z)$ be a finite and stable set, and let $U \subseteq Z$ be a closed set satisfying

(1) $s(N) = \bigcup_{u \in U} c(u)$,

(2a) $\forall u^1, u^2 \in U \colon u^1 \notin \{u^2\} + (\mathbb{R}^m_+ \setminus \{0\})$.

Then, for any $u \in U$, it holds $c(u) \neq \emptyset$.

With the assumption that the set $U(N)$ is finite, by Lemma 4.9 we can remove condition (2b) from Proposition 4.8, which then reads as follows.

**Proposition 4.10** Let $Z \subseteq \mathbb{R}^m$ be a box as in (4.1), let $N \subseteq \operatorname{int}(Z)$ be a finite and stable set, and let $U(N) \subseteq Z$ be a finite set. Then $U(N)$ is a local upper bound set given $N$ if and only if it holds

(1) $s(N) = \bigcup\limits_{u \in U(N)} c(u)$,

(2a) $\forall u^1, u^2 \in U(N) \colon u^1 \notin \{u^2\} + (\mathbb{R}^m_+ \setminus \{0\})$.

As a direct consequence of Proposition 4.10 and Lemma 4.7, we obtain our second characterization. Condition (2a) is reformulated equivalently so that in condition (2a') no two pairwise distinct local upper bounds induce interiors $\operatorname{int}(\mathcal{C}(u)) = \{u\} - \operatorname{int}(\mathbb{R}^m_+)$ of the lower search sets $\mathcal{C}(u) = \{u\} - \mathbb{R}^m_+$ for $u \in U(N)$ such that one is contained within the other. Note that this concept has been considered in [13, Definition 4.1], where a generalized local upper bound concept w.r.t. arbitrary initial sets has been presented.

**Proposition 4.11** Let $Z \subseteq \mathbb{R}^m$ be a box as in (4.1), let $N \subseteq \operatorname{int}(Z)$ be a finite and stable set, and let $U(N) \subseteq Z$ be a finite set. Then $U(N)$ is a local upper bound set given $N$ if and only if it holds

(1) $s(N) = \bigcup\limits_{u \in U(N)} c(u)$,

(2a') $\forall u^1, u^2 \in U(N), u^1 \neq u^2 \colon \{u^2\} - \operatorname{int}(\mathbb{R}^m_+) \nsubseteq \{u^1\} - \operatorname{int}(\mathbb{R}^m_+)$.

*Proof.* By Proposition 4.10, for a finite set $U(N)$ the conditions (1) and (2) of Definition 4.1 are equivalent to the conditions (1) and (2a) of Proposition 4.8. By Lemma 4.7 condition (2a) means the same as condition (2a'). $\square$

The next characterization from [24] allows a pairwise comparison between the points in the lower search region and those of the local upper bound set. It has been considered as an alternative definition of local upper bound sets in approximation methods, for example, in [16, 29].

**Proposition 4.12** ([24, Proposition 2.4]) Let $Z \subseteq \mathbb{R}^m$ be a box as in (4.1), let $N \subseteq \operatorname{int}(Z)$ be a finite and stable set, and let $U(N) \subseteq Z$ be a finite set. Then $U(N)$ is a local upper bound set given $N$ if and only if it holds

(1a) $\forall z \in s(N) \ \exists u \in U(N) \colon z < u$,

(1b) $\forall z \in \operatorname{int}(Z) \setminus s(N) \ \forall u \in U(N) \colon z \nless u$,

(2a) $\forall u^1, u^2 \in U(N) \colon u^1 \notin \{u^2\} + (\mathbb{R}^m_+ \setminus \{0\})$.

*Proof.* Note that, since the set $U(N)$ is assumed to be finite, by Proposition 4.10 a set $U(N)$ is a local upper bound set if and only if it satisfies conditions (1) and (2a) of Proposition 4.10. This means that it remains to show that the set $U(N)$ satisfies condition (1) of Proposition 4.10 if and only if it satisfies conditions (1a) and (1b) of Proposition 4.12. Condition (1) is equivalent to the two set inclusions

$$s(N) \subseteq \bigcup_{u \in U(N)} c(u) \text{ and } s(N) \supseteq \bigcup_{u \in U(N)} c(u). \tag{4.3}$$

The first set inclusion of (4.3) means that for all $z \in s(N)$ there exists some $u \in U(N)$ such that $z \in c(u)$. As $z \in s(N)$, we have $z \in c(u)$ if and only if $z < u$. This means that (1a) holds.

For the second set inclusion of (4.3), we consider its complement w.r.t. the set $\text{int}(Z)$. This means

$$
\begin{array}{rcl}
s(N)^{\complement} \cap \text{int}(Z) & \subseteq & (\bigcup\limits_{u \in U(N)} c(u))^{\complement} \cap \text{int}(Z) \\
& = & \bigcap\limits_{u \in U(N)} \left( c(u)^{\complement} \cap \text{int}(Z) \right) \\
& = & \bigcap\limits_{u \in U(N)} \left( ((\{u\} - \text{int}(\mathbb{R}^m_+)) \cap \text{int}(Z))^{\complement} \cap \text{int}(Z) \right) \\
& = & \bigcap\limits_{u \in U(N)} \left( \left( (\{u\} - \text{int}(\mathbb{R}^m_+))^{\complement} \cup \text{int}(Z)^{\complement} \right) \cap \text{int}(Z) \right) \\
& = & \bigcap\limits_{u \in U(N)} \left( \left( (\{u\} - \text{int}(\mathbb{R}^m_+))^{\complement} \cap \text{int}(Z) \right) \cup \left( (\text{int}(Z))^{\complement} \cap \text{int}(Z) \right) \right) \\
& = & \bigcap\limits_{u \in U(N)} \left( ((\{u\} - \text{int}(\mathbb{R}^m_+))^{\complement} \cap \text{int}(Z) \right).
\end{array}
$$

Thus, we get that for all $z \in \text{int}(Z) \setminus s(N)$ and for all $u \in U(N)$ it holds $z \not< u$. □

Furthermore, another characterization for local upper bound sets is presented in [24, Proposition 2.6]. It states that the local upper bound set consists exactly of those points $u \in Z$ that are not strictly dominated by any point $z$ from the point set $N$ and that are maximal with this property. Due to [24], this result is important for an efficient computation of these sets. It has been used, for example, in [29]. Note that similar conditions have been formulated in [33].

## 4.3 Existence, uniqueness and finiteness of local upper bound sets

In this section, we present a result proving the existence of local upper bound sets and discuss the uniqueness and finiteness of these sets.

First, we provide an existence result for local upper bound sets. Therefore, we adapt the existence result from [11], which has shown the existence of local upper bound sets w.r.t. closed, pointed, solid ordering cones. For the proof, we require the following auxiliary lemma, which is based on [11, Lemma 3.15].

**Lemma 4.13** Let $Z \subseteq \mathbb{R}^m$ be a box as in (4.1), let $N \subseteq \text{int}(Z)$ be a finite and stable set. Then it holds

$$Z \setminus (N + \mathbb{R}^m_+) \subseteq \text{cl}(s(N))$$

and $\text{int}(N + \mathbb{R}^m_+) \cap \text{cl}(s(N)) = \emptyset$.

The following existence result shows that the set of maximal elements of the lower search region $\max(\mathrm{cl}(s(N)))$ is a local upper bound set. The proof follows the steps of [11, Theorem 3.16], in which it is proven that the set $\max(\mathrm{cl}(s(N)))$ is also a valid local upper bound set when one considers the concepts with closed, pointed, solid ordering cones.

**Theorem 4.14** Let $Z \subseteq \mathbb{R}^m$ be a box as in (4.1), let $N \subseteq \mathrm{int}(Z)$ be a finite and stable set, and set $U := \max(\mathrm{cl}(s(N)))$. Then $U \subseteq Z$ is a nonempty local upper bound set given $N$.

*Proof.* Note that we have $\mathrm{cl}(s(N)) \subseteq \mathrm{cl}(\mathrm{int}(Z)) = Z$. Because the box $Z$ is bounded, this implies that the closed set $\mathrm{cl}(s(N))$ is also bounded and thus compact. As the lower search region is nonempty, the set $\mathrm{cl}(s(N))$ is also nonempty. By [35, Theorem 3.2.3] there exists a maximal element of the set $\mathrm{cl}(s(N))$, i.e., the set $U$ is nonempty. Moreover, we have $U = \max(\mathrm{cl}(s(N))) \subseteq \mathrm{cl}(s(N)) \subseteq \mathrm{cl}(\mathrm{int}(Z)) = Z$. We prove that $U \subseteq Z$ is a local upper bound set by showing that due to Proposition 4.8 the conditions (1), (2a) and (2b) of Proposition 4.8 hold for the set $U$.

We start by considering $N = \emptyset$. Then we have $s(N) = \mathrm{int}(Z)$. This implies $\mathrm{cl}(s(N)) = \mathrm{cl}(\mathrm{int}(Z)) = Z$. Thus, the set of maximal elements of $\mathrm{cl}(s(N))$ consists only of the upper bound $z^U$ of the box $Z$. As $c(z^U) = \mathrm{int}(Z) = s(\emptyset) \neq \emptyset$, the set $U = \{z^U\}$ is, in fact, a local upper bound set given $N$.

Next, we examine the case $N \neq \emptyset$. First, we verify condition (1) of Proposition 4.8. Firstly, we show the set inclusion $s(N) \subseteq \bigcup_{u \in U} c(u)$. Let $\bar{z} \in s(N) \subseteq \mathrm{int}(Z)$. Because $s(N)$ is an open set, there exists some $\tilde{u} \in s(N) \subseteq \mathrm{cl}(s(N))$ such that $\tilde{u} - \bar{z} \in \mathrm{int}(\mathbb{R}^m_+)$. Because $\mathrm{cl}(s(N))$ is compact and $\mathbb{R}^m_+$ is a closed, pointed, convex cone, by [35, Theorem 3.2.10] we find a point $\bar{u} \in U$ with $\tilde{u} \leq \bar{u}$. This means that there exists some direction $d \in \mathbb{R}^m_+$ such that $\bar{u} = \tilde{u} + d$. This implies

$$\bar{z} = \bar{z} - \bar{u} + \bar{u} = \bar{z} - (\tilde{u} + d) + \bar{u} = \bar{u} + (\bar{z} - \tilde{u} - d) \in \{\bar{u}\} - \mathrm{int}(\mathbb{R}^m_+).$$

This yields $\bar{z} \in \mathrm{int}(Z) \cap (\{\bar{u}\} - \mathrm{int}(\mathbb{R}^m_+)) = c(\bar{u}) \subseteq \bigcup_{u \in U} c(u)$.

Secondly, we show the reverse inclusion $\bigcup_{u \in U} c(u) \subseteq s(N)$. Let $\bar{u} \in U$ and let $\bar{z} \in c(\bar{u})$ be arbitrarily chosen. We show by contradiction that $\bar{z} \in s(N)$. Because $\bar{z} \in c(\bar{u})$, we get $\bar{z} \in \mathrm{int}(Z)$. Thus it is enough to assume that $\bar{z} \in N + \mathbb{R}^m_+$. This means that we find some $\tilde{z} \in N$ and some $d \in \mathbb{R}^m_+$ such that $\bar{z} = \tilde{z} + d$. As $\bar{z} \in c(\bar{u})$, there is a direction $\bar{d} \in \mathrm{int}(\mathbb{R}^m_+)$ such that $\bar{z} = \bar{u} - \bar{d}$. We obtain

$$\bar{u} = \bar{z} + \bar{d} = \tilde{z} + d + \bar{d} \in \{\tilde{z}\} + \mathrm{int}(\mathbb{R}^m_+) \subseteq N + \mathrm{int}(\mathbb{R}^m_+) = \mathrm{int}(N + \mathbb{R}^m_+).$$

By Lemma 4.13, this contradicts $\bar{u} \in \mathrm{cl}(s(N))$. Thus, we get $\bar{z} \in s(N)$.

Next, we show condition (2a) of Proposition 4.8 by contradiction. Let $u^1, u^2 \in U \subseteq \mathrm{cl}(s(N))$ be such that $u^1 \in \{u^2\} + (\mathbb{R}^m_+ \setminus \{0\})$. However, this contradicts already the fact that $u^2$ is a maximal element of the set $\mathrm{cl}(s(N))$.

Finally, we check condition (2b) of Proposition 4.8 by contradiction. We assume that there exists some $u^1 \in U$ with $c(u^1) = \emptyset$. As $u^1 \in U \subseteq Z$, by using Remark 4.2, we get

$$\left(\{u^1\} - \mathrm{int}(\mathbb{R}^m_+)\right) \cap \left(\{z^L\} + \mathrm{int}(\mathbb{R}^m_+)\right) = \emptyset. \tag{4.4}$$

This implies

$$u^1 \notin \{z^L\} + \mathrm{int}(\mathbb{R}^m_+) \tag{4.5}$$

because otherwise the point $u^1 - 0.5(u^1 - z^L) = z^L + 0.5(u^1 - z^L)$ would contradict (4.4). Thus, as $u^1 \in Z$, there exists $\underline{k} \in \mathbb{R}^m_+ \setminus \operatorname{int}(\mathbb{R}^m_+)$ with $u^1 = z^L + \underline{k}$.

Because $u^1 \in Z$ holds, we get $z^U - u^1 \in \mathbb{R}^m_+$. We consider the continuous map $\hat{z}\colon [0,1] \to Z$ defined by

$$\hat{z}(\lambda) := u^1 + \lambda(z^U - u^1) \in \{u^1\} + \mathbb{R}^m_+. \tag{4.6}$$

Note that $u^1 \notin N + \mathbb{R}^m_+$ as this would otherwise, as $N \subseteq \operatorname{int}(Z)$, lead to $u^1 \in N + \mathbb{R}^m_+ \subseteq \{z^L\} + \operatorname{int}(\mathbb{R}^m_+)$, which would be a contradiction to (4.5). Moreover, since $N \neq \emptyset$, there exists $z' \in N \subseteq \operatorname{int}(Z)$. Hence $z^U \in \{z'\} + \mathbb{R}^m_+ \subseteq N + \mathbb{R}^m_+$. In addition to that, due to (4.4), $u^1 \neq z^U$. Thus, $\hat{z}(0) = u^1 \notin N + \mathbb{R}^m_+$ and $\hat{z}(1) = z^U \in N + \mathbb{R}^m_+$. As $N + \mathbb{R}^m_+$ is closed, there exists $\bar{\lambda} \in (0,1]$ with $\hat{z}(\bar{\lambda}) \in N + \mathbb{R}^m_+$ and $\hat{z}(\lambda) \notin N + \mathbb{R}^m_+$ for $\lambda \in [0,\bar{\lambda})$. Thus $z^\circ := \hat{z}(0.5\bar{\lambda}) \notin N + \mathbb{R}^m_+$ and $z^\circ \in \{u^1\} + (\mathbb{R}^m_+ \setminus \{0\})$. Because $u^1, z^U \in Z$ and $Z$ is a convex set, it follows that

$$z^\circ = u^1 + 0.5\bar{\lambda}(z^U - u^1) = 0.5\bar{\lambda}z^U + (1 - 0.5\bar{\lambda})u^1 \in Z \setminus (N + \mathbb{R}^m_+).$$

Thus, by Lemma 4.13 we get $z^\circ \in \operatorname{cl}(s(N))$. Because $u^1, z^\circ \in \operatorname{cl}(s(N))$ with

$$z^\circ \in (\{u^1\} + (\mathbb{R}^m_+ \setminus \{0\})) \cap \operatorname{cl}(s(N)),$$

we derive a contradiction to $u^1$ being a maximal element of the set $\operatorname{cl}(s(N))$. □

We emphasize that an alternative existence result can be derived from [24, Proposition 3.1]. In [24] local upper bound sets have been constructed from the upper bound $z^U$ of the initial box $Z$ and from the finite and stable point set $N \subseteq \operatorname{int}(Z)$ by iteratively selecting points from the point set, determining new local upper bounds from suitable projections and filtering steps, and updating the local upper bound set. In [24] it has been stated that the respective algorithms compute a uniquely defined local upper bound set. This has been cited, for example, in [11, Lemma 3.12] or [16]. The finiteness of these iteratively computed local upper bound sets by [24, Algorithm 3] has been shown in [13, Lemma 4.6] for a generalized concept of local upper bound sets w.r.t. an initial enclosure. In [9] it is shown that all local upper bound sets are, in fact, always nonempty, finite, and unique sets. Consequently, they coincide with the maximal set of the closure of the lower search region $\max(\operatorname{cl}(s(N)))$. In an approximation algorithm, it is usually enough to iteratively create a nonempty, finite local upper bound set using the data generated by the algorithm. In particular, the characterization results in Section 4.2, the connection results in Section 4.4 and the approximation results in Section 4.5 hold for any finite local upper bound set.

## 4.4 Connections between a local upper bound set and its inducing point set

We discuss how the local upper bound set $U(N)$ and the point set $N$ are connected with each other.

First, we recall from [24] the following notation. For any $z \in \mathbb{R}^m$ and for any $i \in \{1, \ldots, m\}$, we denote by

$$z_{-i} := (z_1, \ldots, z_{i-1}, z_{i+1}, \ldots, z_m)^\top$$

the vector whose $i$th component is excluded from the vector $z$. Moreover, for a vector $z \in \mathbb{R}^m$, a scalar $\alpha \in \mathbb{R}$, and an index $i \in \{1, \ldots, m\}$, we write

$$(\alpha, z_{-i}) := (z_1, \ldots, z_{i-1}, \alpha, z_{i+1}, \ldots, z_m)^\top.$$

Next, we introduce, according to [24], the concept of the lower extension of a point set $N$. Let $Z \subseteq \mathbb{R}^m$ be a box as in (4.1) and let $N \subseteq \text{int}(Z)$ be a finite and stable set. For each $i \in \{1, \ldots, m\}$ we define the *dummy point*

$$\check{d}^i := (z_i^U, z_{-i}^L) = (z_1^L, \ldots, z_{i-1}^L, z_i^U, z_{i+1}^L, \ldots, z_m^L)^\top.$$

Then the set

$$\check{N} := N \cup \left( \bigcup_{i \in \{1, \ldots, m\}} \{\check{d}^i\} \right) \tag{4.7}$$

is called the *lower extension* of $N$ w.r.t. the box $Z$. Note that the lower extension is always nonempty. Furthermore, note that, according to [24], when extending the concept of the lower search region $s(D)$ for a finite and stable point set $D \subseteq Z$, then the dummy points generate the lower search region. This means that $s(\emptyset) = \text{int}(Z) = s(\bigcup_{i \in \{1, \ldots, m\}} \{\check{d}^i\})$. Consequently, for any finite and stable set $N \subseteq \text{int}(Z)$, we also get $s(N) = s(\check{N})$. Hence, the sets $U(\bigcup_{i \in \{1, \ldots, m\}} \{\check{d}^i\}) := \{z^U\}$ and $U(\check{N}) := U(N)$ are local upper bound sets.

The following example illustrates the connection between the components of the point set $N$ and the lower extension $\check{N}$ with the components of the local upper bound set $U(N)$.

**Example 4.15** We consider Example 4.4 with the box $Z := [(0, 0)^\top, (6, 6)^\top]$, the finite and stable point set $N := \{(2, 4)^\top, (4, 2)^\top\}$ and the finite local upper bound set $U(N) := \{(2, 6)^\top, (4, 4)^\top, (6, 2)^\top\}$. The dummy points are

$$\check{d}^1 := (6, 0)^\top \text{ and } \check{d}^2 := (0, 6)^\top$$

and the lower extension of $N$ w.r.t. $Z$ is

$$\check{N} := \{(0, 6)^\top, (2, 4)^\top, (4, 2)^\top, (6, 0)^\top\}.$$

In Figure 7 the set $N$ is given by the grey points, the dummy points $\check{d}^1$ and $\check{d}^2$ are marked by the orange points, and the lower extension $\check{N}$ consists of the union of the grey and orange points. Note that for each $\bar{z} \in N$ and for each $i \in \{1, 2\}$ there is a $\bar{u} \in U(N)$ such that $\bar{z}_i = \bar{u}_i$ and $\bar{z}_{-i} < \bar{u}_{-i}$. Moreover, for $u^1 := (2, 6)^\top \in U(N)$ and $i = 1$ we have that $z^1 := (2, 4)^\top \in N$ satisfies $z_1^1 = 2 = u_1^1$ and $z_2^1 = 4 < 6 = u_2^1$. However, for $u^1 := (2, 6)^\top \in U(N)$ and $i = 2$ there is no $z \in N$ such that $z_2 = 6 = u_2^1$ and $z_1 < 2 = u_1^1$. Nevertheless, the point $\check{d}^2 \in \check{N}$ satisfies $\check{d}_2^2 = 6 = u_2^1$ and $\check{d}_1^2 = 0 < 2 = u_1^1$. This supports the assertions of Proposition 4.16 and Proposition 4.17.

First, we discuss how the components of the local upper bound set determine the components of the points in the point set $N$. Note that the following result also states that the set $U(N)$ is an upper bound set of its inducing point set $N$. This fact has been shown in [29, Lemma 3.4] and used within the respective algorithm.

**Proposition 4.16** Let $Z \subseteq \mathbb{R}^m$ be a box as in (4.1), let $N \subseteq \text{int}(Z)$ be a finite and stable set, and let $U(N) \subseteq \mathbb{R}^m$ be a finite local upper bound set. Then for every $\bar{z} \in N$ and for every $i \in \{1, \ldots, m\}$ there is a $\bar{u} \in U(N)$ with $\bar{z}_i = \bar{u}_i$ and $\bar{z}_{-i} < \bar{u}_{-i}$. In particular, it holds $N \subseteq U(N) - \mathbb{R}_+^m$.

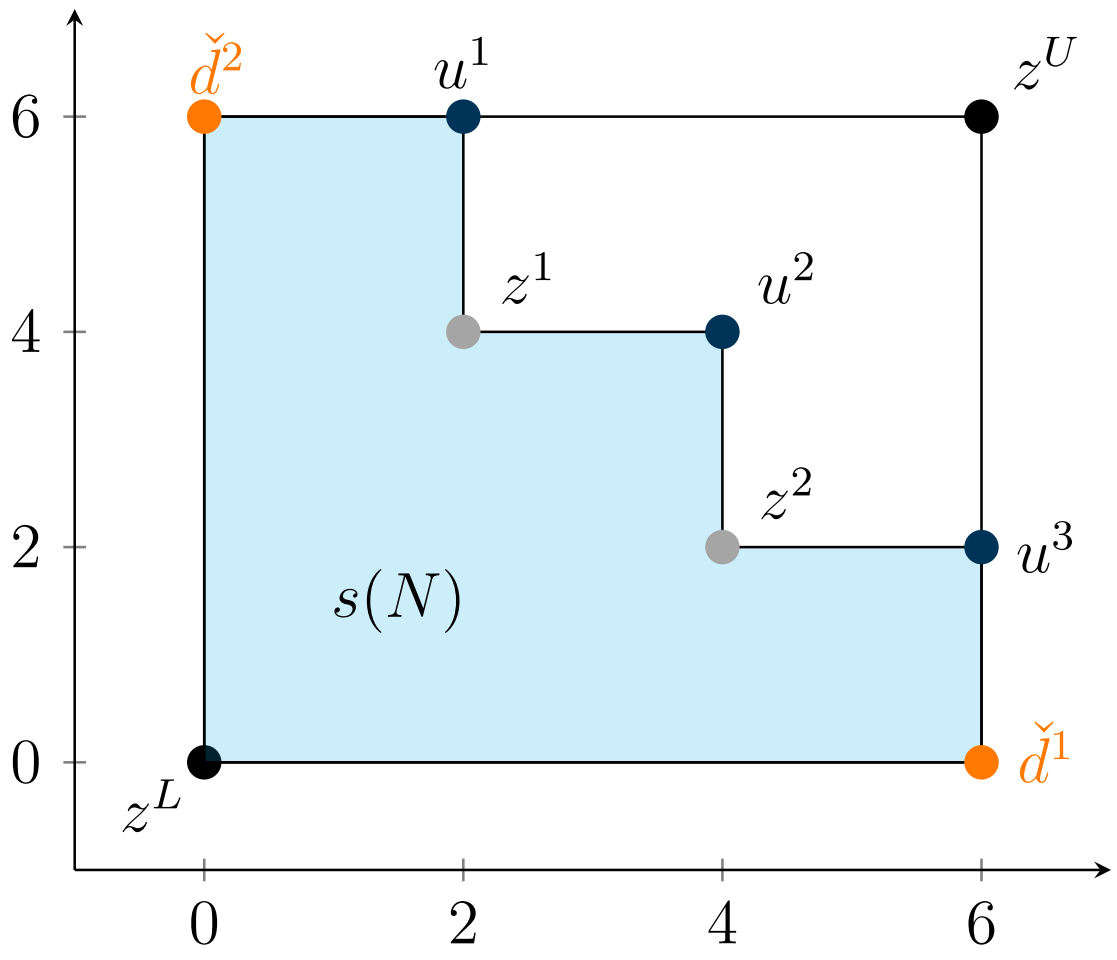

Figure 7: The box $Z$ with its lower bound $z^L$ and its upper bound $z^U$ as well as the point set $N$ given by the grey points, the dummy points $\check{d}^1$ and $\check{d}^2$ given by the orange points, and the lower extension $\check{N}$ represented by the union of the grey and orange points as in Example 4.15.

*Proof.* Let $\bar{z} \in N \subseteq \operatorname{int}(Z)$ and let $i \in \{1, \ldots, m\}$. As $N$ is a finite set, there is some $\bar{\varepsilon} > 0$ such that $\bar{z} - \varepsilon e \in \operatorname{int}(Z)$ for all $\varepsilon \in (0, \bar{\varepsilon}]$. We consider the sequence $(z^k)_{k \in \mathbb{N}}$ defined by $z^k := \bar{z} - \frac{\bar{\varepsilon}}{k} e^i$ where $e^i$ is the $i$th-unit vector. This means that the sequence $(z^k)_{k \in \mathbb{N}}$ is given component-wise by $z_i^k = \bar{z}_i - \frac{\bar{\varepsilon}}{k}$ and $z_j^k = \bar{z}_j$ for all $j \in \{1, \ldots, m\} \setminus \{i\}$. Note that $z^k \in \operatorname{int}(Z)$ and $\bar{z} \in \{z^k\} + (\mathbb{R}_+^m \setminus \{0\})$ for all $k \in \mathbb{N}$ and $\bar{z} = \lim_{k \to \infty} z^k$. We show that $z^k \in s(N)$ for all $k \in \mathbb{N}$. When $N = \emptyset$, we have $z^k \in \operatorname{int}(Z) = s(N)$. For $N \neq \emptyset$, because $z^k \in \operatorname{int}(Z)$, it remains to show that $z^k \in (N + \mathbb{R}_+^m)^\complement$ for all $k \in \mathbb{N}$. We prove this by contradiction and assume the contrary. Then there exists an $r \in \mathbb{N}$ and a $\tilde{z} \in N$ with $z^r \in \{\tilde{z}\} + \mathbb{R}_+^m$. It follows that

$$\bar{z} \in \{z^r\} + (\mathbb{R}_+^m \setminus \{0\}) \subseteq \{\tilde{z}\} + \mathbb{R}_+^m + (\mathbb{R}_+^m \setminus \{0\}) \subseteq \{\tilde{z}\} + (\mathbb{R}_+^m \setminus \{0\}).$$

This is a contradiction to the assumption that $N$ is a stable set. Thus, we have $z^k \in s(N)$ for all $k \in \mathbb{N}$. Because $U(N)$ is a local upper bound set, it satisfies condition (1a) of Proposition 4.12. This means that for all $k \in \mathbb{N}$ we find a point $u^k \in U(N)$ with $z^k < u^k$. Since the set $U(N)$ is finite, there exists a constant subsequence $(u^{k_\ell})_{\ell \in \mathbb{N}}$ that converges to a limit point $\bar{u} \in U(N)$. It holds that

$$\bar{z} = \lim_{\ell \to \infty} z^{k_\ell} \leq \lim_{\ell \to \infty} u^{k_\ell} = \bar{u}.$$

For the constant subsequence, we have $\bar{z}_j = z_j^{k_\ell} < u_j^{k_\ell} = \bar{u}_j$ for all $j \in \{1, \ldots, m\} \setminus \{i\}$. It remains to show $\bar{z}_i = \bar{u}_i$. We consider the contrary and obtain $\bar{z} < \bar{u}$. Because $\bar{z} \in N \subseteq \operatorname{int}(Z)$ holds, we get $\bar{z} \in c(\bar{u})$. Since $U(N)$ is a local upper bound set, we conclude $\bar{z} \in c(\bar{u}) \subseteq s(N)$. This contradicts $s(N) \cap N = \emptyset$. This means that we have found a point $\bar{z} \in N$ with $\bar{z}_i = \bar{u}_i$ and $\bar{z}_{-i} < \bar{u}_{-i}$. Furthermore, it follows that $\bar{z} \in \{\bar{u}\} - \mathbb{R}_+^m \subseteq U(N) - \mathbb{R}_+^m$. This shows the assertion. $\square$

Note that the reverse statement of Proposition 4.16 that the components of the point set determine those of the local upper bound set is not true, as shown in Example 4.15.

However, each local upper bound set shares its components with those of the lower extension $\check{N}$ of the point set $N$. Moreover, the set $\check{N}$ is a lower bound set of the set $U(N)$. The proof is based on [24, Proposition 4.1].

**Proposition 4.17** Let $Z \subseteq \mathbb{R}^m$ be a box as in (4.1), let $N \subseteq \operatorname{int}(Z)$ be a finite and stable set, let the lower extension $\check{N} \subseteq \mathbb{R}^m$ be as in (4.7), and let $U(N) \subseteq Z$ be a finite local upper bound set given $N$. Then for each $\bar{u} \in U(N)$ and each index $i \in \{1, \ldots, m\}$ there exists a $\bar{z} \in \check{N}$ such that $\bar{z}_i = \bar{u}_i$ and $\bar{z}_{-i} < \bar{u}_{-i}$. In particular, it holds $U(N) \subseteq \check{N} + \mathbb{R}^m_+$.

*Proof.* Let $\bar{u} \in U(N) \subseteq Z$ and let $i \in \{1, \ldots, m\}$. Because $U(N)$ is a local upper bound set, by Proposition 4.8 we have $c(\bar{u}) \neq \emptyset$. This yields $z^L \leq \bar{u} \leq z^U$, $z^L < \bar{u}$, and $z^L < z^U$.

First, let $\bar{u}_i = z^U_i$. Then the dummy point $\check{d}^i \in \check{N}$ satisfies

$$\check{d}^i_i = z^U_i = \bar{u}_i \text{ and } \check{d}^i_{-i} = z^L_{-i} < \bar{u}_{-i}.$$

Second, let $\bar{u}_i \neq z^U_i$. Since $\bar{u}_i \leq z^U_i$, this implies $\bar{u}_i < z^U_i$. Because $N$ is a finite set, the set $\check{N}$ is nonempty and finite. Then there exists some sufficiently small $\varepsilon > 0$ such that no point of $\check{N}$ has its $i$th component in the interval $(\bar{u}_i, \bar{u}_i + \varepsilon)$. Set $u' := (\bar{u}_i + \varepsilon, \bar{u}_{-i})$. This implies $u' \in Z$ with $u' \geq \bar{u}$.

First, we consider $u' \in (N + \operatorname{int}(\mathbb{R}^m_+))^\complement$. As $u' \geq \bar{u}$, we get

$$\{\bar{u}\} - \operatorname{int}(\mathbb{R}^m_+) \subseteq \{u'\} - \mathbb{R}^m_+ - \operatorname{int}(\mathbb{R}^m_+) \subseteq \{u'\} - \operatorname{int}(\mathbb{R}^m_+).$$

The intersection with $\operatorname{int}(Z)$ directly implies

$$c(\bar{u}) = (\{\bar{u}\} - \operatorname{int}(\mathbb{R}^m_+)) \cap \operatorname{int}(Z) \subseteq (\{u'\} - \operatorname{int}(\mathbb{R}^m_+)) \cap \operatorname{int}(Z) = c(u').$$

Since $\bar{u} \in U(N)$, by condition (2) of Definition 4.1 we have $u' \notin U(N)$. We define the sequence $(z^k)_{k \in \mathbb{N}} \subseteq \mathbb{R}^m$ by $z^k := u' - \frac{1}{2k}(u' - z^L)$ for all $k \in \mathbb{N}$. Because $z^L < \bar{u} \leq u' \leq z^U$, we have $z^k \in \operatorname{int}(Z)$ for all $k \in \mathbb{N}$. We show that $z^k \in s(N)$ for all $k \in \mathbb{N}$. When $N = \emptyset$, we have $z^k \in \operatorname{int}(Z) = s(N)$. For $N \neq \emptyset$, we assume the contrary and assume that there is a $j \in \mathbb{N}$ such that $z^j \notin s(N)$. As $z^j \in \operatorname{int}(Z)$, this means that $z^j \in N + \mathbb{R}^m_+$. Then there exists a $\tilde{z} \in N$ with $\tilde{z} \leq z^j$. This implies that

$$u' = z^j + \frac{1}{2j}(u' - z^L) \in \{\tilde{z}\} + \mathbb{R}^m_+ + \operatorname{int}(\mathbb{R}^m_+) \subseteq \{\tilde{z}\} + \operatorname{int}(\mathbb{R}^m_+).$$

This contradicts the assumption $u' \in (N + \operatorname{int}(\mathbb{R}^m_+))^\complement$.

Hence, we have $z^k \in s(N)$ for all $k \in \mathbb{N}$. Because $U(N)$ is a local upper bound set, for each $k \in \mathbb{N}$ we find a point $u^k \in U(N)$ with $z^k \in c(u^k)$. This implies $z^k < u^k$ for all $k \in \mathbb{N}$. Because the set $U(N)$ is finite, there exists a convergent subsequence $(u^{k_\ell})_{\ell \in \mathbb{N}} \subseteq U(N)$ that converges to a limit point $\tilde{u} \in U(N)$ for $\ell \to \infty$. It follows that

$$u' = \lim_{\ell \to \infty} z^{k_\ell} \leq \lim_{\ell \to \infty} u^{k_\ell} = \tilde{u}.$$

As $u' \notin U(N)$, we have $u' \neq \tilde{u}$. Hence, we obtain $\bar{u}, \tilde{u} \in U(N)$ with $\bar{u} \leq u' \leq \tilde{u}$ and $\bar{u} \neq \tilde{u}$. However, since $U(N)$ is a local upper bound set, by Proposition 4.8 this contradicts condition (2a) of Proposition 4.8.

Thus, let $u' \in N + \operatorname{int}(\mathbb{R}^m_+)$. Then, we find a point $\bar{z} \in N$ with $\bar{z} < u'$. Furthermore, we show that $\bar{z} \not< \bar{u}$. We assume the contrary and obtain $\bar{z} < \bar{u}$. Because $\bar{z} \in N \subseteq \operatorname{int}(Z)$, we get $\bar{z} \in c(\bar{u})$. Since $U(N)$ is a local upper bound set, we get $\bar{z} \in c(\bar{u}) \subseteq s(N)$. This contradicts $s(N) \cap N = \emptyset$. By the definition of $u'$, we get $\bar{z}_{-i} < u'_{-i} = \bar{u}_{-i}$. The condition $\bar{z} \not< \bar{u}$ implies $\bar{z}_i \geq \bar{u}_i$. This yields

$$\bar{u}_i \leq \bar{z}_i < u'_i = \bar{u}_i + \varepsilon.$$

By the definition of $\varepsilon$, we obtain $\bar{z}_i = \bar{u}_i$. Additionally, we immediately obtain $U(N) \subseteq \check{N} + \mathbb{R}^m_+$. $\square$

Consequently, for each $u \in U(N)$ and for each $i \in \{1, \ldots, m\}$ there is a point $z^i(u) \in \check{N}$ with $z^i_i(u) = u_i$ and $z^i_{-i}(u) < u_{-i}$. Each point $z^i(u)$ is called a *defining point* for component $i$ of $u$, see [1]. We refer to [1, 24] for more properties of defining points and their use in representation algorithms for the lower search region.

## 4.5 Approximation results for local lower and upper bound sets

One aim in multiobjective approximation algorithms is the determination of an enclosure of the nondominated set of a multiobjective optimization problem. For this reason, we discuss how the minimal set in multiobjective optimization can be approximated by local lower bound sets and local upper bound sets.

In preparation of the following proofs, we take a look at the subsequent properties of the closure operator.

**Lemma 4.18** Let $l, u \in \mathbb{R}^m$. Then it holds $\operatorname{cl}(\{u\} - \operatorname{int}(\mathbb{R}^m_+)) = \{u\} - \mathbb{R}^m_+$ and $\operatorname{cl}(\{l\} + \operatorname{int}(\mathbb{R}^m_+)) = \{l\} + \mathbb{R}^m_+$.

Now, we consider the following approximation result, which provides conditions under which a local upper bound set $U(N)$ is an upper bound set of the minimal set $\min(S)$ of a given set $S$ in multiobjective optimization. The proof will be based on [13, Lemma 4.7] where the result is shown for a generalized local upper bound set w.r.t. an arbitrary initial set. Note that approximation results for the nondominated set of multiobjective and multiobjective mixed-integer optimization problems by local upper bound sets have been presented in [12, Lemma 3.3] and [14, Lemma 3.4]. These lemmas assume only that the point set $N$ contains images of feasible points and that the image set $f(\Omega)$ is contained within the interior of the initial box $Z$. This means that they required the more restrictive assumptions $S \subseteq \operatorname{int}(Z)$ and $N \subseteq S$ instead of $\min(S) \subseteq \operatorname{int}(Z)$ and $N \subseteq S + \mathbb{R}^m_+$.

**Theorem 4.19** Let $S \subseteq \mathbb{R}^m$ be a set, let $Z \subseteq \mathbb{R}^m$ be a box as in (4.1) with $\min(S) \subseteq \operatorname{int}(Z)$, let $N \subseteq \operatorname{int}(Z) \cap (S + \mathbb{R}^m_+)$ be a finite and stable set, and let $U(N) \subseteq Z$ be a finite local upper bound set. Then it holds $\min(S) \subseteq U(N) - \mathbb{R}^m_+$.

*Proof.* First, we show that $\min(S) \subseteq \operatorname{cl}(s(N))$. Let $\bar{z} \in \min(S) \subseteq \operatorname{int}(Z)$. If $N = \emptyset$, then $\bar{z} \in \operatorname{int}(Z) = s(N) \subseteq \operatorname{cl}(s(N))$. Thus, we assume that $N \neq \emptyset$. If $\bar{z} \in s(N)$, then there is nothing to show. Thus, we assume that $\bar{z} \notin s(N) = \operatorname{int}(Z) \cap (N + \mathbb{R}^m_+)^{\complement}$. Because $\bar{z} \in \operatorname{int}(Z)$, we conclude $\bar{z} \in N + \mathbb{R}^m_+$. Since $N \neq \emptyset$, this means that there exists some $z' \in N$ with $z' \leq \bar{z}$. Because $z' \in N \subseteq S + \mathbb{R}^m_+$, we get

$$z' \in (\{\bar{z}\} - \mathbb{R}^m_+) \cap (S + \mathbb{R}^m_+). \tag{4.8}$$

As $\bar{z}$ is a minimal element of $S$ and thus also a minimal element of $S + \mathbb{R}^m_+$, (4.8) yields $\bar{z} = z' \in N$. We consider any direction $d \in \mathbb{R}^m_+ \setminus \{0\}$. We find some $\bar{\varepsilon} > 0$ such that for all $\varepsilon \in (0, \bar{\varepsilon}]$ we have $\bar{z} - \varepsilon d \in \operatorname{int}(Z)$. We define the sequence $(z^k)_{k \in \mathbb{N}} \subseteq \mathbb{R}^m$ by $z^k := \bar{z} - \frac{\bar{\varepsilon}}{k} d$ for all $k \in \mathbb{N}$. Note that we have $\bar{z} \in \{z^k\} + (\mathbb{R}^m_+ \setminus \{0\})$ for all $k \in \mathbb{N}$. By construction, we have $z^k \in \operatorname{int}(Z)$ for all $k \in \mathbb{N}$. In order to obtain $z^k \in s(N)$ for all $k \in \mathbb{N}$, it remains to show that $z^k \in (N + \mathbb{R}^m_+)^\complement$ for all $k \in \mathbb{N}$. We prove this by contradiction and assume that there exists some $j \in \mathbb{N}$ such that $z^j \in N + \mathbb{R}^m_+$. This means that we find some $\tilde{z} \in N$ with $z^j \in \{\tilde{z}\} + \mathbb{R}^m_+$. It follows that

$$\bar{z} \in \{z^j\} + (\mathbb{R}^m_+ \setminus \{0\}) \subseteq \{\tilde{z}\} + \mathbb{R}^m_+ + (\mathbb{R}^m_+ \setminus \{0\}) \subseteq \{\tilde{z}\} + (\mathbb{R}^m_+ \setminus \{0\}).$$

However, this is in contradiction to the fact that $N$ is a stable set. Thus, we have $z^k \in s(N)$ for all $k \in \mathbb{N}$. As the sequence $(z^k)_{k \in \mathbb{N}}$ converges to $\bar{z}$ for $k \to \infty$, we obtain $\bar{z} \in \operatorname{cl}(s(N))$. This shows $\min(S) \subseteq \operatorname{cl}(s(N))$.

Furthermore, because $U(N)$ is a finite local upper bound set and because for each $u \in U(N)$ by Lemma 4.18 we have $\operatorname{cl}(c(u)) \subseteq \operatorname{cl}(\{u\} - \operatorname{int}(\mathbb{R}^m_+)) = \{u\} - \mathbb{R}^m_+$, it follows that

$$\min(S) \subseteq \operatorname{cl}(s(N)) = \operatorname{cl}(\bigcup_{u \in U(N)} c(u)) = \bigcup_{u \in U(N)} \operatorname{cl}(c(u)) \subseteq \bigcup_{u \in U(N)} \{u\} - \mathbb{R}^m_+ = U(N) - \mathbb{R}^m_+.$$

$\square$

In a similar way, the local lower bound set $L(M)$ can serve as a lower bound set for the minimal set $\min(S)$ of a given set $S$ in multiobjective optimization. The proof is again adapted from [13, Lemma 4.7] where the approximation result for the nondominated set is shown for a generalized local lower bound set w.r.t. an arbitrary initial set. Note that the nondominated set of multiobjective and multiobjective mixed-integer optimization problems has been approximated by local lower bound sets in [12, Lemma 3.5] and [14, Lemma 3.4]. We emphasize that both results require that the image set $f(\Omega)$ is contained within the interior of the initial box $Z$ but in [12, Lemma 3.5] a point set $M \subseteq (f(\Omega) + \mathbb{R}^m_+ \setminus \{0\})^\complement$ is considered, whereas in [14, Lemma 3.4] a point set $M \subseteq (f(\Omega) + \operatorname{int}(\mathbb{R}^m_+))^\complement$ is taken.

**Theorem 4.20** Let $S \subseteq \mathbb{R}^m$ be a set, let $Z \subseteq \mathbb{R}^m$ be a box as in (4.1) with $\min(S) \subseteq \operatorname{int}(Z)$, let $M \subseteq \operatorname{int}(Z) \cap (S + \operatorname{int}(\mathbb{R}^m_+))^\complement$ be a finite and stable set, and let $L(M) \subseteq Z$ be a finite local lower bound set. Then it holds $\min(S) \subseteq L(M) + \mathbb{R}^m_+$.

*Proof.* First, we show that $\min(S) \subseteq \operatorname{cl}(S(M))$. Let $\bar{z} \in \min(S) \subseteq \operatorname{int}(Z)$. If $M = \emptyset$, then $\bar{z} \in \operatorname{int}(Z) = S(M) \subseteq \operatorname{cl}(S(M))$. Thus, we assume that $M \neq \emptyset$. If $\bar{z} \in S(M)$, then there is nothing to show. Thus, we assume that $\bar{z} \notin S(M)$. Because $\bar{z} \in \min(S) \subseteq \operatorname{int}(Z)$, we find some $\bar{\varepsilon} > 0$ such that for all $\varepsilon \in (0, \bar{\varepsilon}]$ we have $\bar{z} + \varepsilon e \in \operatorname{int}(Z)$. We define the sequence $(z^k)_{k \in \mathbb{N}} \subseteq \mathbb{R}^m$ by $z^k := \bar{z} + \frac{\bar{\varepsilon}}{k} e$ for all $k \in \mathbb{N}$. By construction, we also have $z^k \in \operatorname{int}(Z)$ for all $k \in \mathbb{N}$. Moreover, we obtain

$$z^k = \bar{z} + \frac{\bar{\varepsilon}}{k} e \in \min(S) + \operatorname{int}(\mathbb{R}^m_+) \subseteq S + \operatorname{int}(\mathbb{R}^m_+)$$

for all $k \in \mathbb{N}$. In order to obtain $z^k \in S(M)$ for all $k \in \mathbb{N}$, it remains to show that $z^k \in (M - \mathbb{R}^m_+)^\complement$ for all $k \in \mathbb{N}$. We prove this by contradiction and assume that there exists some $j \in \mathbb{N}$ such that $z^j \in M - \mathbb{R}^m_+$. Because $M \neq \emptyset$, this means that we find some $\tilde{z} \in M$ with $\tilde{z} \in \{z^j\} + \mathbb{R}^m_+$. It follows that

$$\tilde{z} \in \{z^j\} + \mathbb{R}^m_+ \subseteq S + \operatorname{int}(\mathbb{R}^m_+) + \mathbb{R}^m_+ \subseteq S + \operatorname{int}(\mathbb{R}^m_+).$$

However, this is in contradiction to the fact that $M \subseteq (S + \operatorname{int}(\mathbb{R}^m_+))^\complement$. Thus, we have $z^k \in S(M)$ for all $k \in \mathbb{N}$. As the sequence $(z^k)_{k \in \mathbb{N}}$ converges to $\bar{z}$ for $k \to \infty$, we obtain $\bar{z} \in \operatorname{cl}(S(M))$. This shows $\min(S) \subseteq \operatorname{cl}(S(M))$.

Second, we verify the assertion. Because $L(M)$ is a finite local lower bound set and because for each $l \in L(M)$ by Lemma 4.18 we have $\operatorname{cl}(C(l)) \subseteq \operatorname{cl}(\{l\} + \operatorname{int}(\mathbb{R}^m_+)) = \{l\} + \mathbb{R}^m_+$, it follows that

$$\min(S) \subseteq \operatorname{cl}(S(M)) = \operatorname{cl}(\bigcup_{l \in L(M)} C(l)) = \bigcup_{l \in L(M)} \operatorname{cl}(C(l)) \subseteq \bigcup_{l \in L(M)} \{l\} + \mathbb{R}^m_+ = L(M) + \mathbb{R}^m_+.$$

$\square$

When local lower and upper bound sets are used for bounding sets of an enclosure, then, from Theorem 4.19 and Theorem 4.20, we obtain the following approximation result for the minimal set by an enclosure defined by these bounding sets.

**Corollary 4.21** Let $S \subseteq \mathbb{R}^m$ be a set, let $Z \subseteq \mathbb{R}^m$ be a box as in (4.1) with $\min(S) \subseteq \operatorname{int}(Z)$, let $M \subseteq \operatorname{int}(Z) \cap (S + \operatorname{int}(\mathbb{R}^m_+))^\complement$ be a finite and stable set, let $N \subseteq \operatorname{int}(Z) \cap (S + \mathbb{R}^m_+)$ be a finite and stable set, let $L(M) \subseteq Z$ be a finite local lower bound set, and let $U(N) \subseteq Z$ be a finite local upper bound set. Then it holds $\min(S) \subseteq E(L(M), U(N))$.

In [10] it is shown that the enclosure method presented in [16] not only computes an enclosure $E(L, U)$ of the nondominated set $\operatorname{nd}(f, \Omega)$ of a nonconvex continuous multiobjective optimization problem, but also approximates the boundary of the upper image of the image set intersected with the initial box $\operatorname{bd}(f(\Omega) + \mathbb{R}^m_+) \cap Z$.

**Theorem 4.22** ([10, Lemma 3.2]) Let $S \subseteq \mathbb{R}^m$ be a nonempty and compact set, set $B := \operatorname{bd}(S + \mathbb{R}^m_+)$, let $Z \subseteq \mathbb{R}^m$ be a box as in (4.1) with $S \subseteq \operatorname{int}(Z)$, let $L \subseteq Z$ be a set that satisfies $\min(S) \subseteq L + \mathbb{R}^m_+$, let $N \subseteq S$ be a finite and stable set, and let $U(N)$ be a finite local upper bound set given $N$. Then it holds $B \cap Z \subseteq E(L, U(N))$.

## 4.6 Computation of local lower and upper bound sets

In this section, we present two algorithms, Algorithm 1 and Algorithm 2, to iteratively compute local upper and lower bound sets. A first algorithm to compute a local upper bound set in arbitrary dimension has been presented in [33]. In this algorithm, local upper bound sets $U(N)$ are iteratively constructed from the upper bound $z^U$ of an initial box $Z$ and from a finite and stable update point set $N \subseteq \operatorname{int}(Z)$. For each application of the algorithm, the method starts with a local upper bound set $U(D)$ for $D \subseteq N$ and selects a point $\bar{z} \in N \setminus D$ that has not yet been considered. Then it determines candidates for new local upper bounds using projections of the selected point and the current local upper bounds. Afterwards, it applies a filtering step to remove redundant candidates for local upper bounds. The strategy has been further improved in [24] by considering different filtering steps. In [24], only points $\bar{z} \in N \setminus D$ are allowed for the update for which no point in the point set $D \subseteq N$ dominates them. In [12] this method was also shown to be correct when considering points that are dominated by a point in $D$. Moreover, in [12] this method has been adapted to compute local lower bound sets. In this section, we consider Algorithm 1 (see [24, Algorithm 3] or [12, Algorithm 1]) and Algorithm 2 (see [12, Algorithm 2]) as these methods are easy to understand and analyze, and are widely used in approximation algorithms such as [12, 13, 14, 16, 26, 37].

**Algorithm 1** Updating a local upper bound set.

**Input:** Local upper bound set $U(D)$ and update point $\bar{z} \in \mathbb{R}^m$
**Output:** Updated local upper bound set $U(D \cup \{\bar{z}\})$

```
procedure UpdateLUB($U(D)$,$\bar{z}$)
$A = \{u \in U(D) \mid \bar{z} < u\}$
for $i \in \{1, \ldots, m\}$ do
    $B_i = \{u \in U(D) \mid \bar{z}_i = u_i \text{ and } \bar{z}_{-i} < u_{-i}\}$
    $R_i = \emptyset$
end for
for $i \in \{1, \ldots, m\}$ do
    for $u \in A$ do
        $R_i = R_i \cup \{(\bar{z}_i, u_{-i})\}$
    end for
end for
for $i \in \{1, \ldots, m\}$ do
    $P_i = \{u \in R_i \mid u \not\leq u' \text{ for all } u' \in R_i \cup B_i, u' \neq u\}$
end for
$U(D \cup \{\bar{z}\}) = (U(D) \setminus A) \cup (\bigcup_{i \in \{1,\ldots,m\}} P_i)$
end procedure
```

Other algorithms that compute a local upper bound set and even improve the computation time can be found in [24] and [1]. For example, the first approach avoids the elimination of redundant candidates. In the following, we will only consider Algorithm 1 for local upper bound sets, but we emphasize that all results can easily be adapted to Algorithm 2 for local lower bound sets.

We provide a more detailed explanation of the update method based on [24] and [12]. Consider an initial box $Z \subseteq \mathbb{R}^m$ as in (4.1) with its lower bound $z^L$ and its upper bound $z^U$ and a finite point set $N$. At the beginning, for $D = \emptyset$, the set $U(\emptyset) = \{z^U\}$ is a local upper bound set. We assume that we have already computed a local upper bound set $U(D)$ for a finite point set $D \subseteq N$. Note that for a finite, not necessarily stable set $D$, we use the notation $U(D) := U(\min(D))$. We select a point $\bar{z} \in N \setminus D \subseteq \text{int}(Z)$. In Algorithm 1, we first initialize the set $A$ by all local upper bounds $u \in U(D)$ that are strictly dominated by the point $\bar{z}$. These local upper bounds are the only ones that are updated within the algorithm because the lower search zones $c(u)$ for $u \in A$ contain the point $\bar{z}$. The sets $B_i$ for $i \in \{1, \ldots, m\}$ store all local upper bounds that are dominated but not strictly dominated by the point $\bar{z}$. This means that the corresponding lower search zones contain the point $\bar{z}$ in their boundary. The sets $R_i$ for $i \in \{1, \ldots, m\}$ consist of the projections of the $i$th component of $\bar{z}$ to the local upper bounds $u \in A$. The elements of these sets are candidates for new local upper bounds.

Next, redundant candidates are removed from the set $R_i$ and then stored in the set $P_i$ by using a filtering step. Here, redundant means that local upper bounds induce a lower search zone that is included in a lower search zone associated to some other suitable (candidate) local upper bound. The new set of local upper bounds $U(D \cup \{\bar{z}\})$ is obtained from the old set $U(D)$ by removing the old local upper bounds, which are contained in $A$, and adding the filtered candidates from the set $P_i$ for $i \in \{1, \ldots, m\}$. Note that the set $D \cup \{\bar{z}\}$ might not be a stable set as required for the assumption of Definition 4.1. However, in each step one can always consider the minimal set $\min(D \cup \{\bar{z}\})$, which is a finite and stable set. Due to [24, Remark 2.2], the associated local upper bound sets coincide. This means that it holds $U(D \cup \{\bar{z}\}) = U(\min(D \cup \{\bar{z}\}))$.

---

**Algorithm 2** Updating a local lower bound set.

---

**Input:** Local lower bound set $L(D)$ and update point $\bar{z} \in \mathbb{R}^m$

**Output:** Updated local lower bound set $L(D \cup \{\bar{z}\})$

**procedure** UpdateLLB($L(D)$,$\bar{z}$)<br>
$A := \{l \in L(D) \mid \bar{z} > l\}$<br>
**for** $i \in \{1, \ldots, m\}$ **do**<br>
$\quad B_i = \{l \in L(D) \mid \bar{z}_i = l_i \text{ and } \bar{z}_{-i} > l_{-i}\}$<br>
$\quad R_i = \emptyset$<br>
**end for**<br>
**for** $i \in \{1, \ldots, m\}$ **do**<br>
$\quad$ **for** $l \in A$ **do**<br>
$\quad\quad R_i = R_i \cup \{(\bar{z}_i, l_{-i})\}$<br>
$\quad$ **end for**<br>
**end for**<br>
**for** $i \in \{1, \ldots, m\}$ **do**<br>
$\quad P_i = \{l \in R_i \mid l \not\geq l' \text{ for all } l' \in R_i \cup B_i, l' \neq l\}$<br>
**end for**<br>
$L(D \cup \{\bar{z}\}) = (L(D) \setminus A) \cup (\bigcup_{i \in \{1,\ldots,m\}} P_i)$<br>
**end procedure**

---

We show that Algorithm 1 and its output set are finite. The finiteness was first mentioned in [16] but was first shown in [13, Lemma 4.6] for a generalized concept of local upper bound sets w.r.t. an initial enclosure. We take the proof from [9], in which a slightly smaller upper bound on the number of generalized local upper bounds was reached than in [13].

**Theorem 4.23** Let $Z \subseteq \mathbb{R}^m$ be a box as in (4.1), let $N \subseteq \text{int}(Z)$ be a finite set, and let $U(N)$ be a set obtained by initializing $U(\emptyset) = \{z^U\}$ and applying Algorithm 1 iteratively on the points of $N$. Then the set $U(N)$ is finite.

*Proof.* We prove the statement by induction.

For the base case, note that since the set $\{z^U\}$ is finite, the initial set $U(\emptyset) := \{z^U\}$ is finite.

For the inductive hypothesis, we consider any finite set $D \subseteq N$ and any $\bar{z} \in N \setminus D$. We assume that $U(D)$ is a finite set. Let $\kappa := |U(D)| < \infty$ be the size of this finite set.

In the inductive step, we show that the set $U(D \cup \{\bar{z}\})$ is finite. We apply Algorithm 1 with the finite set $U(D)$ and the update point $\bar{z}$. At the beginning of Algorithm 1 the size of the set $U(D)$ is $\kappa$. Then, using the notation of Algorithm 1, we get

$$|A| \leq \kappa \text{ and } |P_i| \leq |A| \leq \kappa \text{ for all } i \in \{1, \ldots, m\}.$$

Thus, the size of the set $U(D \cup \{\bar{z}\})$ is bounded by

$$
\begin{array}{rclcl}
|U(D \cup \{\bar{z}\})| & = & |(U(D) \setminus A) \cup (\bigcup\limits_{i \in \{1,\ldots,m\}} P_i)| & \leq & |U(D)| - |A| + \sum\limits_{i=1}^{m} |P_i| \\
& \leq & |U(D)| - |A| + \sum\limits_{i=1}^{m} |A| & = & |U(D)| + (m-1)|A| \\
& \leq & \kappa + (m-1)\kappa & = & m\ \kappa.
\end{array}
$$

Thus, the set $U(D \cup \{\bar{z}\})$ is finite. Since the set N is finite, by induction, the set U(N) is also finite. $\square$

The correctness of this method is shown in the subsequent theorem. We emphasize that this theorem can be seen as an alternative existence result. The proof follows the proof sketches from [24, Proposition 3.1] (in the case that no point in the point set $D$ dominates the update point $\bar{z}$) and [12, Lemma 3.2] (in the case that a point in the point set $D$ dominates the update point $\bar{z}$) as well as [13, Lemma 4.4, Lemma 4.5] for generalized local upper bound sets w.r.t. initial enclosures. A detailed proof can be found in [9].

**Theorem 4.24** Let $Z \subseteq \mathbb{R}^m$ be a box as in (4.1) and let $N \subseteq \operatorname{int}(Z)$ be a finite set. Then starting with $U(\emptyset) = \{z^U\}$ and applying Algorithm 1 iteratively on the points of $N$ returns a finite local upper bound set $U(N) \subseteq Z$.

*Proof.* We provide a sketch of the proof. We show the assertion by induction.

At the beginning, we set $U(\emptyset) = \{z^U\}$. Because $s(\emptyset) = \operatorname{int}(Z) = c(z^U)$ and $|U(\emptyset)| = 1$, the set $U(\emptyset)$ is a finite local upper bound set.

We suppose that for any set $D \subseteq N$, we have that $U(D)$ is a finite local upper bound set. We consider a point $\bar{z} \in N \setminus D$. We show that the set

$$U(D \cup \{\bar{z}\}) := (U(D) \setminus A) \cup (\bigcup_{i \in \{1,\ldots,m\}} P_i),$$

which is returned by Algorithm 1, is a local upper bound set given $D \cup \{\bar{z}\}$. Note that by Theorem 4.23 the set $U(D \cup \{\bar{z}\})$ is already finite.

First, we update the lower search region by removing all points $z \in \operatorname{int}(Z)$ with $\bar{z} \leq z$. This means that

$$s(D \cup \{\bar{z}\}) \quad = \quad s(D) \setminus \{z \in s(D) \mid \bar{z} \leq z\}.$$

Because $U(D)$ is a local upper bound set, we obtain

$$\begin{aligned}
s(D) \setminus (s(D) \cap (\{\bar{z}\} + \mathbb{R}^m_+)) \quad &= \quad (\bigcup_{u \in U(D)} c(u)) \setminus \{z \in s(D) \mid \bar{z} \leq z\} \\
&= \quad (\bigcup_{u \in U(D) \setminus A} (c(u) \setminus \{z \in s(D) \mid \bar{z} \leq z\})) \\
&\quad\quad \cup (\bigcup_{u \in A} (c(u) \setminus \{z \in s(D) \mid \bar{z} \leq z\})).
\end{aligned}$$

In Step 2 of Algorithm 1 all lower search zones $c(u)$ for $u \in U(D)$ that contain $\bar{z}$ are identified and stored in the set $A$. All other lower search zones do not contain the point $\bar{z}$ and therefore are not updated. This means that for all $u \in U(D) \setminus A$ we have

$$c(u) \setminus \{z \in s(D) \mid \bar{z} \leq z\} \quad = \quad c(u).$$

Hence, we only have to remove the set $\{z \in s(D) \mid \bar{z} \leq z\}$ from the lower search regions $c(u)$ with $u \in A$. Similarly to [13, Lemma 4.4], one can show that

$$c(u) \setminus \{z \in s(D) \mid \bar{z} \leq z\} = \bigcup_{i \in \{1,\ldots,m\}} c((\bar{z}_i, u_{-i})).$$

This yields

$$\bigcup_{u \in A} (c(u) \setminus \{z \in s(D) \mid \bar{z} \leq z\}) = \bigcup_{u \in A} \bigcup_{i \in \{1,\ldots,m\}} c((\bar{z}_i, u_{-i})) = \bigcup_{i \in \{1,\ldots,m\}} \bigcup_{u \in A} c((\bar{z}_i, u_{-i})).$$

This justifies the construction of the new local upper bound sets in Steps 7 - 11 of Algorithm 1. Consequently, it remains to show that

$$\left( \bigcup_{v \in U(D) \setminus A} c(v) \right) \cup \left( \bigcup_{i \in \{1,\ldots,m\}} \bigcup_{u \in A} c((\bar{z}_i, u_{-i})) \right) = \bigcup_{v \in U(D \cup \{\bar{z}\})} c(v).$$

Among all candidate local upper bounds, it is enough to consider some redundant local upper bound and show that its lower search zone is contained within another lower search zone for $v' \in U(D \cup \{\bar{z}\})$. We consider $(\bar{z}_i, u_{-i}) \in R_i \setminus P_i$ for some $i \in \{1, \ldots, m\}$ and some $u \in A$. Because the local upper bound is redundant, there exists some $v' \in R_i \cup B_i$ with $\bar{z} \leq (\bar{z}_i, u_{-i}) \leq v'$ and $(\bar{z}_i, u_{-i}) \neq v'$. Without loss of generality, we can assume that $v' \in P_i \cup B_i$ because otherwise, due to the finiteness of the set $U(D)$, we can apply the following arguments for the redundant local upper bound $v'$. The inequality $\bar{z} \leq (\bar{z}_i, u_{-i}) \leq v'$ implies $c((\bar{z}_i, u_{-i})) \subseteq c(v')$. For $v' \in P_i$, we immediately get $v' \in U(D \cup \{\bar{z}\})$. For $v' \in B_i$, we get $v' \in U(D) \setminus A$ and thus $v' \in U(D \cup \{\bar{z}\})$. This means that the set $U(D \cup \{\bar{z}\})$ satisfies condition (1) of Definition 4.1.

It remains to show that the set $U(D \cup \{\bar{z}\})$ also satisfies condition (2) of Definition 4.1. By Proposition 4.10 it is enough to verify that the finite set $U(D \cup \{\bar{z}\})$ is stable. This can be done with a proof by contradiction. Therefore, we assume that for $v^1, v^2 \in U(D \cup \{\bar{z}\}) = (U(D) \setminus A) \cup \left( \bigcup_{i \in \{1,\ldots,m\}} P_i \right)$ with $v^1 \neq v^2$ we have $v^2 \in \{v^1\} + (\mathbb{R}^m_+ \setminus \{0\})$. A case distinction using the ideas from [24, Proposition 3.2] yields the assertion. The contradictions are caused by either the set $U(D)$ being a local upper bound set, or a suitable element being in the set $A$ or in the set $P_i$ for some suitable index $i \in \{1, \ldots, m\}$.

$\square$

We demonstrate the correctness of Algorithm 1 by the following two- and three-dimensional examples. Further examples can be found in [12] and [24, Example 2, Example 3] with the corresponding visualizations in [24, Figure 2, Figure 3]. Note that in the latter example some points in the finite point set $N$ share one component. The general position assumption when no two distinct points in the finite point set $N$ share the same component is known as the *simplifying assumption* ”SA”, see [24]. Note that in the bi-objective case each finite and stable point set satisfies SA.

**Example 4.25** We consider Algorithm 1 for a two-dimensional example where the SA is satisfied (part (a)) and a three-dimensional example where the SA does not hold (part (b)).

(a) First, we consider the initial box $Z$ given by its lower bound $z^L := (0, 0)^\top$ and its upper bound $z^U := (10, 10)^\top$ and the finite and stable set $N := \{(2, 8)^\top, (6, 4)^\top\}$. Note that the two points do not have the same value in any component, which means that SA is satisfied. We initialize the local upper bound set by

$$U(\emptyset) = \{(10, 10)^\top\}.$$

For the first iteration, we choose $\bar{z} := (2, 8)^\top$. As this point strictly dominates our current local upper bound, we set $A = \{(10, 10)^\top\}$ and $B_1 = B_2 = \emptyset$. We compute the sets of candidates $R_1 = \{(2, 10)^\top\}$ and $R_2 = \{(10, 8)^\top\}$. In this case, no filtering step is needed and we have $P_1 = R_1$ and $P_2 = R_2$. We update the local upper bound set and obtain

$$U(\{(2,8)^\top\}) = \{(2,10)^\top, (10,8)^\top\}.$$

For the second iteration, we select $\bar{z} = (6,4)^\top$. This point strictly dominates the local upper bound $(10,8)^\top$ and does not dominate the other. Thus, we set $A = \{(10,8)^\top\}$ and $B_1 = B_2 = \emptyset$. We compute the set of candidate local upper bounds $R_1 = \{(6,8)^\top\}$ and $R_2 = \{(10,4)^\top\}$. Note that no filtering step is needed and we obtain $P_1 = R_1$ and $P_2 = R_2$. Hence, we obtain the local upper bound set

$$U(N) = \{(2,10)^\top, (6,8)^\top, (10,4)^\top\}.$$

(b) Second, we consider the initial box $Z$ given by its lower bound $z^L := (0,0,0)^\top$ and its upper bound $z^U := (10,10,10)^\top$ as well as the finite and stable set $N := \{(2,7,9)^\top, (8,7,3)^\top, (5,4,6)^\top\}$. Note that the first two points share the same second component, and thus the SA is not satisfied. We initialize the local upper bound set by

$$U(\emptyset) = \{(10,10,10)^\top\}.$$

For the first iteration, we select $\bar{z} = (2,7,9)^\top$. As this point strictly dominates the current local upper bound, we set $A = \{(10,10,10)^\top\}$ and $B_1 = B_2 = B_3 = \emptyset$. We compute the sets of candidate local upper bounds $R_1 = \{(2,10,10)^\top\}$, $R_2 = \{(10,7,10)^\top\}$ and $R_3 = \{(10,10,9)^\top\}$. Here, no filtering step is required and we obtain $P_1 = R_1$, $P_2 = R_2$ and $P_3 = R_3$. The updated local upper bound set is

$$U(\{(2,7,9)^\top\}) = \{(2,10,10)^\top, (10,7,10)^\top, (10,10,9)^\top\}.$$

For the second iteration, we select $\bar{z} = (8,7,3)^\top$. As this point only strictly dominates the point $(10,10,9)^\top$ and dominates the point $(10,7,10)^\top$, we set $A = \{(10,10,9)^\top\}$, $B_1 = B_3 = \emptyset$ and $B_2 = \{(10,7,10)^\top\}$. We compute the set of candidate local upper bounds $R_1 = \{(8,10,9)^\top\}$, $R_2 = \{(10,7,9)^\top\}$ and $R_3 = \{(10,10,3)^\top\}$. As $(10,7,9)^\top \in R_2$ dominates $(10,7,10)^\top \in B_2$, we have to remove it by our filtering step and obtain $P_2 = \emptyset$ and $P_1 = R_1$ and $P_3 = R_3$. We update the local upper bound set and get

$$U(\{(2,7,9)^\top, (8,7,3)^\top\}) = \{(2,10,10)^\top, (10,7,10)^\top, (8,10,9)^\top, (10,10,3)^\top\}.$$

For the third iteration, we select the point $\bar{z} = (5,4,6)^\top$. This point strictly dominates the points $(10,7,10)^\top$ and $(8,10,9)^\top$ but does not dominate the others. We set $A = \{(10,7,10)^\top, (8,10,9)^\top\}$ and $B_1 = B_2 = B_3 = \emptyset$. The sets of new candidates are given by $R_1 = \{(5,7,10)^\top, (5,10,9)^\top\}$, $R_2 = \{(10,4,10)^\top, (8,4,9)^\top\}$ and $R_3 = \{(10,7,6)^\top, (8,10,6)^\top\}$. Because $(8,4,9)^\top \leq (10,4,10)^\top$, in the filtering step, we remove the point $(8,4,9)^\top$ from $R_2$ and get $P_1 = R_1$, $P_2 = \{(10,4,10)^\top\}$ and $P_3 = R_3$. We obtain the final local upper bound set

$$\begin{aligned} U(N) \quad = \quad & \{(2,10,10)^\top, (10,10,3)^\top, (5,7,10)^\top, \\ & \ (5,10,9)^\top, (10,4,10)^\top, (10,7,6)^\top, (8,10,6)^\top\}. \end{aligned}$$

Furthermore, according to [12], in Algorithm 1 a local upper bound $u \in U(D \cup \{\bar{z}\})$ can be either a point $u' := u \in U(D)$ or a candidate local upper bound $u = (\bar{z}_i, u'_{-i})$ for some $i \in \{1, \ldots, m\}$ and some $u' \in U(D)$. The point $u' \in U(D)$ is called the *parent* of $u \in U(D \cup \{\bar{z}\})$. This means that in the first case $u$ is its own parent. Due to [12, Lemma 3.8] each $u \in U(D \cup \{\bar{z}\})$ has only one parent, i.e., its parent is unique. This means that each point $u \in U(D \cup \{\bar{z}\})$ cannot be derived from two different points $u^{',1}, u^{',2} \in U(D)$ with $u^{',1} \neq u^{',2}$. Moreover, for each $u \in U(D \cup \{\bar{z}\})$ and its parent $u' \in U(D)$, we have $u \leq u'$. Consequently, we obtain $U(D \cup \{\bar{z}\}) \subseteq U(D) - \mathbb{R}^m_+ \subseteq \{z^U\} - \mathbb{R}^m_+$. This means that the sequence of local upper bound sets is in some sense monotonically decreasing w.r.t. the update point set (see, for example, [28, Remark 3.26] or [9]). The concept of parents for local upper bounds is particularly of interest in approximation algorithms as in [12]. There, within one iteration of the main loop multiple update points are used to update the overall local upper bound set. Recording the history of the parents allows us to track the development of the local upper bound set within one iteration (see [12]).

# 5 Generalizations of local upper bound sets

In this section, we discuss generalizations of the concepts of local upper bound sets in the sense of Definition 4.1. The first generalization considers an arbitrary initial set, such as an initial enclosure instead of an initial box, and is useful, for example, for warm-start strategies of approximation algorithms. The second generalization deals with arbitrary closed, pointed, solid ordering cones, such as polyhedral ordering cones instead of the nonnegative orthant, and is of interest for considering other preferences in a multiobjective optimization problem.

## 5.1 Local upper bound sets w.r.t. arbitrary initial sets

First, we generalize the concept of a local upper bound set by considering other types of initial sets instead of an initial box. We emphasize that the results in this section are mainly based on [13] and [9].

As enclosures are a typical outcome of approximation methods, modifying the initial set enables us to implement warm start strategies in multiobjective optimization, as demonstrated, for example, in [13]. For the *initial set*, we require any set $Z \subseteq \mathbb{R}^m$ with $\text{int}(Z) \neq \emptyset$. The assumption that the initial set is an enclosure is stated in the following, which has been adapted from [13, Assumption 4.3] and can also be found in [9].

**Assumption 5.1** The *initial enclosure* $Z \subseteq \mathbb{R}^m$ is given as

$$Z := E(L', U') = (L' + \mathbb{R}^m_+) \cap (U' - \mathbb{R}^m_+)$$

where $L', U' \subseteq \mathbb{R}^m$ are two nonempty, finite and stable sets such that $\text{int}(Z)$ is nonempty.

Note that, due to Proposition 3.7, the stability of the bounding sets $L'$ and $U'$ can be removed without changing the initial enclosure. However, this assumption will be important when considering iterative algorithms to compute the generalized local upper bound sets, as these will be stable sets. Recall that for an enclosure $Z = E(L', U') \subseteq \mathbb{R}^m$ with finite bounding sets $L'$ and $U'$ the property $\text{int}(Z) \neq \emptyset$ can be achieved by shifting the bounding sets according to Proposition 3.8.

Next, we provide, according to [13, Definition 4.1], the definition of the lower search region, the lower search zone, and a generalized local upper bound set. Condition (1) again means that the lower search region is represented by the lower search zones induced by the generalized local upper bounds. Condition (2) states that each generalized local upper bound set is stable. By Lemma 4.7, this is equivalent to no interior of the lower search sets being contained within another for two distinct generalized local upper bounds; see also Proposition 4.11. According to [38, Remark 3.12], the finite point sets $N$ and $\min(N)$ induce the same lower search region $s(N) = s(\min(N))$ and thus the same generalized local upper bound sets $U(N) = U(\min(N))$. Consequently, the finite point set $N$ does not need to be stable.

**Definition 5.2** Let $Z \subseteq \mathbb{R}^m$ be a set with $\operatorname{int}(Z) \neq \emptyset$ and let $N \subseteq \mathbb{R}^m$ be a finite set. The *lower search region* for $N$ is

$$s(N) := \{z \in \operatorname{int}(Z) \mid \forall z' \in N \colon z' \not\leq z\} = \operatorname{int}(Z) \setminus (N + \mathbb{R}^m_+)$$

and the *lower search zone* w.r.t. $Z$ for some $u \in \mathbb{R}^m$ is

$$c(u) := \{z \in \operatorname{int}(Z) \mid z < u\} = \operatorname{int}(Z) \cap (\{u\} - \operatorname{int}(\mathbb{R}^m_+)).$$

A set $U = U(N) \subseteq \mathbb{R}^m$ is called a *generalized local upper bound set* given $N$ w.r.t. $Z$ if

(1) $s(N) = \bigcup_{u \in U(N)} c(u)$,

(2) $\forall u^1, u^2 \in U(N) \colon u^1 \notin \{u^2\} + (\mathbb{R}^m_+ \setminus \{0\})$.

Each point $u \in U(N)$ is called a *generalized local upper bound* w.r.t. $Z$.

Analogously, we define the concept of generalized local lower bound sets based on [13, Definition 4.2], which can also be found in [9].

**Definition 5.3** Let $Z \subseteq \mathbb{R}^m$ be a set with $\operatorname{int}(Z) \neq \emptyset$ and let $M \subseteq \mathbb{R}^m$ be a finite set. The *upper search region* for $M$ w.r.t. $Z$ is

$$S(M) := \{z \in \operatorname{int}(Z) \mid \forall z' \in M \colon z' \not\geq z\} = \operatorname{int}(Z) \setminus (M - \mathbb{R}^m_+)$$

and the *upper search zone* w.r.t. $Z$ for some $l \in \mathbb{R}^m$ is

$$C(l) := \{z \in \operatorname{int}(Z) \mid z > l\} = \operatorname{int}(Z) \cap (\{l\} + \operatorname{int}(\mathbb{R}^m_+)).$$

A set $L = L(M) \subseteq \mathbb{R}^m$ is called a *generalized local lower bound set* given $M$ w.r.t. $Z$ if

(1) $S(M) = \bigcup_{l \in L(M)} C(l)$,

(2) $\forall l^1, l^2 \in L(M) \colon l^1 \notin \{l^2\} + (\mathbb{R}^m_+ \setminus \{0\})$.

Each point $l \in L(M)$ is called a *generalized local lower bound* w.r.t. $Z$.

The following example visualizes the concepts of a lower search region, a lower search zone, and a generalized local upper bound set for an initial enclosure.

**Example 5.4** We consider the initial enclosure $Z := E(L', U')$ with $L' := \{(0, 1)^\top, (1, 0)^\top\}$ and $U' := \{(5, 6)^\top, (6, 5)^\top\}$. Let the set $N := \{z^1, z^2\}$ be given by the two points $z^1 := (2, 4)^\top$ and $z^2 := (4, 2)^\top$. Note that the set $N$ is a finite and stable set and that it holds $N \subseteq \operatorname{int}(Z)$. Moreover, the set $U(N) := \{u^1, u^2, u^3\}$, where $u^1 := (2, 6)^\top$, $u^2 := (4, 4)^\top$, and $u^3 := (6, 2)^\top$, is a generalized local upper bound set given $N$ w.r.t. $Z$. This setting is illustrated in Figure 8.

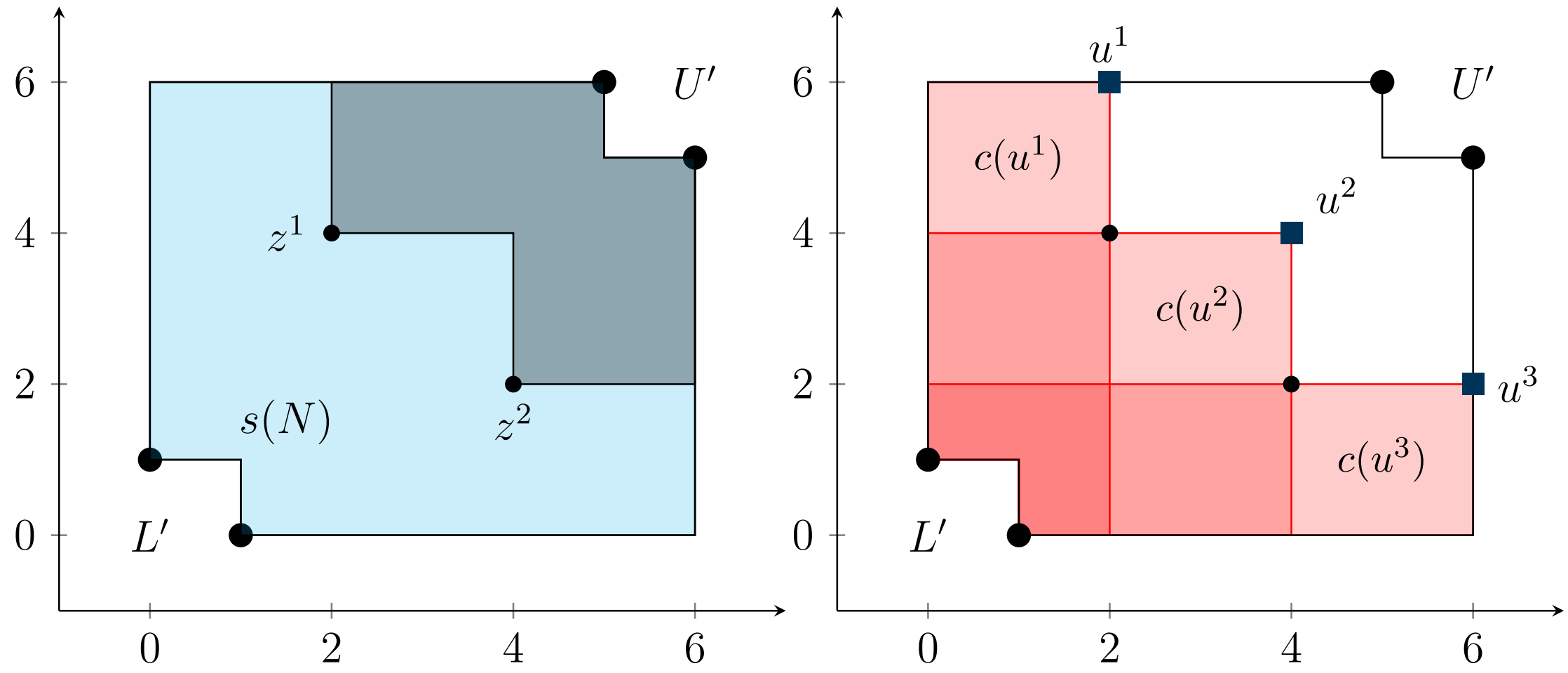

Figure 8: The initial enclosure $Z = E(L', U')$ with its lower bound set $L'$ and its upper bound set $U'$ as well as the lower search region in light blue and the set $(N + \mathbb{R}^m_+) \cap Z$ for $N := \{z^1, z^2\}$ in grey (left), and the generalized local upper bound set $U(N) := \{u^1, u^2, u^3\}$, represented by dark blue squares, together with the lower search zones $c(u)$ of each generalized local upper bound $u \in U(N)$ in shades of red (right).

Note that in Definition 5.2 the point set $N$ is no longer restricted to the interior of the initial set $\text{int}(Z)$ and that the generalized local upper bound set $U(N)$ does not have to be in $Z$. This can cause lower search zones to be empty. For this reason, in condition (2) we only consider the stability of the generalized local upper bound set.

As mentioned in [9, 13], generalized local upper bound sets can be infinite, not closed, unbounded, and not unique. This is caused by the structure of the initial set or by condition (2). This is shown in the following example. These and further properties and examples of generalized local upper bound sets can be found in [9].

**Example 5.5** We consider the initial set

$$Z := \left\{ z \in \mathbb{R}^2 \,\middle|\, \left( \frac{z_1 - 4}{3} \right)^2 + \left( \frac{z_2 - 3}{2} \right)^2 \leq 1 \right\}$$

and the finite point set $N := \{(5, 4)^\top\}$. Note that $\text{int}(Z) \neq \emptyset$. The set

$$U := \left\{ z \in \mathbb{R}^2 \,\middle|\, z_2 = 3 + 2\sqrt{1 - ((z_1 - 4)/3)^2}, z_1 \in [4, 5] \cup [4 + \frac{3}{2}\sqrt{3}, 7] \right\}$$

is an infinite, closed, bounded generalized local upper bound set given $N$ w.r.t. $Z$. We consider the stable set

$$\widetilde{U} := \left\{ (2, 5)^\top + t(-1, 1)^\top \in \mathbb{R}^2 \,\middle|\, t > 0 \right\}.$$

Note that the set $\widetilde{U}$ is not closed, unbounded and infinite. We set

$$\overline{U} := U \cup \widetilde{U}.$$

The set $\overline{U}$ is also a generalized local upper bound set given $N$ w.r.t. $Z$ and it is not closed, unbounded and infinite. Furthermore, note that the set

$$U' := \quad U \setminus \{(4, 5)^\top, (5, 3 + \tfrac{4}{3}\sqrt{2})^\top, (4 + \tfrac{3}{2}\sqrt{3}, 4)^\top, (7, 3)^\top\}$$

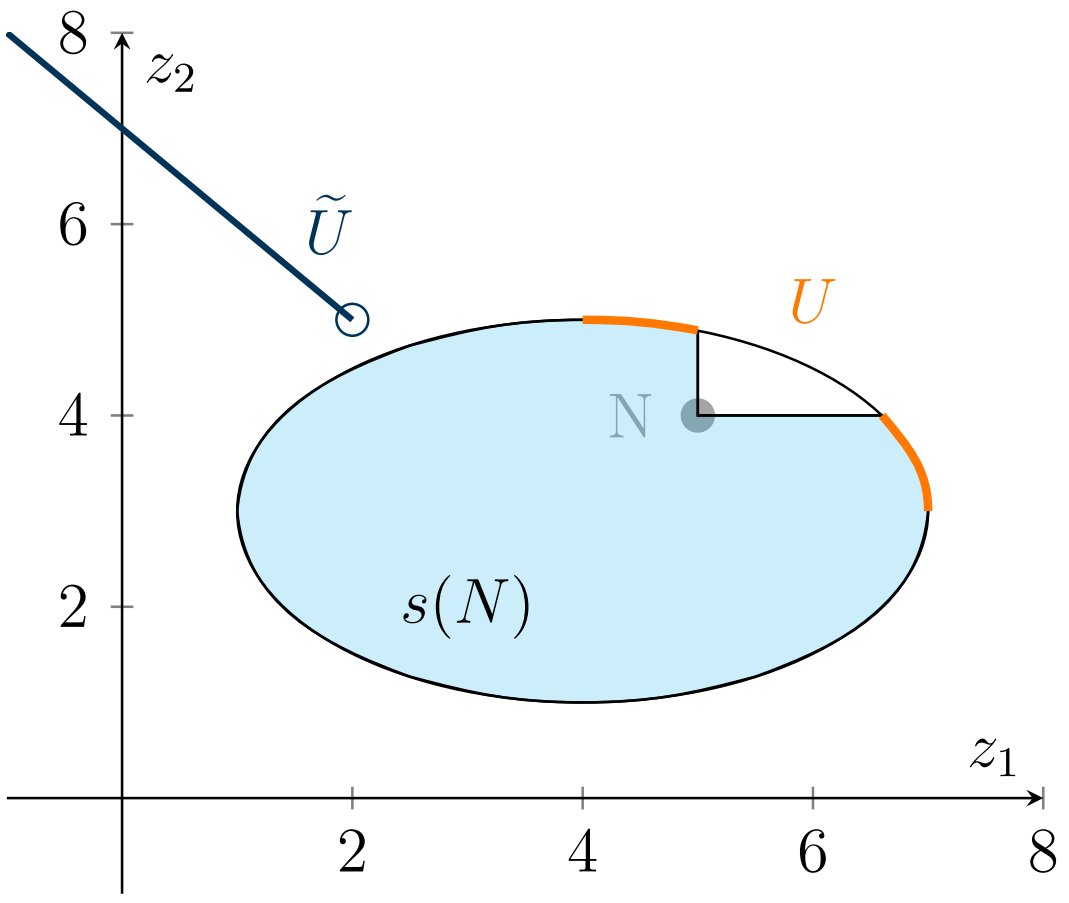

Figure 9: Generalized local upper bound sets $U$ (in orange) given the point set $N$ (in grey) for an ellipsoid $Z$, and the lower search region (in light blue), and the infinite, not closed, unbounded set $\widetilde{U}$ (in dark blue), according to Example 5.5. The unfilled dark blue point does not belong to the set $\widetilde{U}$. The generalized local upper bound set $\overline{U} := U \cup \widetilde{U}$ is infinite, not closed and unbounded.

is also a generalized local upper bound set given $N$ w.r.t. the initial set $Z$ that is infinite, bounded, and not closed. This means that the generalized local upper bound set $U(N)$ is not unique. This setting is visualized in Figure 9 with the set $U$ in orange and the set $\widetilde{U}$ in dark blue.

Although in general generalized local upper bound sets w.r.t. arbitrary initial sets are not closed, bounded, or unique, due to [9], one can obtain the existence, the finiteness, and the uniqueness of the generalized local upper bound sets by restricting the class of generalized local upper bound sets.

Furthermore, in [13, Lemma 4.7] it has been shown that generalized local lower and upper bound sets are also suitable to approximate the nondominated set of a multiobjective optimization problem because they provide a lower bound set or an upper bound set of the nondominated set.

**Theorem 5.6** Let $S \subseteq \mathbb{R}^m$ be a set, let $Z \subseteq \mathbb{R}^m$ be an initial enclosure as in Assumption 5.1 with $\min(S) \subseteq \operatorname{int}(Z)$, let $M \subseteq (S + \operatorname{int}(\mathbb{R}^m_+))^\complement$ and $N \subseteq S + \mathbb{R}^m_+$ be finite sets, let $L(M) \subseteq \mathbb{R}^m$ be a finite generalized local lower bound set given $M$ w.r.t. $Z$, and let $U(N) \subseteq \mathbb{R}^m$ be a finite generalized local upper bound set given $N$ w.r.t. $Z$. Then it holds $\min(S) \subseteq U(N) - \mathbb{R}^m_+$ and $\min(S) \subseteq L(M) + \mathbb{R}^m_+$.

In order to compute a generalized local upper bound set $U(N) \subseteq \mathbb{R}^m$ given a finite point set $N \subseteq \mathbb{R}^m$ w.r.t. an initial enclosure, one can start with the generalized local upper bound set $U(\emptyset) = U'$ and then iteratively apply Algorithm 1 with the points $\bar{z} \in N \setminus D$ from the finite point set $N$ and the current generalized local upper bound set $U(D)$ for $D \subseteq N$ to obtain a valid generalized local upper bound set $U(N)$. The following correctness result is based on [13, Lemma 4.5, Lemma 4.6] and [38, Lemma 3.13] or [9], respectively. Note that a similar result remains true for generalized local lower bound sets $L(M) \subseteq \mathbb{R}^m$ given a finite point set $M \subseteq \mathbb{R}^m$ w.r.t. $Z$ for Algorithm 2 when starting with the set $L(\emptyset) = L'$.

**Theorem 5.7** Let $Z \subseteq \mathbb{R}^m$ be an initial enclosure as in Assumption 5.1 and let $N \subseteq \mathbb{R}^m$ be a finite set. Then starting with $U(\emptyset) = U'$ and applying Algorithm 1 iteratively on the points of $N$ returns a finite generalized local upper bound set $U(N) \subseteq \mathbb{R}^m$ given $N$ w.r.t. $Z$.

## 5.2 Local upper bound sets w.r.t. arbitrary ordering cones

In this section, we provide a generalization of the concepts of enclosure and local upper bound sets w.r.t. arbitrary closed, pointed, solid ordering cones. The results of this section are mainly based on [11].

According to [11], arbitrary ordering cones are important in financial mathematics for solving unbounded, multiobjective optimization problems, or for modeling decision-making with different preference relations. We consider a vector optimization problem of type

$$\begin{array}{cc} \min\limits_{x} & f(x) \\ s.t. & x \in \Omega \end{array} \quad \text{w.r.t. } K. \tag{5.1}$$

where $f \colon \mathbb{R}^n \to \mathbb{R}^m$ is a continuous vector-valued objective function and $\Omega \subseteq \mathbb{R}^n$ is a nonempty, closed feasible set, $f(\Omega)$ is compact, and $K \subseteq \mathbb{R}^m$ is an ordering cone of the following type (see [11, Assumption 3.1]):

**Assumption 5.8** Let $K \subseteq \mathbb{R}^m$ be a closed, pointed, solid, convex cone.

We will specifically study polyhedral ordering cones

$$C := \{z \in \mathbb{R}^m \mid Az \geq 0\} \tag{5.2}$$

with some matrix $A \in \mathbb{R}^{p \times m}$, where $p$ is the number of inequalities in the chosen polyhedral representation of the ordering cone and $m$ is the dimension of the objective space. For the polyhedral ordering cone $C$, Assumption 5.8 has the following meaning. Obviously, the set $C$ is closed and convex. Moreover, due to [11, Lemma 2.3] the cone $C$ is pointed if and only if $\operatorname{rank}(A) = m$ or, equivalently, $C \setminus \{0\} = \{z \in \mathbb{R}^m \mid Az \in \mathbb{R}^p_+ \setminus \{0\}\}$. The condition $\operatorname{rank}(A) = m$ implies that the matrix $A$ has full rank and that $p \geq m$. If the sets $\operatorname{int}(C)$ and $\{z \in \mathbb{R}^m \mid Az > 0\}$ are both nonempty, then we have $\operatorname{int}(C) = \{z \in \mathbb{R}^m \mid Az > 0\}$, see [11, Remark 2.5].

We recall the following optimality notions for the vector optimization problem (5.1). Consider a set $S \subseteq \mathbb{R}^m$ and a pointed ordering cone $K \subseteq \mathbb{R}^m$. A point $\bar{z} \in \mathbb{R}^m$ is called a minimal element of $S$ w.r.t. $K$ if it holds $\bar{z} \in S$ and

$$(\{\bar{z}\} - (K \setminus \{0\})) \cap S = \emptyset.$$

and it is called a weakly minimal element of $S$ w.r.t. $K$ if it holds $\bar{z} \in S$ and

$$(\{\bar{z}\} - \operatorname{int}(K)) \cap S = \emptyset.$$

We say that a point $\bar{x} \in \Omega$ is called (weakly) efficient for (5.1) w.r.t. $K$ if $f(\bar{x})$ is a (weakly) minimal element of $f(\Omega)$ w.r.t. $K$. The image point $f(\bar{x})$ is then called (weakly) nondominated for (5.1) w.r.t. $K$. We call the set of all efficient points of (5.1) w.r.t. $K$ the efficient set w.r.t. $K$. We call the set of all nondominated points of (5.1) w.r.t. $K$ the nondominated set w.r.t. $K$ and denote it by $\operatorname{nd}(f, \Omega, K)$.

For a cone $K$ as in Assumption 5.8, a box w.r.t. the cone $K$ is known as a *$K$-box* and is defined for two vectors $z^L, z^U \in \mathbb{R}^m$ by

$$[z^L, z^U]_K := (\{z^L\} + K) \cap (\{z^U\} - K).$$

The interior of the $K$-box is given by

$$(z^L, z^U)_K := \operatorname{int}([z^L, z^U]_K) = (\{z^L\} + \operatorname{int}(K)) \cap (\{z^U\} - \operatorname{int}(K)).$$

Note that $\operatorname{int}([z^L, z^U]_K) \neq \emptyset$ means that $z^U - z^L \in \operatorname{int}(K)$.

Analogously to Definition 3.3, and consistent with the general concept of Definition 3.5, we can easily formulate the concept of an enclosure by considering a general ordering cone $K \subseteq \mathbb{R}^m$ as in Assumption 5.8.

**Definition 5.9** ([11, Definition 4.1]) Let $K \subseteq \mathbb{R}^m$ be as in Assumption 5.8, let $\operatorname{nd}(f, \Omega, K)$ be the nondominated set of the vector optimization problem (5.1), and let $L, U \subseteq \mathbb{R}^m$ be two sets with

$$\operatorname{nd}(f, \Omega, K) \subseteq L + K \text{ and } \operatorname{nd}(f, \Omega, K) \subseteq U - K. \tag{5.3}$$

Then $L$ is called a *lower bound set*, $U$ is called an *upper bound set*, and the set which is given as

$$\mathcal{A} := \mathcal{A}(L, U, K) := (L + K) \cap (U - K) \tag{5.4}$$

is called an *enclosure* (or *approximation*) of the nondominated set $\operatorname{nd}(f, \Omega, K)$ given $L$ and $U$ w.r.t. $K$.

We emphasize that, similar to (3.2), by [11, Lemma 4.6] there is also a representation of the enclosure as the union of $K$-boxes. The width of an enclosure, defined in (3.6), has also been extended in [11, Definition 4.3] by considering suitable directions $k^0 \in K \setminus \{0\}$. The width $w(\mathcal{A}, k^0)$ of an enclosure $\mathcal{A} := \mathcal{A}(L, U, K)$ w.r.t. the direction $k^0 \in K \setminus \{0\}$ is given by the supremum of the optimization problem

$$\sup \left\{ t \in \mathbb{R} \,\middle|\, t \geq 0, \exists z \in \mathbb{R}^m \colon z, z + tk^0 \in \mathcal{A}(L, U, K) \right\}.$$

As in Proposition 3.17, by [11, Lemma 4.5] an enclosure $\mathcal{A}(L, U, K)$ of a given quality $\varepsilon > 0$ is suitable to verify that image points $z \in f(\Omega) \cap \mathcal{A}(L, U, K)$ are $\varepsilon$-nondominated points w.r.t. some suitable direction $k^0 \in K \setminus \{0\}$.

To obtain bounding sets $L$ and $U$ of an enclosure $\mathcal{A}(L, U, K)$, we can also generalize the concept of local lower and upper bound sets. We mainly focus on local upper bound sets.

First, we need to assume the availability of a $K$-box with nonempty interior, see [11, Assumption 3.1].

**Assumption 5.10** Let $K \subseteq \mathbb{R}^m$ be as in Assumption 5.8. Let $Z_K := [z^L, z^U]_K \subseteq \mathbb{R}^m$ be a $K$-box for some $z^L, z^U \in \mathbb{R}^m$ with $\operatorname{int}(Z_K) \neq \emptyset$.

For an ordering cone $K$ as in Assumption 5.8, the definition of the lower search region, the lower search zones, and the local upper bound sets reads as follows. Recall that a set $D \subseteq \mathbb{R}^m$ is called stable w.r.t. an ordering cone $K$ if for all $z^1, z^2 \in D$ it holds $z^1 \notin \{z^2\} + (K \setminus \{0\})$.

**Definition 5.11** ([11, Definition 3.5]) Let $K \subseteq \mathbb{R}^m$ be as in Assumption 5.8 and let $Z_K \subseteq \mathbb{R}^m$ be as in Assumption 5.10. Let $N \subseteq \operatorname{int}(Z_K)$ be a finite and stable set w.r.t. $K$. The *lower search region* for $N$ w.r.t. $K$ is

$$s(N, K) := \{z \in \operatorname{int}(Z_K) \mid \forall z' \in N \colon z \notin \{z'\} + K\} = \operatorname{int}(Z_K) \setminus (N + K)$$

and the *lower search zone* w.r.t. $K$ for some $u \in \mathbb{R}^m$ is

$$c(u, K) := \{z \in \operatorname{int}(Z_K) \mid z \in \{u\} - \operatorname{int}(K)\} = \operatorname{int}(Z_K) \cap (\{u\} - \operatorname{int}(K)).$$

A set $U = U(N, K) \subseteq Z_K$ is called a *local upper bound set* given $N$ w.r.t. $K$ if

(1) $s(N, K) = \bigcup_{u \in U(N,K)} c(u, K)$,

(2) $\forall u^1, u^2 \in U(N, K),\ u^1 \neq u^2 \colon c(u^1, K) \not\subseteq c(u^2, K)$.

Each point $u \in U(N, K)$ is called a *local upper bound* w.r.t. $K$.

Analogously, we can define for a point set $M \subseteq Z_K$ that is finite and stable w.r.t. $K$, the upper search region $S(M, K)$ w.r.t. $K$, the upper search zone $C(l, K)$ w.r.t. $K$ for some $l \in \mathbb{R}^m$, and the local lower bound set $L = L(M, K) \subseteq Z_K$ w.r.t. $K$, see [11, Definition 3.28].

The following example, based on [11, Example 3.6, Example 3.27], illustrates the concepts from Definition 5.11 of a lower search region w.r.t. $K$, a lower search zone w.r.t. $K$, and a local upper bound set w.r.t. $K$ for $m = 2$.

**Example 5.12** We consider the polyhedral ordering cone $K := C := \{z \in \mathbb{R}^m \mid Az \geq 0\}$ with the matrix

$$A := \begin{pmatrix} -1 & 2 \\ 2 & -1 \end{pmatrix}$$

and the $C$-box $Z_C := [z^L, z^U]_C$ where $z^L := (0, 0)^\top$ and $z^U := (6, 6)^\top$. Let the set $N := \{z^1, z^2\}$ be given by the two points $z^1 := (2, 3)^\top$ and $z^2 := (3, 2)^\top$. Note that the set $N$ is a finite and stable set w.r.t. $C$ and it holds $N \subseteq \operatorname{int}(Z_C)$. It can be easily verified that the set $U(N, C) := \{u^1, u^2, u^3\}$, where $u^1 := (2\frac{2}{3}, 4\frac{1}{3})^\top$, $u^2 := (4, 4)^\top$, and $u^3 := (4\frac{1}{3}, 2\frac{2}{3})^\top$, is a local upper bound set given $N$ w.r.t. $C$. This setting is illustrated in Figure 10.

We emphasize that, similar to Theorem 4.14, by [11, Theorem 3.16] the maximal set of the closure of the lower search region w.r.t. $K$ is a local upper bound set w.r.t. $K$. Moreover, note that [11, Lemma 3.10] provides a similar characterization for local upper bound sets w.r.t. general ordering cones as Proposition 4.8, in which condition (2) has been replaced by the stability of the bounding set (see condition (2a) of Proposition 4.8) and the nonemptiness of the lower search zones (see condition (2b) of Proposition 4.8). Furthermore, local upper bound sets w.r.t. closed, pointed, solid ordering cones as in Assumption 5.8 are in general not finite, not closed sets and not uniquely defined. This holds even when $K$ is a polyhedral ordering cone with $p > m$, as the following example shows, which is based on [11, Example 3.13, Remark 3.14].

**Example 5.13** We consider the polyhedral ordering cone $C := \{y \in \mathbb{R}^3 \mid Ay \geq 0\}$ with the matrix

$$A := \begin{bmatrix} 0 & 2 & 1 \\ 2 & 0 & 1 \\ -2 & 0 & 1 \\ 0 & -2 & 1 \end{bmatrix}.$$

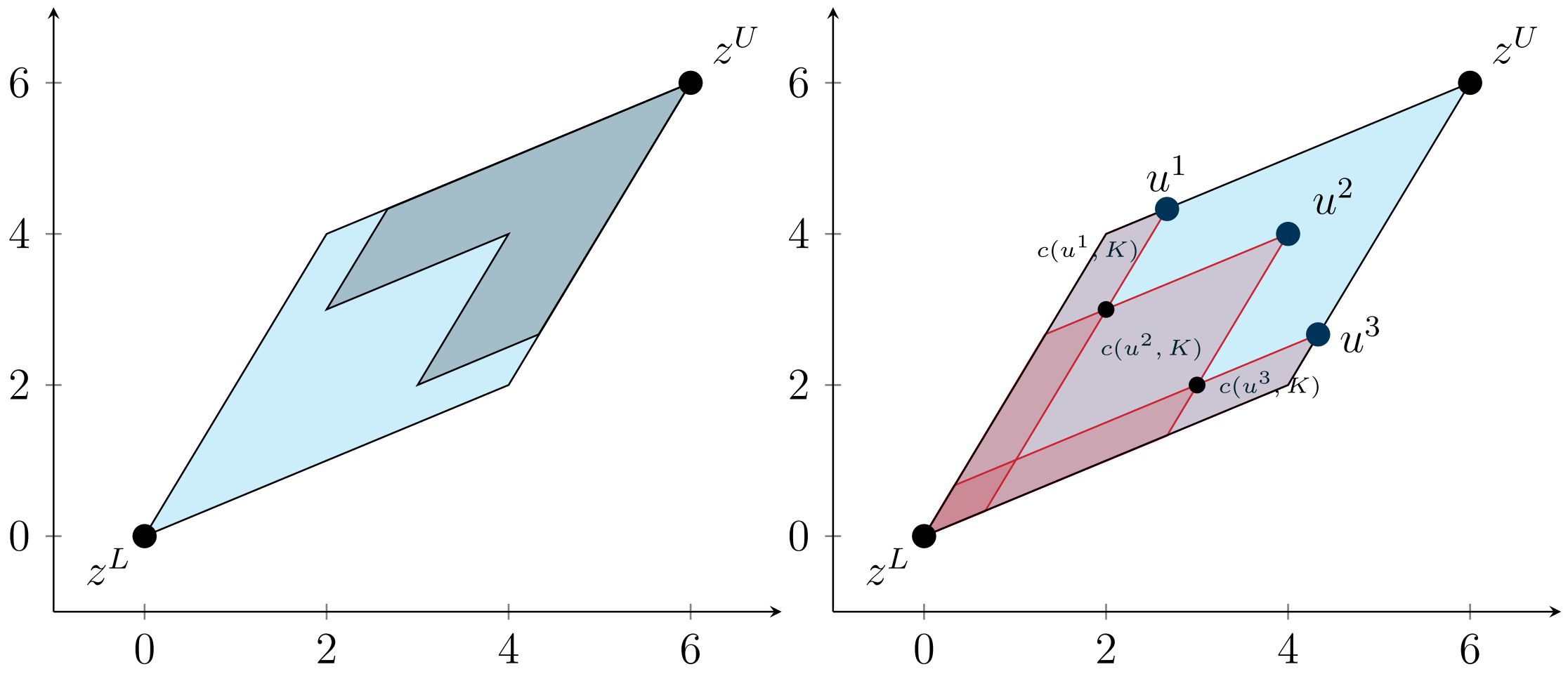

Figure 10: The $C$-box $Z_C$ in light blue as well as the set $(N + C) \cap Z_C$ for $N = \{z^1, z^2\}$ in grey (left), and the local upper bound set $U(N, C) = \{u^1, u^2, u^3\}$ together with the lower search zones $c(u, C)$ of each local upper bound $u \in U(N, C)$ in shades of red (right), according to Example 5.12. This figure is based on [11, Figure 1].

The cone $C$ is the conic hull of the four generating vectors $(1, 1, 2)^\top, (1, -1, 2)^\top, (-1, 1, 2)^\top$, and $(-1, -1, 2)^\top$. We consider the $C$-box $Z_C$ that is defined by its lower bound $z^L := (0, 0, 0)^\top$ and its upper bound $z^U := (0, 0, 6)^\top$. Let $z^* := (0, 0, 2)^\top$ and $N := \{z^*\}$. In Figure 11 we visualize the set $\left(\bigcup_{i=1}^4 \{v^i\} - C\right) \cap Z_C$, where $v^1 := (1, 1, 4)^\top, v^2 := (-1, 1, 4)^\top, v^3 := (1, -1, 4)^\top$ and $v^4 := (-1, -1, 4)^\top$ are those vertices of the $C$-box $[z^*, z^U]_C = Z_C \cap (\{z^*\} + C)$ that are distinct from $z^*$ or $z^U$. We see for any finite set $U$ that

$$s(N, C) = (z^L, z^U)_C \setminus (\{z^*\} + C) \neq \bigcup_{v \in U} (\{v\} - \operatorname{int}(C)) \cap (z^L, z^U)_C = \bigcup_{v \in U} c(v, C).$$

Figure 11 also illustrates that

$$U := \operatorname{conv}\{v^1, v^2\} \cup \operatorname{conv}\{v^2, v^4\} \cup \operatorname{conv}\{v^3, v^4\} \cup \operatorname{conv}\{v^1, v^3\}$$

satisfies the conditions (1) and (2) of Definition 5.11 and thus is a local upper bound set given $N$ w.r.t. $C$. Note that the set $U$ is not finite, but closed. Furthermore, we see that the set

$$U^1 := (\operatorname{conv}\{v^1, v^2\} \cup \operatorname{conv}\{v^2, v^4\} \cup \operatorname{conv}\{v^3, v^4\} \cup \operatorname{conv}\{v^1, v^3\}) \setminus \{v^1, v^2, v^3, v^4\}$$

also satisfies the conditions (1) and (2) of Definition 5.11 and thus is also a local upper bound set given $N$ w.r.t. $C$, but it is not closed. A discrete representation of the set $U^1$ is drawn in Figure 11 (d) that shows that it holds $\bigcup_{v \in U^1} c(v, C) = s(N, C)$.

We also obtain results that relate the nondominated set of the vector optimization problem (5.1) with the local lower and upper bound sets w.r.t. an ordering cone $K$. Note that the approximation results are slightly weaker than Theorem 4.19 because the local lower and upper bound sets w.r.t. $K$ are, in general, not necessarily closed.

**Theorem 5.14** ([11, Theorem 3.17, Theorem 3.30]) Let $K \subseteq \mathbb{R}^m$ be as in Assumption 5.8, let $Z_K \subseteq \mathbb{R}^m$ be as in Assumption 5.10, and let $f(\Omega) \subseteq \operatorname{int}(Z_K)$.

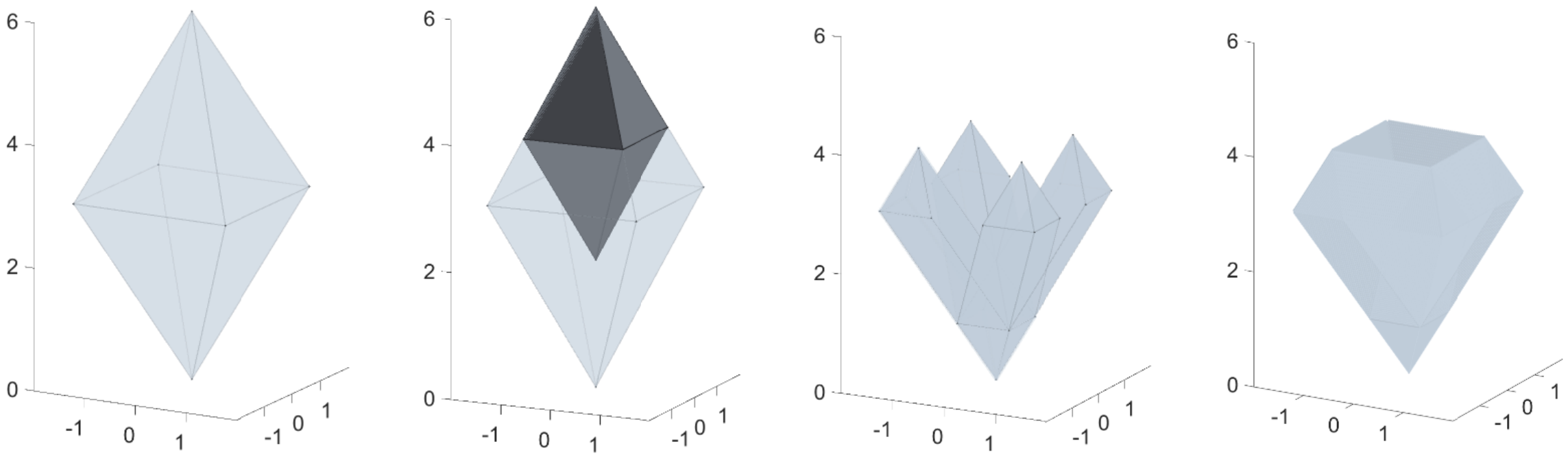

Figure 11: From left to right: (a) Initial box $[z^L, z^U]_C$ in light gray; (b) the set $\{(0,0,2)^\top\}+C$ to be cut out from the initial box in dark gray; (c) $\bigcup_{i=1}^{4}(\{v^i\}-C)\cap[z^L,z^U]_C$ with $v^1 := (1,1,4)^\top$, $v^2 := (-1,1,4)^\top$, $v^3 := (1,-1,4)^\top$, and $v^4 := (-1,-1,4)^\top$; and (d) $\bigcup_{u\in\bar{U}}(\{u\}-C)\cap[z^L,z^U]_C$, where $\bar{U}$ is a discrete subset of $U^1$, see Example 5.13. This figure is taken from [11, Figure 2].

(a) Let $N \subseteq \operatorname{int}(Z_K)\cap(f(\Omega)+K)$ be a finite and stable set w.r.t. $K$ and let $U(N,K)$ be a local upper bound set given $N$ w.r.t. $K$. Then it holds $\operatorname{nd}(f,\Omega,K) \subseteq N\cup s(N,K)$ and

$$\operatorname{nd}(f,\Omega,K) \subseteq N\cup(U(N,K)-K) \subseteq \operatorname{cl}(U(N,K))-K.$$

(b) Let $M \subseteq \operatorname{int}(Z_K)\cap(f(\Omega)+\operatorname{int}(K))^{\complement}$ be a finite and stable set w.r.t. $K$ and let $L(M,K)$ be a local lower bound set given $M$ w.r.t. $K$. Then it holds

$$\operatorname{nd}(f,\Omega,K) \subseteq \operatorname{cl}(L(M,K))+K.$$

In summary, for a closed, pointed, solid ordering cone $K \subseteq \mathbb{R}^m$, the concepts of enclosure and local lower and upper bound sets can be defined. However, these bounding sets are generally neither closed nor unique. In the special case that $K$ is a polyhedral ordering cone and the number of inequalities in the chosen polyhedral representation ($p$) and the dimension of the objective space ($m$) coincide, then the local lower and upper bound sets w.r.t. $K$ are finite and uniquely defined. In this case, existing algorithms can be used to compute these sets and enclosures w.r.t. $K$; see [11].

# 6 A simple enclosure algorithm for convex continuous multiobjective optimization

In this section, we illustrate how some of the previously introduced theoretical results for (generalized) local lower and upper bound sets and enclosures can be applied to develop enclosure algorithms. Therefore, we consider an enclosure algorithm, Algorithm 3, for convex, continuous multiobjective optimization. The presented method is a specially adapted version of the enclosure algorithm AdEnA from [13] for continuous multiobjective optimization.

We will explain why we have to consider the generalized concept of local lower and upper bound sets (as in Definition 5.2 and Definition 5.3) and we discuss when it is useful

**Algorithm 3** Advanced Enclosure Algorithm (AdEnA)

**Input:** Quality parameter $\varepsilon > 0$ and initial box $Z$ with its lower bound $z^L$ and its upper bound $z^U$ as in (4.1) with $\mathrm{nd}(f, \Omega) \subseteq \mathrm{int}(Z)$

**Output:** Update point sets $N$ and $M$, generalized local lower bound set $L$ and generalized local upper bound set $U$ of the enclosure $E(L, U)$

**procedure** AdEnA($\varepsilon$,$z^L$,$z^U$)
Initialize $M = \emptyset$, $N = \emptyset$, $L = \{z^L\}$ and $U = \{z^U\}$
**while** $w(E(L, U)) > \varepsilon$ **do**
 Set $\widetilde{L} := L$ and $\widetilde{U} := U$
 **for** $l \in \widetilde{L}$ **do**
  **if** $(\{l + \varepsilon e\} + \mathrm{int}(\mathbb{R}^m_+)) \cap \widetilde{U} \neq \emptyset$ **then**
   Select $u \in (\{l + \varepsilon e\} + \mathrm{int}(\mathbb{R}^m_+)) \cap \widetilde{U}$ with maximal $s(l, u)$.
   Solve (6.2) for $(l, u)$ with minimal solution $(\bar{x}, \bar{t})$.
   Set $\bar{z} := f(\bar{x})$ and $\hat{z} := l + \bar{t}(u - l)$
   $M = M \cup \{\hat{z}\}$
   $N = N \cup \{\bar{z}\}$
   $L$ = UpdateLLB($L$,$\hat{z}$)
   $U$ = UpdateLUB($U$,$\bar{z}$)
  **end if**
 **end for**
**end while**
**end procedure**

to apply the classical concepts of local lower and upper bound sets (as in Definition 4.1 and Definition 4.3), see Remark 6.3 and Example 6.4.

We focus on the convex continuous multiobjective optimization problem

$$\begin{array}{cc} \min\limits_{x \in \mathbb{R}^n} & f(x) \\ s.t. & g(x) \leq 0 \end{array} \tag{6.1}$$

with a convex, continuous vector-valued objective function $f \colon \mathbb{R}^n \to \mathbb{R}^m$, a convex, continuous constraint function $g \colon \mathbb{R}^n \to \mathbb{R}^q$. We assume that the convex feasible set $\Omega := \{x \in \mathbb{R}^n \mid g(x) \leq 0\}$ is nonempty and compact. By this, the image set $f(\Omega)$ is nonempty and compact, and thus (6.1) has efficient and nondominated points. Recall that we denote the nondominated set of (6.1) by $\mathrm{nd}(f, \Omega)$, the weakly nondominated set of (6.1) by $\mathrm{wnd}(f, \Omega)$, and the $\varepsilon$-weakly nondominated set of (6.1) by $\varepsilon - \mathrm{wnd}(f, \Omega)$ for some $\varepsilon > 0$.

The goal of AdEnA is to compute an enclosure $E(L, U)$ given by a generalized local lower bound set $L = L(M)$ and a generalized local upper bound set $U = U(N)$ of the nondominated set $\mathrm{nd}(f, \Omega)$. The update point sets $N \subseteq \mathrm{wnd}(f, \Omega) \subseteq f(\Omega)$ and $M \subseteq (f(\Omega) + \mathrm{int}(\mathbb{R}^m_+))^{\complement}$ will be finite sets. The enclosure width $w(E(L, U))$ shall be less than or equal to some optimality tolerance $\varepsilon > 0$.

First, for our approximation result, Theorem 5.6, and for the initialization of the generalized local lower and upper bound sets, we require an initial box $Z$ as in (4.1) such that $\mathrm{nd}(f, \Omega) \subseteq \mathrm{int}(Z)$. A suitable initial box can be constructed as follows. First, we require a box $A := [a^L, a^U]$ with a lower bound $a^L \in \mathbb{R}^m$ and an upper bound $a^U \in \mathbb{R}^m$ such that $a^L \leq a^U$ and $\mathrm{nd}(f, \Omega) \subseteq A$. We can determine these lower and upper bounds, for example, by interval arithmetic. Next, we apply some small shifts $\sigma^L > 0$ and $\sigma^U > 0$ to the lower bound $a^L$ and the upper bound $a^U$, to obtain the bounds of the initial box $Z := [z^L, z^U]$. These are given by the points

$$z^L := a^L - \sigma^L e \text{ and } z^U := a^U + \sigma^U e.$$

It follows that $\operatorname{int}(Z) \neq \emptyset$ and $Z = \operatorname{cl}(\operatorname{int}(Z))$ as well as $\operatorname{nd}(f, \Omega) \subseteq \operatorname{int}(Z)$. Note that since the box $A$ is nonempty, due to Proposition 3.22 the width of the initial box $Z$ is given by $w(Z) = \sigma^L + \sigma^U + w(A)$.

We initialize in AdEnA the finite update point sets $M$ and $N$ by the empty set and set the initial generalized local upper bound set to the upper bound of the initial box, i.e., $U = U(\emptyset) := \{z^U\}$, and set the initial generalized local lower bound to the lower bound of the initial box, i.e., $L = L(\emptyset) := \{z^L\}$. Thus, our initial enclosure $E(L, U)$ is given by the box $Z = [z^L, z^U]$, which approximates the nondominated set $\operatorname{nd}(f, \Omega)$ of (6.1).

At the beginning of each iteration, we have finite update point sets $N \subseteq \operatorname{wnd}(f, \Omega)$ and $M \subseteq (f(\Omega) + \operatorname{int}(\mathbb{R}^m_+))^\complement$, a finite generalized local lower bound set $L = L(M)$ and a finite generalized local upper bound set $U = U(N)$. These bounding sets determine the current enclosure $E(L, U)$. Because $N \subseteq \operatorname{wnd}(f, \Omega) \subseteq f(\Omega) \subseteq f(\Omega) + \mathbb{R}^m_+$ is a finite set, $U$ is a finite generalized local upper bound set, $M \subseteq (f(\Omega) + \operatorname{int}(\mathbb{R}^m_+))^\complement$ is a finite set and $L$ is a finite generalized local lower bound set, due to Theorem 5.6, we have

$$\operatorname{nd}(f, \Omega) \subseteq U - \mathbb{R}^m_+ \text{ and } \operatorname{nd}(f, \Omega) \subseteq L + \mathbb{R}^m_+.$$

Hence, we get

$$\operatorname{nd}(f, \Omega) \subseteq (L + \mathbb{R}^m_+) \cap (U - \mathbb{R}^m_+) = E(L, U).$$

When the termination criterion that the width $w(E(L, U))$ of the current enclosure $E(L, U)$ is less than or equal to the optimality tolerance $\varepsilon > 0$ is satisfied, then, due to Proposition 3.17 all points in the enclosure $E(L, U)$ that are also in the image set $f(\Omega)$ are $\varepsilon$-weakly nondominated for (6.1). In order to obtain from the finite set $N \subseteq \operatorname{wnd}(f, \Omega)$ the finite and stable set $\min(N) \subseteq \operatorname{wnd}(f, \Omega)$, we can, for example, use pairwise comparison of elements for a small set $N$ or the Jahn-Graef-Younes method for a larger set $N$ (see [23]).

However, when the width $w(E(L, U))$ of the current enclosure is greater than the optimality tolerance $\varepsilon > 0$, then, according to Proposition 3.15, we find some bounds $l^*, u^* \in L \times U$ with $l^* \leq u^*$ for which the width $w(E(L, U)) = s(l^*, u^*)$ is attained. As $\varepsilon > 0$, we even get $u^* - l^* > \varepsilon e > 0$. This gives us a box $[l^*, u^*]$ with $l^* < u^*$ where finding update points and updating the generalized local lower and upper bound sets can lead to the largest possible improvement of the width of the enclosure. For looping through the bounding sets, we fix the current generalized local lower and upper bound sets and set $\widetilde{L} := L$ and $\widetilde{U} := U$. As the size of the bounding sets $L$ and $U$ can increase very much during the algorithm, considering all possible combinations to find the bounds $l^*$ and $u^*$ can be computationally expensive. Consequently, another approach is to loop for all lower bounds $l \in \widetilde{L}$ through all upper bounds $u \in \widetilde{U}$ with $l < u$ and $s(l, u) > \varepsilon$, i.e., $u \in (\{l + \varepsilon e\} + \operatorname{int}(\mathbb{R}^m_+)) \cap \widetilde{U}$. For each $l \in \widetilde{L}$ we find the points $u \in (\{l + \varepsilon e\} + \operatorname{int}(\mathbb{R}^m_+)) \cap \widetilde{U}$ with the maximal edge length $s(l, u)$. To find new update points, we consider the subproblem

$$\begin{array}{rl} \min\limits_{x,t} & t \\ s.t. & f(x) - l - t(u - l) \leq 0, \\ & x \in \Omega,\ t \in \mathbb{R}. \end{array} \tag{6.2}$$

As mentioned in [13], we have the following properties for the minimal solutions of (6.2): According to [20, Proposition 2.3.4, Theorem 2.3.1] for each pair $(l, u) \in \widetilde{L} \times \widetilde{U}$ with $l < u$, there exists a minimal solution $(\bar{x}, \bar{t}) \in \Omega \times \mathbb{R}$ of (6.2). Furthermore, according to [32, Theorem 3.2], the image point $\bar{z} := f(\bar{x}) \in f(\Omega)$ is weakly nondominated for (6.1). Moreover, it holds $\hat{z} := l + \bar{t}(u - l) \in (f(\Omega) + \text{int}(\mathbb{R}^m_+))^\complement$.

Consequently, when iterating through all points $l \in \widetilde{L}$ and all points $u \in (\{l + \varepsilon e\} + \text{int}(\mathbb{R}^m_+)) \cap \widetilde{U}$ with the maximal edge length $s(l, u)$, we apply Algorithm 2 with the current generalized local lower bound set $L = L(M)$ and the update point $\hat{z} = l + \bar{t}(u - l)$ to obtain the updated generalized local lower bound set $L = L(M \cup \{\hat{z}\})$. Next, we apply Algorithm 1 with the current generalized local upper bound set $U = U(N)$ and the update point $\bar{z} = f(\bar{x})$ to obtain the updated generalized local upper bound set $U = U(N \cup \{\bar{z}\})$. Furthermore, we add the point $\hat{z} = l + \bar{t}(u - l) \in (f(\Omega) + \text{int}(\mathbb{R}^m_+))^\complement$ to the finite point set $M \subseteq (f(\Omega) + \text{int}(\mathbb{R}^m_+))^\complement$ and add the point $\bar{z} = f(\bar{x})$ to the finite point set $N \subseteq \text{wnd}(f, \Omega)$. Sometimes, it might be useful to have stable update point sets $M$ and $N$ during the execution of Algorithm 3. This can be achieved, for example, by using the filtering steps described in [26, Algorithm 3, Algorithm 4]. These are valid according to [26, Lemma 4.6, Lemma 4.7].

Afterwards, we go back to check whether the termination criterion $w(E(L, U)) \leq \varepsilon$ is satisfied for the updated enclosure $E(L, U)$.

The convergence and finiteness for AdEnA, Algorithm 3, can be derived by [13, Theorem 5.2] and [13, Corollary 5.3]. The main idea is that by updating the generalized local lower and upper bound sets within one iteration of Algorithm 3, for the pair $(l^*, u^*)$ a box with a volume of at least $(\varepsilon/2)^m$ is removed from the enclosure. After a finite number of iterations, the volume of the current enclosure is less than or equal to $(\varepsilon/2)^m$. This causes the width of the current enclosure to be less than or equal to $\varepsilon$.

**Theorem 6.1** Let $Z = [z^L, z^U]$ be an initial box as in (4.1) with $\text{nd}(f, \Omega) \subseteq \text{int}(Z)$, and let $\varepsilon > 0$. Denote by $L^{start}$ and $U^{start}$ the generalized local lower and upper bound sets at the beginning of some iteration of Algorithm 3 and by $L^{end}$ and $U^{end}$ the sets at the end of the same iteration. Additionally, assume $w(E(L^{start}, U^{start})) > \varepsilon$. Then, within that iteration, the volume of the enclosure $E(L^{start}, U^{start})$ is reduced by at least $(\varepsilon/2)^m$, i.e.,

$$\text{vol}(E(L^{end}, U^{end})) < \text{vol}(E(L^{start}, U^{start})) - \left(\frac{\varepsilon}{2}\right)^m.$$

As a consequence, Algorithm 3 is finite, i.e., after a finite number of iterations it holds $w(E(L, U)) \leq \varepsilon$.

To illustrate how Algorithm 3 works, we provide a step-by-step computation for Example 3.2.

**Example 6.2** We consider the convex multiobjective optimization problem from Example 3.2. The aim is to find an enclosure $E(L(M), U(N))$ of the nondominated set $\text{nd}(f, \Omega)$ with a width $w(E(L(M), U(N)))$ of at most $\varepsilon := 0.6$.

First, we consider the box $A := [a^L, a^U] \subseteq \mathbb{R}^2$ with the lower bound $a^L := (-1, -1)^\top$ and the upper bound $a^U := (1, 1)^\top$. For the shifts $\sigma^L := \sigma^U := 0.5$, we obtain the initial box $Z := [z^L, z^U]$ with its lower bound $z^L := (-1.5, -1.5)^\top$ and its upper bound $z^U := (1.5, 1.5)^\top$. Note that $z^L < z^U$, $\text{int}(Z) \neq \emptyset$, $Z = \text{cl}(\text{int}(Z))$, and

$$\text{nd}(f, \Omega) \subseteq f(\Omega) = \bar{\mathbb{B}}((0, 0)^\top, 1) \subseteq ((-1.5, -1.5)^\top, (1.5, 1.5)^\top) = \text{int}(Z).$$

We initialize the bounding sets

$$L(M^0) := \{z^L\} \quad \text{and} \quad U(N^0) := \{z^U\}$$

as well as the finite point sets $M^0 := \emptyset$ and $N^0 := \emptyset$. Note that $w(E(L(M^0), U(N^0))) = 3 > 0.6 = \varepsilon$. As the termination criterion is not satisfied, we select the bounds $l^{0,1} := (-1.5, -1.5)^\top$ and $u^{0,1} := (1.5, 1.5)^\top$. The corresponding subproblem (6.2) for $(l^{0,1}, u^{0,1})$ is given by

$$\begin{aligned}
\min_{(x,t) \in \mathbb{R}^3} \quad & t \\
s.t. \quad & x_1 + 1.5 - 3t \leq 0 \\
& x_2 + 1.5 - 3t \leq 0 \\
& x_1^2 + x_2^2 - 1 \leq 0
\end{aligned}$$

which has the minimal solution $(\bar{x}^{1,1}, \bar{t}^{1,1}) := ((-0.5\sqrt{2}, -0.5\sqrt{2})^\top, 1/2 - \sqrt{2}/6)$. We compute the update points $\bar{z}^{1,1} := f(\bar{x}^{1,1}) = (-0.5\sqrt{2}, -0.5\sqrt{2})^\top$ and $\hat{z}^{1,1} := l^{0,1} + \bar{t}^{1,1}(u^{0,1} - l^{0,1}) = (-0.5\sqrt{2}, -0.5\sqrt{2})^\top$. We get updated point sets $M^{1,1} := \{\hat{z}^{1,1}\}$ and $N^{1,1} := \{\bar{z}^{1,1}\}$. We update the generalized local lower and upper bound sets by applying Algorithm 2 for $L(M^0)$ and $\hat{z}^{1,1}$, and by applying Algorithm 1 for $U(N^0)$ and $\bar{z}^{1,1}$. We obtain

$$L(M^{1,1}) := \{l^{1,1}, l^{1,2}\} \text{ and } U(N^{1,1}) := \{u^{1,1}, u^{1,2}\}$$

where $l^{1,1} := (-1.5, -0.5\sqrt{2})^\top$, $l^{1,2} := (-0.5\sqrt{2}, -1.5)^\top$, $u^{1,1} := (-0.5\sqrt{2}, 1.5)^\top$, and $u^{1,2} := (1.5, -0.5\sqrt{2})^\top$. The width of the current enclosure $E(L(M^{1,1}), U(N^{1,1}))$ is $w(E(L(M^{1,1}), U(N^{1,1}))) = 1.5 - 0.5\sqrt{2} \approx 0.79 > 0.6 = \varepsilon$. This means that the termination criterion is not satisfied.

For the second iteration, we have to consider the pairs $(l^{1,1}, u^{1,1})$ and $(l^{1,2}, u^{1,2})$ as only their corresponding boxes have a shortest edge length larger than $\varepsilon$. First, the subproblem (6.2) for $(l^{1,1}, u^{1,1})$ has the minimal solution $(\bar{x}^{2,1}, \bar{t}^{2,1}) := ((-1, 0)^\top, 1/(3 - \sqrt{2}))$. We set $\bar{z}^{2,1} := f(\bar{x}^{2,1}) = (-1, 0)^\top$ and $\hat{z}^{2,1} := l^{1,1} + \bar{t}^{2,1}(u^{1,1} - l^{1,1}) = (-1, (11 - \sqrt{2})/14)^\top$. We get updated point sets $M^{2,1} := \{\hat{z}^{1,1}, \hat{z}^{2,1}\}$ and $N^{2,1} := \{\bar{z}^{1,1}, \bar{z}^{2,1}\}$. We update the generalized local lower and upper bound sets by applying Algorithm 2 for $L(M^{1,1})$ and $\hat{z}^{2,1}$, and by applying Algorithm 1 for $U(N^{1,1})$ and $\bar{z}^{2,1}$. We obtain

$$L(M^{2,1}) := \{l^{2,1}, l^{2,2}, l^{1,2}\} \text{ and } U(N^{2,1}) := \{u^{2,1}, u^{2,2}, u^{1,2}\}$$

where $l^{2,1} := (-1.5, (11 - \sqrt{2})/14)^\top$, $l^{2,2} := (-1, -0.5\sqrt{2})^\top$, $u^{2,1} := (-1, 1.5)^\top$, and $u^{2,2} := (-0.5\sqrt{2}, 0)^\top$. Next, the subproblem (6.2) for $(l^{1,2}, u^{1,2})$ has the minimal solution $(\bar{x}^{2,2}, \bar{t}^{2,2}) := ((0, -1)^\top, 1/(3 - \sqrt{2}))$. We set $\bar{z}^{2,2} := f(\bar{x}^{2,2}) = (0, -1)^\top$ and $\hat{z}^{2,2} := l^{1,2} + \bar{t}^{2,2}(u^{1,2} - l^{1,2}) = ((11 - \sqrt{2})/14, -1)^\top$. We get the updated point sets $M^{2,2} := \{\hat{z}^{1,1}, \hat{z}^{2,1}, \hat{z}^{2,2}\}$ and $N^{2,2} := \{\bar{z}^{1,1}, \bar{z}^{2,1}, \bar{z}^{2,2}\}$. We update the generalized local lower and upper bound sets by applying Algorithm 2 for $L(M^{2,1})$ and $\hat{z}^{2,2}$, and by applying Algorithm 1 for $U(N^{2,1})$ and $\bar{z}^{2,2}$. We obtain

$$L(M^{2,2}) := \{l^{2,1}, l^{2,2}, l^{2,3}, l^{2,4}\} \text{ and } U(N^{2,2}) := \{u^{2,1}, u^{2,2}, u^{2,3}, u^{2,4}\}$$

where $l^{2,3} := (-0.5\sqrt{2}, -1)^\top$, $l^{2,4} := ((11 - \sqrt{2})/14, -1.5)^\top$, $u^{2,3} := (0, -0.5\sqrt{2})^\top$, and $u^{2,4} := (1.5, -1)^\top$. The width of the current enclosure $E(L(M^{2,2}), U(N^{2,2}))$ is given by $w(E(L(M^{2,2}), U(N^{2,2}))) = 0.5 < 0.6 = \varepsilon$. Thus, the termination criterion is satisfied and Algorithm 3 ends. The bounding sets coincide with the ones from Example 3.2. We have $\mathrm{nd}(f, \Omega) \subseteq E(L(M^{2,2}), U(N^{2,2}))$ and $N^{2,2} \subseteq \mathrm{wnd}(f, \Omega)$. The final enclosure after applying Algorithm 3 with $\varepsilon = 0.6$ is illustrated in the left picture of Figure 12.

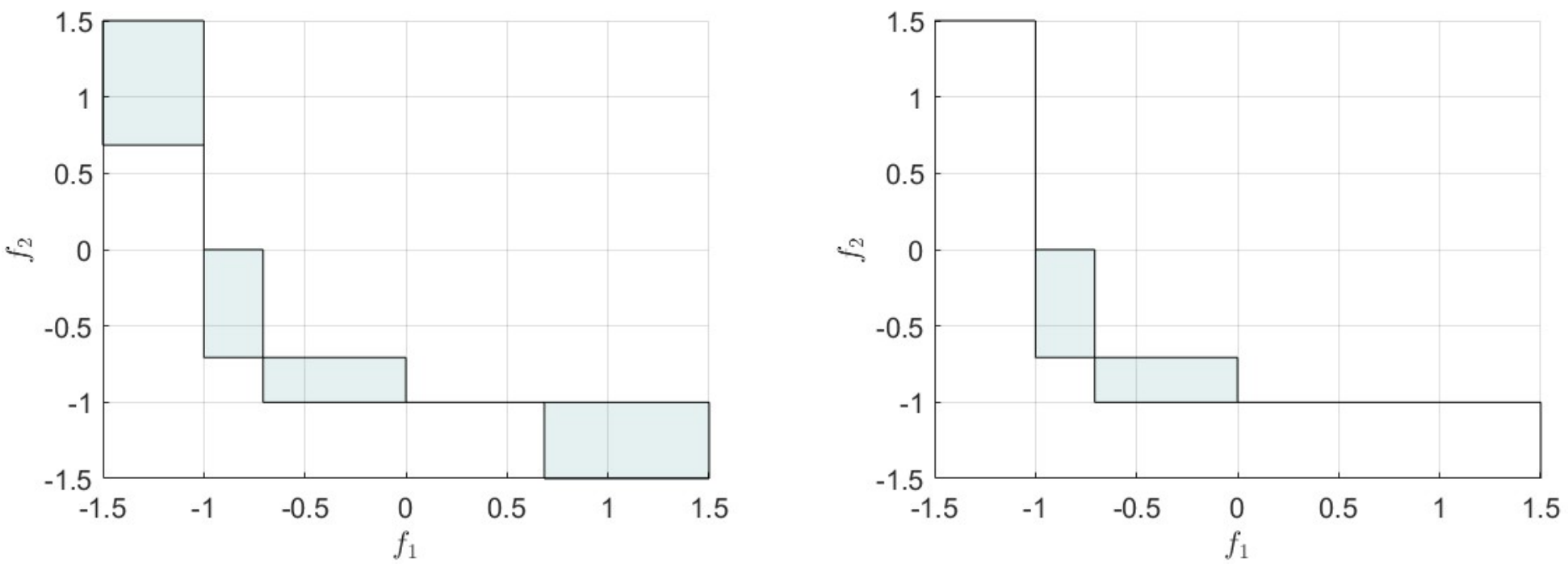

Figure 12: Resulting enclosures after the application of Algorithm 3 for the convex multiobjective optimization problem (3.3) from Example 3.2 with $\varepsilon := 0.6$ as in Example 6.2 (left) and with $\varepsilon := 0.3$ as in Example 6.4 (right).

Next, we take a look at why we had to consider generalized local lower and upper bound sets instead of local lower and upper bound sets for the algorithm. First, we note in Remark 6.3 that the update points do not have to be located in the interior of the initial box as it is required in the definitions of local lower and upper bound sets (see Definition 4.1 and Definition 4.3) as well as in the approximation results, Theorem 4.19 and Theorem 4.20. We illustrate this behavior of the update points in Example 6.4. However, the containment property is not needed for generalized local lower and upper bound sets (see Definition 5.2, Definition 5.3, and Theorem 5.6). Consequently, we must be very careful about which bounding concept we use.

**Remark 6.3** Let $Z = [z^L, z^U]$ be a box as in (4.1) with $\mathrm{nd}(f, \Omega) \subseteq \mathrm{int}(Z)$ and let $l \in Z \cap (f(\Omega) + \mathrm{int}(\mathbb{R}^m_+))^{\complement}$ and $u \in Z \cap (f(\Omega) + \mathbb{R}^m_+)$ with $l < u$. For a minimal solution $(\bar{x}, \bar{t}) \in \Omega \times \mathbb{R}$ of (6.2) for $(l, u)$, one can easily show $\bar{t} \in [0, 1]$ and $z^L < f(\bar{x}) \leq l + \bar{t}(u - l) \leq u \leq z^U$. We set $\bar{z} := f(\bar{x}) \in \mathrm{wnd}(f, \Omega)$ and $\hat{z} := l + \bar{t}(u - l) \in \mathbb{R}^m$. We see that, in general, we can only ensure $\bar{z}, \hat{z} \in Z$, but not $\bar{z}, \hat{z} \in \mathrm{int}(Z)$. However, if $\mathrm{wnd}(f, \Omega) \subseteq \mathrm{int}(Z)$, then, because $\bar{z} \in \mathrm{wnd}(f, \Omega)$, we have $\bar{z} \in \mathrm{int}(Z)$. Then we can consider local upper bound sets instead of generalized local upper bound sets. Nevertheless, we still do not obtain $\hat{z} \in \mathrm{int}(Z)$, which can be seen in Example 6.4. Note that other approximation algorithms such as those in [16, 29] assume $f(\Omega) \subseteq \mathrm{int}(Z)$, consider update points $f(\bar{x}) \in f(\Omega)$ for some $\bar{x} \in \Omega$, and use local upper bound sets for the upper bounding procedure, but apply different kinds of lower bounding procedures.

**Example 6.4** We consider Example 6.2 but for $\varepsilon = 0.3$. In this case, all calculations from Example 6.2 remain valid, but we cannot terminate after two iterations because $w(E(L(M^{2,2}), U(N^{2,2}))) = 0.5 > 0.3 = \varepsilon$. We have to do another main loop. In particular, we consider the bounds $l^{2,1} := (-1.5, (11 - \sqrt{2})/14)^\top$ and $u^{2,1} := (-1, 1.5)^\top$ and solve the corresponding subproblem (6.2) for $(l^{2,1}, u^{2,1})$. The minimal solution is given by $(\bar{x}^{3,1}, \bar{t}^{3,1}) := ((-1, 0)^\top, 1)$. We get $\bar{z}^{3,1} := f(\bar{x}^{3,1}) = (-1, 0)^\top \in \mathrm{int}(Z)$. However, we have $\hat{z}^{3,1} := l^{2,1} + \bar{t}^{3,1}(u^{2,1} - l^{2,1}) = u^{2,1} = (-1, 1.5)^\top \in Z \setminus \mathrm{int}(Z)$, as $\hat{z}^{3,1}_2 = 1.5 = z^U_2$. This shows that the update point $\hat{z}$ does not satisfy the required assumption of Definition 4.3 for local lower bound sets but does satisfy that of Definition 5.3 for generalized local lower bound sets. The resulting enclosure after executing the whole iteration is illustrated in the right picture of Figure 12.

Using the following two test instances, we will illustrate what the resulting enclosures might look like for two and three objective functions. The following numerical tests are performed on a machine with an Intel Core i7-14700K processor with 3.40 GHz and 32.0 GB of RAM. We use MATLAB 2023b and the average results of bench(5) are LU = 0.2230, FFT = 0.5451, ODE = 0.0821, Sparse = 2.4133, 2-D = 0.2790 and 3-D = 1.0104. We apply the toolbox INTLAB from [34] in version V12 for interval arithmetic in MATLAB.

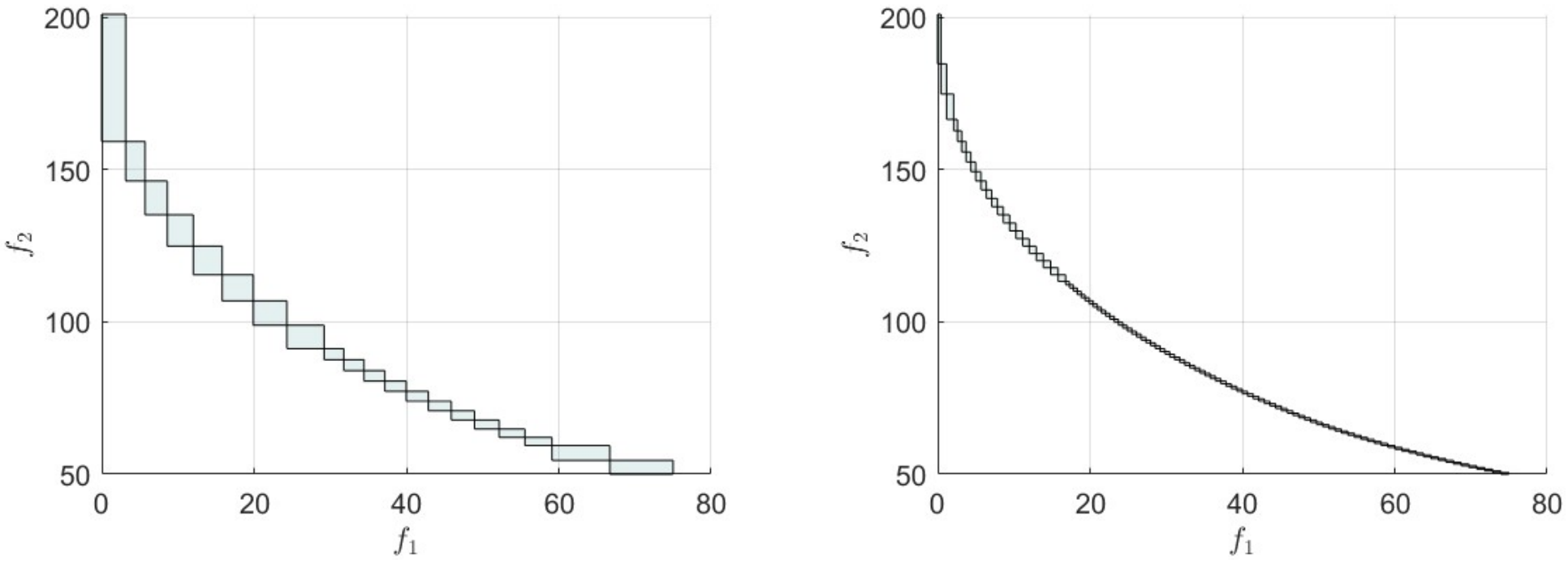

Figure 13: Resulting enclosures after the application of Algorithm 3 for the convex multiobjective optimization problem (6.3) from Test Instance 6.5 with $\varepsilon := 5$ (left) and $\varepsilon := 1$ (right).

First, we consider a convex multiobjective optimization problem with two objective functions and box-constraints (see [12, Test Instance 1]). We also provide a comparison of the resulting enclosure for different optimality tolerances.

**Test Instance 6.5** We consider the following convex bi-objective optimization problem with box-constraints. Note that the second objective is the Brent function.

$$\min_{x} \begin{pmatrix} 2x_1^2 + x_2^2 \\ (x_1 + 10)^2 + (x_2 + 10)^2 + \exp(-x_1^2 - x_2^2) \end{pmatrix} \ s.t.\ x \in [-5, 0]^2. \tag{6.3}$$

Algorithm 3 is applied for the optimality tolerances $\varepsilon = 5$ and $\varepsilon = 1$. The resulting enclosures are visualized in Figure 13 as the blue colored area for $\varepsilon = 5$ in the left picture and for $\varepsilon = 1$ in the right picture. Although the nondominated set is not computed, its structure can be easily identified based on the resulting enclosures. Furthermore, Algorithm 3 returns the enclosure in about 0.08 seconds with 20 generalized local lower bounds and 20 generalized local upper bounds for $\varepsilon = 5$ and in about 0.34 seconds for $\varepsilon = 1$ with 100 generalized local lower bounds and 100 generalized local upper bounds.

Second, we provide a test instance of a convex tri-objective optimization problem to illustrate the structure of the enclosure and its generalized local lower and upper bound sets. This example is taken from [12, Test Instance 3].

**Test Instance 6.6** We consider the following convex tri-objective optimization problem for some fixed parameter $a > 0$.

$$\min_{x \in \mathbb{R}^3} \ x \ s.t.\ \left(\frac{x_1 - 1}{1}\right)^2 + \left(\frac{x_2 - 1}{a}\right)^2 + \left(\frac{x_3 - 1}{5}\right)^2 \leq 1. \tag{6.4}$$

For each value of $a > 0$ the feasible set is an ellipsoid and, as the objective function is the identity, also the image set. For the initialization of the algorithm, we consider the offset $\sigma^L := \sigma^U := 0.001$ and the initial box $Z$ with the lower bound $z^L := (0 - \sigma^L, 1 - a - \sigma^L, -4 - \sigma^L)^\top$ and the upper bound $z^U := (2 + \sigma^U, a + 1 + \sigma^U, 6 + \sigma^U)^\top$. Algorithm 3 computes an enclosure of the nondominated set for $a := 5$ in about 0.15 seconds for the optimality tolerance $\varepsilon = 0.5$ and in about 2.49 seconds for the optimality tolerance $\varepsilon = 0.1$. The computed enclosures are visualized in Figure 14. In the image on the left, the coverage of the nondominated set by the union of boxes is more clearly visible, while in the image on the right, the nondominated set is represented very well.

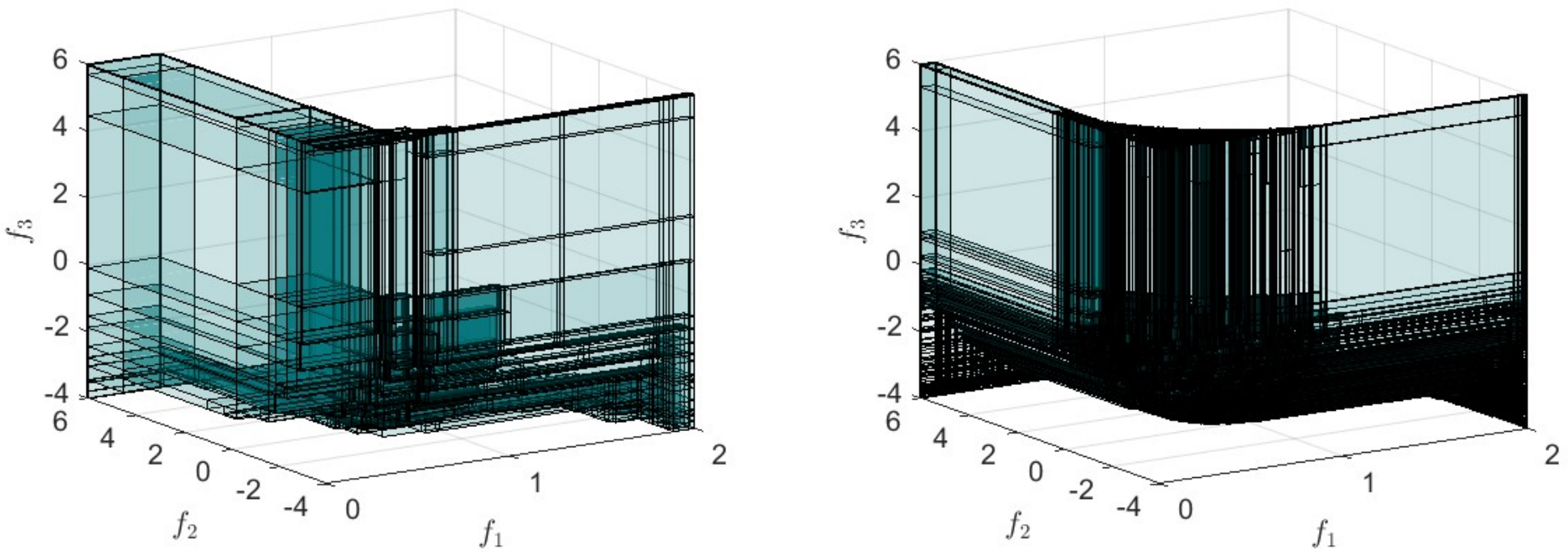

Figure 14: Resulting enclosures after the application of Algorithm 3 for the convex multiobjective optimization problem (6.4) with $a := 5$ from Test Instance 6.6 with $\varepsilon := 0.5$ (left) and $\varepsilon := 0.1$ (right).

Further numerical tests on convex, continuous multiobjective optimization problems, and the AdEnA enclosure algorithm for continuous multiobjective optimization problems, can be found in [12, 13]. In particular, these studies address scalable test instances in terms of the number of decision variables and objective functions, discuss solving non-convex continuous multiobjective optimization problems and explore various selection criteria for determining (generalized) local lower and upper bounds to enhance the current enclosure.